\documentclass[wide, 10pt]{adonis}

\newtheoremstyle{myplain}
  {}
  {}
  {\itshape}
  {}
  {\sffamily\scshape}
  {.}
  {.5em}
  {}

\theoremstyle{myplain}
\newtheorem{theorem}{Theorem}[section]
\newtheorem{lemma}[theorem]{Lemma}
\newtheorem{proposition}[theorem]{Proposition}
\newtheorem{corollary}[theorem]{Corollary}
\newtheorem*{theorem*}{Theorem}
\newtheorem*{lemma*}{Lemma}
\newtheorem*{proposition*}{Proposition}
\newtheorem*{corollary*}{Corollary}

\newtheoremstyle{mydefinition}
  {}
  {}
  {}
  {}
  {\sffamily\scshape}
  {.}
  {.5em}
  {}

\theoremstyle{mydefinition}
\newtheorem{definition}[theorem]{Definition}

\newtheorem*{convention*}{Convention}

\newcommand{\diamondend}{%
  \unskip\nobreak\hfill\rotatebox{45}{$\square$}\par
}

\AtEndEnvironment{definition}{\diamondend}
\AtEndEnvironment{remark}{\diamondend}
\AtEndEnvironment{example}{\diamondend}
\AtEndEnvironment{notation}{\diamondend}

\usepackage{bussproofs}
\usepackage{modalops}
\usepackage{quiver}
\usepackage{multicol}
\usepackage{lscape}
\usepackage[c]{esvect}
\usepackage{mathtools}
\usepackage{cancel}
\usepackage{doiarxiv}
\usepackage{tikz}
\usetikzlibrary{decorations.pathreplacing,calc}

\tikzset{
  prop zone/.style  = {fill=black!13},
  cut zone/.style   = {fill=black!35},
  modal/.style      = {rectangle, fill=black, inner sep=0pt, minimum size=5pt},
}

\newcommand{\cutcurve}[2]{%
  .. controls ($(#1-cl)!.17!(#1-cr)+(0,.10*#2)$) and ($(#1-cl)!.33!(#1-cr)+(0,.10*#2)$)
  .. ($(#1-cl)!.5!(#1-cr)$)
  .. controls ($(#1-cl)!.67!(#1-cr)-(0,.08*#2)$) and ($(#1-cl)!.83!(#1-cr)-(0,.08*#2)$)
  .. (#1-cr)}
\newcommand{\fragment}[5]{%
  \coordinate (#1-root) at (#2);
  \coordinate (#1-tl) at ($(#1-root)+(-#3,#4)$);
  \coordinate (#1-tr) at ($(#1-root)+(#3,#4)$);
  \coordinate (#1-cl) at ($(#1-root)!#5!(#1-tl)$);
  \coordinate (#1-cr) at ($(#1-root)!#5!(#1-tr)$);
  \fill[prop zone] (#1-root) -- (#1-tl) -- (#1-tr) -- cycle;
  \ifdim#5pt>0pt
    \path[cut zone] (#1-root) -- (#1-cl) \cutcurve{#1}{#4} -- cycle;
  \fi
}
\newcommand{\modalstep}[2]{%
  \node[modal] at ($(#1-tl)!#2!(#1-tr)$) {};
}

\newcommand\union{\cup}
\newcommand\Union{\bigcup}
\newcommand\inter{\cap}

\newcommand\set[1]{\left\{#1\right\}}

\DeclareMathOperator\domain{Dom}

\newcommand\simsqsubset{\mathrel{\overset{\sim}{\sqsubset}}}

\newcommand\necg{\textcolor{gray}{\necf}}
\newcommand\posg{\textcolor{gray}{\posf}}

\newcommand\var{\mathrm{Var}}

\newcommand\bwff[1][]{\mathrm{Box}_{#1}}

\newcommand\GL{\mathsf{GL}}
\newcommand\ER{\mathsf{ER}}

\newcommand\g[1]{\mathcal{G}#1}
\newcommand\n[1]{\mathcal{G}^\infty#1}

\newcommand\GLP{\mathsf{GLP}}
\newcommand\KTP{\mathsf{K4P}}

\newcommand\PA{\mathsf{PA}}
\newcommand\Gdl[1]{\ulcorner #1 \urcorner}
\newcommand\zero{\overline{0}}

\newcommand\Kax[1][]{\mathrm{K}_{#1}}
\newcommand\Lax[1][]{\mathrm{L}_{#1}}
\newcommand\Cax[1][]{\mathrm{C}_{#1}}
\newcommand\Max[1][]{\mathrm{M}_{#1}}

\newcommand\MP{\mathrm{MP}}
\newcommand\NEC[1][]{\mathrm{Nec}_{#1}}

\newcommand\ax{\mathrm{ax}}
\newcommand\Ax{\mathrm{Ax}}
\newcommand\botL{{\bot}\mathrm{L}}
\newcommand\botR{{\bot}\mathrm{R}}
\newcommand\toL{{\to}\mathrm{L}}
\newcommand\toR{{\to}\mathrm{R}}
\newcommand\negL{{\neg}\mathrm{L}}
\newcommand\negR{{\neg}\mathrm{R}}
\newcommand\veeL{{\vee}\mathrm{L}}
\newcommand\veeR{{\vee}\mathrm{R}}
\newcommand\wedgeL{{\wedge}\mathrm{L}}
\newcommand\wedgeR{{\wedge}\mathrm{R}}

\newcommand\modal[2][]{\nec^{#2}_{#1}}

\newcommand\lob[2][]{\mathrm{L}\ddot{\mathrm{o}}\mathrm{b}^{#2}_{#1}}

\newcommand\emp{\mathrm{Emp}}
\newcommand\rep{\mathrm{Rep}}
\newcommand\voc{\mathrm{Voc}}
\newcommand\wk{\mathrm{Wk}}

\newcommand\inv[1]{\mathrm{Inv}_{#1}}
\newcommand\ctr{\mathrm{Ctr}}
\newcommand\cut{\mathrm{Cut}}
\newcommand\icut{\mathrm{iCut}}

\newcommand\lhg{\mathrm{lhg}}
\newcommand\lRul{\mathrm{lRul}}
\newcommand\hg{\mathrm{hg}}
\newcommand\sub{\mathrm{Sub}}

\newcommand\sat{\mathrm{Sat}}

\newcommand\core[1]{\mathrm{core}_{#1}}

\newcommand\pI{1}
\newcommand\pII{0}
\newcommand\ps[1]{\mathcal{PS}_{#1}}

\newcommand\run{\mathscr{R}}

\newcommand\prf[1][]{\mathrm{Prf}_{#1}}
\newcommand\prv[1][]{\mathrm{Prv}_{#1}}

\newcommand\modalized[1]{\mathrm{Mod}(#1)}

\title{\(\GLP\), proof theoretically}
\author{Borja Sierra Miranda$^{1}$, Thomas Studer$^{2}$}

\affiliation{$^{1,2}$Logic and Theory Group, University of Bern}
\correspondence{$^1$borja.sierra@unibe.ch, $^2$thomas.studer@unibe.ch}
\version{\today}

\runningauthor{B. Sierra Miranda, T. Studer}
\runningtitle{\(\GLP\), proof theoretically}
\abstract{
  We introduce Gentzen-style sequent calculi for Japaridze's Logic \(\GLP\) and prove its analyticity via syntactic methods.
  This establishes a good syntactic base to obtain proofs of multiple properties of \(\GLP\) proof-theoretically.
  In particular, we give a new proof of the decidability of \(\GLP\) with an analysis of its complexity, a new Solovay-style proof of the arithmetical completeness of \(\GLP\) and a new proof of the uniform interpolation of \(\GLP\).
  Since the syntactic study of \(\GLP\) is better behaved than its Kripke semantics, we will not need to use any sublogic of \(\GLP\) that is Kripke complete and instead the proofs will be directly derived from the \(\GLP\) calculi we introduce.
}

\begin{document}

\maketitle


\section{Introduction}

Provability Logic is the branch of Modal Logic which studies the notion of provability through the lens of modality.
The interpretation of modality as provability dates back at least to the work of G\"odel in 1933~\cite{Godel1933}.
However, the birth of Provability Logic came with the soundness~\cite{Lob1955} and completeness~\cite{Solovay1976} of the modal logic \(\GL\) with respect to arithmetical semantics.
To be more precise, this means that the theorems of \(\GL\) are exactly the modal schemas that are provable in \(\PA\) if we interpret \(\nec\) as provability in \(\PA\).

The main object of study of this paper is the logic \(\GLP\).
This logic was introduced by Japaridze in~\cite{Japaridze1986, Japaridze1988} and it is also known as Japaridze's logic.
\(\GLP\) quickly occupied a central place in Provability Logic semantics.
One of its main characteristics is its Kripke incompleteness, which has made it a hard logic to tackle.
We can see multiple papers in the literature devoted to its arithmetical completeness (see~\cite{Japaridze1986, Japaridze1988, Ignatiev1993, Beklemishev2011, FernandezDuque2018, Joosten2021} among others), its generalized semantics (see~\cite{Beklemishev2010}), its topological semantics (see~\cite{Beklemishev2010top, Beklemishev2011top, Beklemishev2013} among others), its complexity (see~\cite{Shapirovsky2008, Pakhomov2014}) or even its proof theory (see~\cite{Shamkanov2015}).
In fact, there is a close connection between this logic and ordinal notations, so there is also a rich literature in this direction (see~\cite{Beklemishev2004} for the original idea and~\cite{FernandezDuque2017} for an overview, among many other works in this direction).
In what follows we are going to take a closer look at this literature, especially to the works closest to ours, providing some comparisons.
Once we do this, we will be able to talk about the main contributions and the structure of the article.

\subsubsection*{Related work on GLP}
As we mentioned in the abstract, in this paper we will develop a sequent calculus for \(\GLP\) and use it to prove decidability, arithmetical completeness and uniform interpolation.
We will start discussing arithmetical completeness, as arithmetical completeness has been the most studied result.
There are three main works, among others, to mention.
\begin{enumerate}
  \item In the original work of Japaridze~\cite{Japaridze1986, Japaridze1988} arithmetical completeness is already established.
  However, as the logic is Kripke incomplete, he needs to define a new notion of countermodel which takes two Kripke models.
  Each of the two Kripke models has some structural properties that the models of \(\GLP\) should have.
  However to avoid contradiction neither of the models would be a full model of \(\GLP\).
  In other words, the conflict is resolved by making two models, each of them satisfying a (different) partial collection of the axioms of \(\GLP\).
  \item Ignatiev~\cite{Ignatiev1993} gave an alternative proof of the arithmetical completeness of \(\GLP\).
  The idea is to work in the sublogic \(\mathsf{I}\) of \(\GLP\), which is Kripke complete, and use a translation that reduces \(\GLP\) to \(\mathsf{I}\).
  \item Beklemishev~\cite{Beklemishev2011} also provided a proof of the arithmetical completeness of \(\GLP\) working in a different, better behaved, sublogic of \(\GLP\) called \(\mathsf{J}\).
  Also, to simplify the definition, he staged the definition of Solovay's function into multiple functions, each of them starting where the previous one ended.
\end{enumerate}
Then our work has some similarities and some differences with these approaches.
\begin{enumerate}
  \item Unlike all three of them, as \(\GLP\) is not well-behaved semantically, we will avoid the use of semantics and use a failed proof search on an analytic sequent calculus as a ``syntactic countermodel'' of the unprovability of a formula.
  \item If one desires, one could create a Kripke model from the failed proof search and understand that this is the countermodel we embed in arithmetic.
  This would bring our approach a bit closer to Japaridze's proof, as such a model could be understood as a filtration of the canonical model, which is the way he obtains the two countermodels he needs.
  Nevertheless, even if making this connection is possible we would like to remark that it still differs from Japaridze's approach.
  The main difference with Japaridze is that while he needs to massage the filtration of the canonical model into two Kripke models each of them with some structural properties in the relations, our approach will not massage it and in fact the relations we will embed in arithmetic will lack multiple usual structural properties.
  In fact, only the monotonicity of the relations will remain present, while other properties such as transitivity will disappear, which distances our approach from the other three.\footnote{This implies that the models that we embed into arithmetic are not models of \(\GLP\), and each of them only satisfies enough instances of the axioms of \(\GLP\) for the proof to work. However, the sequent calculus we use is sound and complete for \(\GLP\), for this reason we believe it is easier to understand our work without entering the semantic realm.}
  This difference is for a very simple reason: while Kripke models mainly express validity of formulas using the geometry of their relations, sequent calculi just use the shape of the rules.
  So, as semantically oriented readers will notice, the models we choose to embed into arithmetic are different from the ones Japaridze decided to embed.
  This will drastically change the proofs.
  \item As the syntactic approach for \(\GLP\) is well-behaved, we will always work in \(\GLP\) and we will not need to consider any sublogic of it, which distances our approach from the previous work of Ignatiev and Beklemishev.
  \item It is important to stress that we make a fundamental use of Solovay's original ideas. We will follow Beklemishev's approach and separate the definition of the function in multiple stages.
\end{enumerate}

Now, let us discuss the problem of proving the decidability of \(\GLP\) and the complexity of its theoremhood problem.
Decidability was originally established in the article by Japaridze~\cite{Japaridze1988} by enumerating the possible pairs of finite \footnote{Remember that Japaridze needs to consider simultaneously two models, each of them carrying some irreconcilable properties.} countermodels. Since the size of these finite countermodels is bounded by \(2^q\) where \(q\) is the number of subformulas, decidability is obtained.
A new proof was given by Ignatiev~\cite{Ignatiev1993}, as he proved that the sublogic \(\mathsf{I}\) is decidable and, since \(\GLP\) is reducible to \(\mathsf{I}\), the decidability of \(\GLP\) follows.
Finally, Shapirovsky~\cite{Shapirovsky2008} showed that the theoremhood problem of \(\GLP\) (i.e., determining whether a formula is a theorem of \(\GLP\)) is in \(\texttt{PSPACE}\) by proving that the theoremhood problem of \(\mathsf{J}\) is in \(\texttt{PSPACE}\),  by finite countermodel construction, and using that the reduction is polynomial.
Our proof search is the first syntactic proof of the decidability of \(\GLP\).
Additionally, as we will sketch, it follows directly from a small modification of the proof search that the theoremhood problem for \(\GLP\) lives in \(\texttt{PSPACE}\).
For the interested reader it is worth mentioning (even if it is not related to the work we will present in the following pages) that the theoremhood problem for closed formulas (i.e., without variables) in \(\GLP\) is \(\texttt{PSPACE}\)-hard, as was proven by Pakhomov~\cite{Pakhomov2014}.
Other classes of formulas have been studied and shown to have polynomial-time algorithms; the interested reader can consult Dashkov~\cite{Dashkov2012}.

The study of interpolation properties for \(\GLP\) is mainly contained in three articles.
Ignatiev~\cite{Ignatiev1993} was the first to establish the Craig interpolation property and the fixpoint theorem for \(\GLP\).
Then, Beklemishev~\cite{Beklemishev2010GLP} gave a new proof of the Craig interpolation property and the fixpoint theorem (as a consequence of Craig interpolation) with finitary methods which are formalizable in \(\PA\), particularly using a reduction to the sublogic \(\mathsf{J}\).
Shamkanov~\cite{Shamkanov2011} established the uniform interpolation property via a reduction of \(\GLP\) to another Kripke complete sublogic of \(\GLP\), the logic \(\mathsf{M}\), and a translation to the \(\mu\)-calculus.
Our proof for uniform interpolation will work directly on \(\GLP\) adapting a version of Pitts' method to one of the sequent calculi we introduced, and thus not needing any reasoning via semantics. 

Finally, let us talk about the only previous syntactic approach to \(\GLP\) (known to the authors).
This was pioneered by Shamkanov~\cite{Shamkanov2015}, who introduced a nested sequent calculus for \(\GLP\) without cuts.
He also used the nested sequent calculus to provide an alternative syntactic proof of the reduction of \(\GLP\) to its sublogic \(\mathsf{J}\).
We prefer introducing a new sequent calculus which avoids nesting but allows analytic cuts.
This will provide an easy way to define a proof search that will give all the desired results for \(\GLP\).

\subsubsection*{Related work on Proof Theory}
One of the first instances of structural proof theory for provability logic was~\cite{Valentini}.
In this paper Valentini proved cut elimination for a sequent calculus for \(\GL\).
Later, this paper was claimed to contain a gap and multiple authors provided different alternative proofs, the interested reader can consult~\cite{borga,mints,sasaki,negri-proof-analysis, negri-proofs-and-countermodels}.
However, the matter was settled by a formalization of Valentini's proof showing that it is, indeed, correct~\cite{valentini-resolved, valentini-hol}.

This brief look at the history of cut elimination for \(\GL\) shows us that eliminating cuts in provability logics is far from being a trivial matter.
Motivated by this fact, multiple authors further studied cut elimination in provability logics, which gave rise to two different approaches: one using a novel measure to reduce the cut size~\cite{Brighton, ian-cut-elim} and another approach keeping the usual measure but allowing non-wellfounded proofs~\cite{shamkanovGrz, shamkanovwGrz, coalgebraic}.
These two novel approaches have simplified the treatment of structural proof theory for provability logics as the subsequent works have shown, see~\cite{iSL-cut, iSL-uip, KM-uip, gls-lip, gls2026, uip-interpretability, sacchetti-ulip, proofth-interpretability, bimodal-ulip} among others.
In them the proof theory of different provability logics is established and additionally some interpolation properties are proven from the calculus.
However, as we mentioned earlier, \(\GLP\) has only received proof-theoretic treatment via nested sequents~\cite{Shamkanov2015}, so it seems natural to try to provide a Gentzen-style sequent calculus for it.

It is to be expected that a Gentzen-style sequent calculus for \(\GLP\) needs the cut rule.
As is widely known that \(\GLP\) is hard to tackle, so having a cut free Gentzen-style sequent calculus would be, indeed, highly surprising.
This situation is not new in the tradition of proof theory, and in multiple cases it has been shown that even if cut is not eliminable, restricted well-behaved forms of it suffice.
Particular attention has been given to \emph{analytic cuts}, i.e., cuts whose cut formula is a subformula (in an extended sense) of a formula in the sequent.
Analytic cuts are thought to be well-behaved since they provide a finite proof search space.
Some arguments for cut analyticity are via semantic methods, for example the work of Takano~\cite{Takano1992, Takano2001, Takano2019, Takano2020}.
This approach does not fit our needs since, as we have already explained, part of the motivation of this paper is to avoid the semantics of \(\GLP\) as they are far from trivial.
For this reason, we have followed a syntactic approach towards cut analyticity, which comes from the papers~\cite{Ciabattoni2023, Ciabattoni2025}.
We want to point out that even if the work of~\cite{Ciabattoni2023} covers a class of sequent calculi, the calculus for \(\GLP\) that we will introduce is not among them, so this paper extends their work in the direction of provability logics.

\subsubsection*{Main contributions}

The main contribution of this paper is to introduce a new Gentzen-style calculus for \(\GLP\) and to establish its analyticity.
Additionally, we want this calculus to provide a good syntactic base for the study of \(\GLP\), as an alternative to the semantic tools already developed for the logic.
More concretely, our contributions are as follows.

\begin{enumerate}
  \item We introduce a new sequent calculus for \(\GLP\), which does not require the use of nesting or labels, just Gentzen-style sequents (i.e., ordered pairs of multisets of formulas).
  We provide a syntactic proof that analytic cuts on \(\nec\)-formulas suffice for completeness.
  Additionally, we show that cut is not eliminable, so this result is the best we can get.
  \item We provide the first proof of the decidability and complexity of \(\GLP\) via a proof search game. These are the first syntactic proofs of both facts.
  \item We give a new proof of the arithmetical completeness of \(\GLP\) that circumvents the bad behaviour of \(\GLP\) semantics.
  For this we need to adapt the methodology of~\cite{becker2026solovaysconstructionproofsearch}, establishing Solovay's construction via a proof search.
  \item Finally, we provide a new proof of uniform interpolation which calculates the interpolant for \(\GLP\) formulas and does not require reducing \(\GLP\) to one of its sublogics.
  Additionally, we give a simple proof of the fixpoint theorem for \(\GLP\) that relies only on the Hilbert presentation of \(\GLP\) and the solution of modal equational systems.
\end{enumerate}
Thus the current article closes a gap between the use of semantic and syntactic methods for the study of \(\GLP\) and proves that syntactic methods can be very successful for the study of semantically badly behaved provability logics.

We can also point out that, comparing our approach with the arithmetical completeness proof for \(\GL\) and \(\ER\) found at~\cite{becker2026solovaysconstructionproofsearch}, Solovay's construction via proof search seems to be more uniform than via semantics (especially for Kripke incomplete provability logics).
Even if we do not have cut elimination and we just have analyticity, the proof proceeds as in the \(\GL\) and \(\ER\) case.

\subsubsection*{Structure of the article}

In Section~\ref{sec:preliminaries} we introduce \(\GLP\) and the notions of arithmetical theories, proof theory and game theory needed for the understanding of the paper.
In Section~\ref{sec:proof-theory-GLP} we introduce a sequent calculus for \(\GLP\) and prove its equivalence with the usual Hilbert system for the logic, and in Section~\ref{sec:cut-restriction} we show that analytic cuts of a particular shape are enough.
In Section~\ref{sec:proof-search} we develop the proof search for \(\GLP\), thus establishing decidability of \(\GLP\) and that the theoremhood problem for \(\GLP\) lives in \(\texttt{PSPACE}\).
In Section~\ref{sec:arithmetical-compl} we use the proof search to provide a proof of the arithmetical completeness of \(\GLP\).
Finally, in Section~\ref{sec:interpolation-GLP} we introduce a non-wellfounded version of the sequent calculus we introduced for \(\GLP\) and use it, together with the fixpoint theorem, to provide a proof of uniform interpolation.

In appendices~\ref{sec:definition-of-auxilary-functions} and \ref{sec:definition-of-auxilary-functions-nwf} we provide a proof of the admissibility of structural rules for the sequent calculi of \(\GLP\).

\section{Preliminaries}\label{sec:preliminaries}

In this section we will introduce the logic \(\GLP\) together with the notions of arithmetical theories, proof theory and game theory that are necessary for the understanding of the article.

\subsection{Logic GLP}\label{subsec:GLP}

We fix an arbitrary countably infinite set \(\var\) whose elements are called \emph{propositional variables}.

\begin{definition}
  We define the \emph{polymodal language}, denoted \(\mathcal{L}_{< \omega}\), as the one given by the following Backus-Naur form:
  \[
    \phi := p \mid \bot \mid \phi \to \phi \mid \nec_i \phi
  \]
  where \(p \in \var\) and \(i < \omega\).
  The formulas of shape \(\nec_i \phi\) will be called \emph{\(\nec_i\)-formulas}.
  Then, the \emph{\(\nec_{\leq n}\)-formulas} (\emph{\(\nec_{< n}\)-formulas})  will be the formulas of shape \(\nec_i \phi\) with \(i \leq n\) \((i < n)\).
  We will call the \(\nec_{< \omega}\)-formulas as  \emph{\(\nec\)-formulas}.
\end{definition}
As usual, we define the formulas
\begin{align*}
  &\neg \phi := \phi \to \bot,
  &&\phi \vee \psi := \neg \phi \to \psi, 
  &\phi \wedge \psi := \neg(\neg \phi \vee \neg \psi),
  &&\pos_i \phi := \neg \nec_i \neg \phi.
\end{align*}

We define the set of \emph{subformulas} of a formula \(\phi\), denoted \(\sub(\phi)\), by recursion on \(\phi\) as
\begin{align*}
  &\sub(p) := \set{p}, 
  &&\sub(\bot) := \set{\bot}, \\
  &\sub(\phi \to \psi) := \set{\phi \to \psi} \union \sub(\phi) \union \sub(\psi), 
  &&\sub(\nec_i \phi) := \set{\nec_i \phi} \union \sub(\phi).
\end{align*}
We will write \(|\phi|\) to mean the \emph{complexity of \(\phi\)}.

We can introduce the logic \(\GLP\).

\begin{definition}\label{definition-GLP}
  We define the following sets of formulas:
  \begin{multicols}{2}
  \begin{enumerate}
    \item \((\Kax)\) \(\nec_i (\phi \to \psi) \to \nec_i \phi \to \nec_i \psi\) for \(i \in \mathbb{N}\).
    \item \((\Lax)\) \(\nec_i (\nec_i \phi \to \phi) \to \nec_i \phi\) for \(i \in \mathbb{N}\).
    \item \((\Cax^{\pos})\) \(\pos_i \phi \to \nec_j \pos_i \phi\) for \(i < j\).
    \item \((\Max)\) \(\nec_i \phi \to \nec_j \phi\) for \(i < j\).
  \end{enumerate}
  \end{multicols}
  Then we define the set of formulas \(\GLP\) to mean the smallest set of formulas containing:
  \begin{enumerate}
    \item classical propositional tautologies in the language of \(\mathcal{L}_{< \omega}\),
    \item the set of formulas \((\Kax)\), \((\Lax)\), \((\Cax^{\pos})\), \((\Max)\),
  \end{enumerate}
  and closed under the rules
  \begin{align*}
    &\AxiomC{\(\phi\)}
    \AxiomC{\(\phi \to \psi\)}
    \RightLabel{\(\MP\)}
    \BinaryInfC{\(\psi\)}
    \DisplayProof
    &&
    \AxiomC{\(\phi\)}
    \RightLabel{\(\NEC[0]\)}
    \UnaryInfC{\(\nec_0 \phi\)}
    \DisplayProof
    \qedhere
  \end{align*}
\end{definition}

Notice that even if by definition \(\GLP\) is a priori only closed under \((\NEC[0])\), in fact thanks to \((\NEC[0])\), \((\MP)\) and \((\Max)\) we have that \(\GLP\) is closed under all the rules
\[
  \AxiomC{\(\phi\)}
  \RightLabel{\(\NEC[n]\)}
  \UnaryInfC{\(\nec_n \phi\)}
  \DisplayProof
\]
where \(n < \omega\).
A known consequence of the axioms of \(\GLP\) is recorded in the following lemma.
\begin{lemma}\label{GLP-internalized-completeness}
  \(\GLP \vdash \nec_i \phi \to \nec_j \nec_i \phi\) for \(i \leq j\).
\end{lemma}
We recall that axiom (4) is just \(\set{\nec_i \phi \to \nec_i \nec_i \phi \mid \phi \in \mathcal{L}_{< \omega}}\) and \(\GLP\) proves it thanks to the previous lemma.

Let us conclude this section, even if it is not strictly related, by recalling the definition of a finite rooted tree.
A \emph{finite rooted tree} is a pair \((W,R)\) such that
\begin{enumerate}
  \item \(W\) is a finite set and \(R\) is a relation on \(W\),
  \item \(R\) is a transitive irreflexive relation,
  \item for every \(w \in W\), the set \(\set{v \mid v R w}\) is linearly ordered by \(R\), and
  \item There is a unique node \(r\) called \emph{the root} such that for any \(w \in W \setminus \set{r}\), \(r \mathrel{R} w\).
\end{enumerate}
Usually, \(w R v\) is read as \(v\) is a \emph{successor} of \(w\) or \(w\) is an \emph{ancestor} of \(v\).
Additionally, given a finite tree \((W,R)\) we define the \emph{immediate successor} relation as \(w R^{1} v\) if \(w R v\) and there is no \(u \in W\) such that \(w R u R v\).
If \((R^{1})^+\) denotes the transitive closure of \(R^{1}\) we note that \((R^{1})^+ = R\).
This \emph{immediate successor} relation will be more important for our purposes than the relation \(R\).
Finally, we recall a basic property of finite trees: if \(w,v \in W\) such that \(w \neq v\), \(w \mathrel{\cancel{R}} v\) and \(v \mathrel{\cancel{R}} w\) then there exist nodes \(u,u_0,u_1\) such that \(u_0,u_1\) are distinct immediate successors of \(u\), (\(u_0 = w\) or \(u_0 R w\)) and (\(u_1 = v\) or \(u_1 R v\)).
In words, if \(w\) and \(v\) do not belong to the same branch they must share an ancestor where the branch of \(w\) and the branch of \(v\) are divided.

\subsection{Arithmetical Theories}

We assume familiarity with first order logic and theories of arithmetic.
We will work with theories in the language of arithmetic, consisting of the first-order signature with function symbols \((\zero, \mathrm{S}, +, \cdot) \) of arities \((0,1,2,2)\) and a binary relation symbol \(\precsim\).
We assume our language includes equality denoted as \(\approx\), and as usual we define the formula \(x \prec y := x \precsim y \wedge \neg (x \approx y)\).

\begin{definition}
An \emph{arithmetical theory} is a theory in the language of arithmetic extending \(\PA\).
\end{definition}

For any arithmetical formula \(\alpha\) we define the abbreviations
\[
  \exists x \precsim y.\ \alpha := \exists x.\ x \precsim y \wedge \alpha,
  \qquad
  \forall x \precsim y.\ \alpha := \forall x.\ x \precsim y \to \alpha,
\]
where \(x,y\) are distinct variables, these expressions are called \emph{bounded quantifiers}.
A formula is \emph{bounded} if all its quantifiers are bounded, and we will denote by \(\Delta_0\), \(\Sigma_0\) or \(\Pi_0\) the set of all bounded formulas.
We define the arithmetical hierarchy as usual, i.e., we define the sets  \(\Sigma_{n+1}\) and \(\Pi_{n + 1}\) recursively as
\begin{align*}
  \Sigma_{n+1} := \set{\exists x_0,\ldots,x_{k-1}. \alpha \mid \alpha \in \Pi_n, k < \omega, \text{ and }x_0,\ldots,x_{k-1} \emph{ are variables}}, \\
  \Pi_{n+1} := \set{\forall x_0,\ldots,x_{k-1}. \alpha \mid \alpha \in \Sigma_n, k < \omega, \text{ and }x_0,\ldots,x_{k-1} \emph{ are variables}}.
\end{align*}
The formulas in \(\Sigma_n\) are called \(\Sigma_n\)-formulas and the formulas in \(\Pi_n\) are called \(\Pi_n\)-formulas.
We define the \emph{strict \(\Sigma_0\)-formulas} and the \emph{strict \(\Pi_0\)-formulas} as the bounded formulas.
Then the \emph{strict \(\Sigma_{n+1}\)-formulas} are the formulas of shape \(\exists x.\ \alpha\) where \(\alpha\) is a strict \(\Pi_n\)-formula and the \emph{strict \(\Pi_{n+1}\)-formulas} are the formulas of shape \(\forall x.\ \alpha\) where \(\alpha\) is a strict \(\Sigma_n\)-formula.

Given the formulas \(\phi, \psi\) of shape \(\exists x.\ \phi_0(x)\) and \(\exists y.\ \psi_0(x)\) respectively, we define the \emph{witness comparisons} as
\[
  \phi < \psi := \exists x.\ \phi_0(x) \wedge \forall y \precsim x.\ \neg \psi_0(y),
  \qquad
  \phi \leq \psi := \exists x.\ \phi_0(x) \wedge \forall y \prec x.\ \neg \psi_0(y).
\]

For each \(n\) we define the \emph{\(n\)-th numeral} recursively as \(\overline{n+1} := \mathrm{S}(\overline{n})\), let \(\overline{\omega}\) be the set of numerals.
A \emph{G\"odel coding} is an injective function \(\Gdl{\cdot}\) from arithmetical formulas into \(\overline{\omega}\).
We say that such a G\"odel coding
\begin{enumerate}
  \item \emph{satisfies uniform diagonalization in \(T\)} if for any \(\vec{x} = (x_0,\ldots,x_{n-1})\) and arithmetical formulas \(\alpha_0(\vec{x}), \ldots, \alpha_{n-1}(\vec{x})\), there are \emph{distinct} sentences \(\lambda_0,\ldots, \lambda_{n-1}\) such that
  \[T \vdash \lambda_i \leftrightarrow \alpha_i(\Gdl{\lambda_0}, \ldots, \Gdl{\lambda_{n-1}}),\]
  for any \(i < n\).
  \item \emph{has \(\Delta_0\)-negation} if there is a \(\Delta_0\)-formula \(\mathrm{Neg}(x,y)\) such that \(T \vdash \mathrm{Neg}(\overline{n}, \overline{m})\) if and only if there is a sentence \(\alpha\) with \(\Gdl{\alpha} = \overline{n}\) and \(\Gdl{\neg \alpha} = \overline{m}\), and \(T \vdash \forall x,y,z.\ \mathrm{Neg}(x,y) \wedge \mathrm{Neg}(x,z) \to y \approx z\).
\end{enumerate}
We notice that if we formulate uniform diagonalization in \(T\) as  for any \(\vec{x} = (x_0,\ldots,x_{n-1})\) and arithmetical formulas \(\alpha_0(\vec{x}), \ldots, \alpha_{n-1}(\vec{x})\), there are sentences \(\lambda_0,\ldots, \lambda_{n-1}\) such that \(T \vdash \lambda_i \leftrightarrow \alpha_i(\Gdl{\lambda_0}, \ldots, \Gdl{\lambda_{n-1}})\) for any \(i < n\), we could also obtain the notion of uniform diagonalization described above, by a trick of Visser~\cite{Visser2022} ``padding'' each formula \(\lambda_i\) with \(\wedge\;\; \overline{i} \approx \overline{i}\).

We know that \(\PA\) has multiple G\"odel codings satisfying uniform diagonalization and having \(\Delta_0\)-negation.
Such a coding will also be a G\"odel coding satisfying uniform diagonalization and having \(\Delta_0\)-negation for any arithmetical theory \(T\) (as, according to our previous definition, arithmetical theories in this paper are just theories in the language of arithmetic extending \(\PA\)).
From now on, fix such a G\"odel coding with the two desired properties.
We also capture some of the properties that arithmetical theories possess and that we will need later in the following proposition.
\begin{proposition}\label{properties-of-arithmetical-theories}
  Let \(T\) be an arithmetical theory, then we have the following.
  \begin{enumerate}
    \item \(T\) proves minimization, i.e., \(T \vdash (\exists x.\ \alpha(x)) \to (\exists x.\ \alpha(x) \wedge \forall y \prec x.\ \neg \alpha(y))\) for any formula \(\alpha(x)\).
    \item \(T\) is \(\Sigma_1\)-complete, i.e., for any \(\Sigma_1\)-sentence \(\alpha\) if \(\mathbb{N} \vDash \alpha\) then \(T \vdash \alpha\).
    \item In \(T\) every \(\Sigma_n\)-formula is equivalent to a strict \(\Sigma_n\)-formula and every \(\Pi_n\)-formula is equivalent to a strict \(\Pi_n\)-formula.
  \end{enumerate}
\end{proposition}

\subsection{Local progress proof theory}
Let us start by fixing the notions concerning proof theoretic trees.\footnote{We call \emph{proof theoretic} trees the structure that we are going to use to present proofs, in contrast with the notion of tree at the end of Section~\ref{subsec:GLP}.}
Given a set \(X\) we will write \(X^*\) (\(X^+\)) to mean the set of (non-empty) finite sequences of elements in \(X\), \(\epsilon\) will denote the empty sequence.
A (finitely branching) proof theoretic tree on \(A\) is a function \(T\) whose image is contained in \(A\) and whose domain is a prefix-closed non-empty subset of \(\mathbb{N}^*\) such that for every \(w \in \domain(T)\) there is a unique natural number \(k\) (called the \emph{arity of \(w\) in \(T\)}) such that \(wi \in \domain(T)\) iff \(i < k\).
The \(wi \in \domain(T)\) are also called the \emph{immediate successors of \(w\)}.
Note that the domain of any proof theoretic tree always contains the word \(\epsilon\), which is called the \emph{root of \(T\)}.

The elements of \(\domain(T)\) are also called the \emph{nodes of \(T\)}, the \(0\)-ary nodes are called \emph{leaves} and the rest of the nodes are called \emph{interior nodes}.
An \emph{infinite branch in a proof theoretic tree \(T\)} is a sequence of nodes \((w_i)_{i \in \mathbb{N}}\) such that \(w_0 = \epsilon\) and for each \(i\) there is a \(j\) such that \(w_{i+1} = w_i j\).
Finally, a proof theoretic tree is said to be \emph{wellfounded} if it contains no infinite branches.

We fix a set \(\text{Seq}\) whose elements we will call \emph{sequents}, a sequent rule is a subset of \(\text{Seq}^+\).
Given a rule \(R\), we say that \((S_0,\ldots,S_{n-1},S)\) is an \emph{instance of \(R\) with premises \(S_0,\ldots,S_{n-1}\) and conclusion \(S\)} if \((S_0,\ldots,S_{n-1},S) \in R\).
A rule \(R\) is said to be \emph{\(n\)-ary} if \(R \subseteq \text{Seq}^{n+1}\).
It will be common to write an instance \((S_0,\ldots,S_{n-1},S)\) of a rule \(R\) as
\[
  \AxiomC{\(S_0\)}
  \AxiomC{\(\cdots\)}
  \AxiomC{\(S_{n-1}\)}
  \RightLabel{\(R\)}
  \TrinaryInfC{\(S\)}
  \DisplayProof
\]
We now make precise what we mean by a local progress sequent calculus.

\begin{definition}
  A \emph{local progress sequent calculus} is a pair \(\mathcal{G} = (\mathcal{R}, (L_R)_{R \in \mathcal{R}})\) where \(\mathcal{R}\) is a set of sequent rules and each \(L_R\) is a function that takes an instance \(r = (S_0,\ldots,S_{n-1},S)\) of \(R\) and returns a subset of \(\set{0,\ldots,n-1}\).
  \(\mathcal{G}\) is said to be \emph{wellfounded} if each \(L_R\) is the constant function returning \(\varnothing\).
\end{definition}

We are prepared to define the notion of proof in a local progress calculus.
From the definition of proof we can infer that a wellfounded sequent calculus is just a sequent calculus in the usual (wellfounded) proof theory.

\begin{definition}
  Given a local progress sequent calculus \(\mathcal{G} = (\mathcal{R}, (L_R)_{R \in \mathcal{R}})\), a \emph{preproof in \(\mathcal{G}\)} is a tree with labels in \(\text{Seq} \times \mathcal{R}\) such that for each node \(w\) with immediate successors \(w0,\ldots,w(n-1)\) we have that \((S_0,\ldots,S_{n-1},S) \in R\) where \(S\) is the sequent at \(w\), \(R\) is the rule at \(w\) and \(S_i\) is the sequent at \(wi\).

  Let \(w\) be a node in \(\pi\) with immediate successors \(w0,\ldots,w(n-1)\).
  We say that \(wi\) is a \emph{progressing node} if \(i \in L_R(r)\) where \(R\) is the rule at \(w\) and \(r = (S_0,\ldots,S_{n-1},S)\) where \(S\) is the sequent at \(w\) and \(S_i\) the sequent at \(wi\).
  A proof is a preproof in which any infinite branch has infinitely many progressing nodes.
\end{definition}

\begin{figure}
	\centering
	\begin{tikzpicture}[scale=0.8]
		\filldraw[gray!50] (0,-0.5) -- (3.5,2.5) -- (-3.5,2.5) -- cycle;
		\filldraw (0,0) circle (2pt);

		\filldraw (0,1) circle (2pt); \draw (0,0) -- (0,1);

		\filldraw[gray!50] (-3,2.5) -- (-4,4.5) -- (-2,4.5) -- cycle;
		\filldraw[gray!50] (-1,2.5) -- (-2,3.5) -- (0,3.5) -- cycle;
		\filldraw[gray!50] (2,2.5) -- (0,4.5) -- (4,4.5) -- cycle;
    \filldraw (-2,2) circle (2pt); \draw (0,1) -- (-2,2);
    \filldraw (2,2) circle (2pt); \draw (0,1) -- (2,2);

		\filldraw (-3.1,2.9) rectangle (-2.9,3.1); \draw (-2,2) -- (-3,3);
		\filldraw (-1.1,2.9) rectangle (-0.9,3.1); \draw (-2,2) -- (-1,3);
		\filldraw (1.9,2.9) rectangle (2.1,3.1); \draw (2,2) -- (2,3);

		\filldraw (-3,4) circle (2pt); \draw (-3,3) -- (-3,4); 
		\node at (-3,5) {\large\(\vdots\)};
		\filldraw (1,4) circle (2pt); \draw (2,3) -- (1,4); 
		\filldraw (3,4) circle (2pt); \draw (2,3) -- (3,4); 
	\end{tikzpicture}
	\caption{Structure of proofs in local progress calculi}
  \label{fig:fragments}
  \vspace{-.5cm}
  \separator
\end{figure}
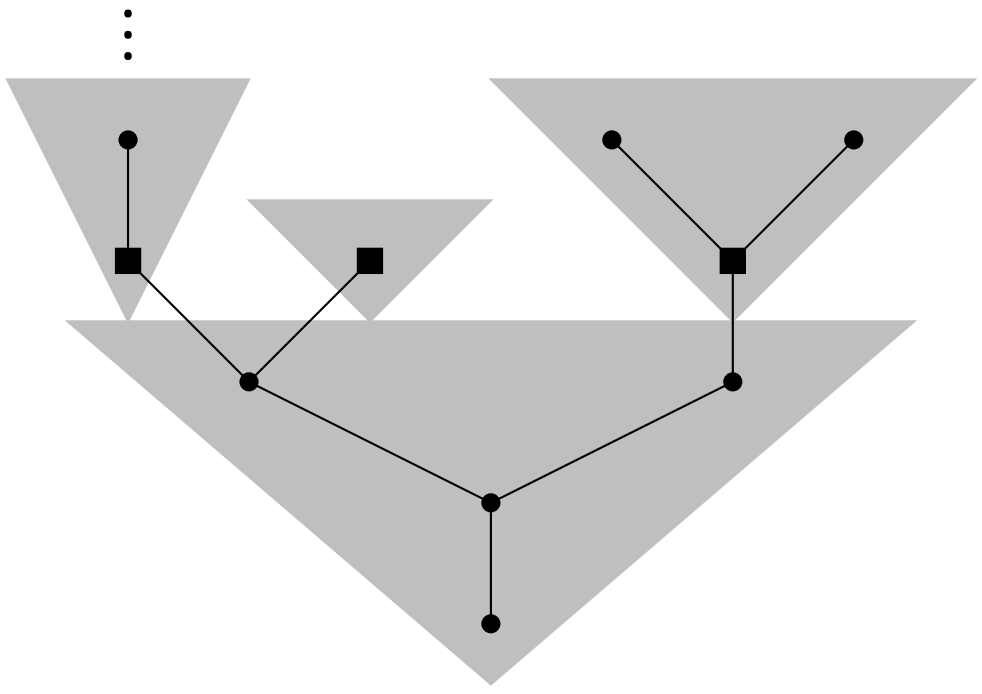

We will write \(\mathcal{G} \vdash S\) to mean that \(S\) is provable in \(\mathcal{G}\) and \(\pi \vdash_{\mathcal{G}} S\) to mean that \(\pi\) is a proof of \(S\) in \(\mathcal{G}\), omitting the subscript \(_\mathcal{G}\) when it is clear from context.
In a proof we will write
\[
  \AxiomC{\(S_0\)}
  \AxiomC{\(\ldots\)}
  \AxiomC{\(S_{n-1}\)}
  \doubleLine
  \RightLabel{\(R_0 + \cdots + R_k\)}
  \TrinaryInfC{\(S\)}
  \DisplayProof
\]
to abbreviate multiple applications of the rules \(R_0,\ldots,R_k\) from the sequents \(S_0,\ldots,S_{n-1}\) to obtain sequent \(S\).
In a proof we will also write
\[
  \AxiomC{\(\hspace{1cm}S\hspace{1cm}\)}
  \dashedLine
  \UnaryInfC{\(S'\)}
  \DisplayProof
\]
where \(S = S'\), i.e., \(S'\) is just a rewriting of \(S\).
Given a proof \(\pi\) in \(\mathcal{G}\) we will define its main local fragment as the finite tree obtained from cutting the tree at the first progressing nodes from the root (in particular removing the progressing nodes).
Figure~\ref{fig:fragments} shows what a proof in a local progress calculus looks like.
The gray triangle at the bottom is the main local fragment, while the circular nodes are non-progressing nodes and the square nodes progressing nodes.
The \emph{local height of \(\pi\)}, denoted \(\lhg(\pi)\), is the height of its main local fragment.
The \emph{local rules of \(\pi\)}, denoted \(\lRul(\pi)\), is the set of rules occurring in the main local fragment.
We will say that \(\pi\) is \emph{locally \(R\)-free} if \(R \not \in\lRul(\pi)\).
We note that if \(\mathcal{G}\) is a wellfounded calculus the notion of local height agrees with the usual notion of height and the local rules is the set of rules occurring in the proof.

Given a local progress calculus \(\mathcal{G} = (\mathcal{R},(L_R)_{R \in \mathcal{R}})\) and a rule \(R'\) we define \(\mathcal{G} + R'\) as the local progress calculus with rules \(\mathcal{R} \union \set{R'}\) and \(L_{R'}\) the constant function returning \(\varnothing\).
Thanks to extensions we can introduce the notion of derivation.
\begin{definition}
  Given a local progress sequent calculus \(\mathcal{G}\), a set of sequents \(\mathcal{S}\), and a sequent \(S\) we say that \(\rho\) is a \emph{derivation of \(S\) from assumptions in \(\mathcal{S}\) in \(\mathcal{G}\)} if \(\rho\) is a proof of \(S\) in the calculus \(\mathcal{G} + \mathcal{S}\).
\end{definition}
A derivation \(\rho\) of \(S\) from assumptions in \(\mathcal{S}\) will be pictorically denoted as
\[
  \AxiomC{\(\mathcal{S}\)}
  \noLine
  \UnaryInfC{\(\rho\)}
  \noLine
  \UnaryInfC{\(S\)}
  \DisplayProof
\]

Rules can interact with local progress calculi in different ways, the following definition introduces some of these ways and the theorem below shows that some of them are equivalent.

\begin{definition}\label{def:prop-of-rules}
  Let \(\mathcal{G}\) be a sequent calculus and \(R\) be a rule.
  We say that
  \begin{enumerate}
    \item \(R\) is \emph{admissible} in \(\mathcal{G}\) if for any instance \((S_0,\ldots,S_{n-1},S) \in R\) we have that \(\pi_i \vdash_{\mathcal{G}} S_i\) for \(i < n\) implies the existence of \(\pi \vdash_{\mathcal{G}} S\).
      In addition we say that \(R\) is \emph{admissible preserving local height} if \(\lhg(\pi) \leq \max_{i < n}\lhg(\pi_i)\) and
        \emph{admissible preserving local rules} if \(\lRul(\pi) \subseteq \Union_{i < n}\lRul(\pi_i)\).
    \item \(R\) is \emph{eliminable} in \(\mathcal{G}\) if \(\mathcal{G} + R\vdash S\) implies \(\mathcal{G} \vdash S\).
    \item \(R\) is \emph{derivable} in \(\mathcal{G}\) if for every instance \((S_0,\ldots,S_{n-1},S) \in R\) we have that there is a derivation of \(S\) from \(\set{S_0,\ldots,S_{n-1}}\) in \(\mathcal{G}\).
    \item \(R\) is \emph{locally admissible} in \(\mathcal{G}\) if for any instance \((S_0,\ldots,S_{n-1},S) \in R\) we have that if there are locally \(R\)-free \(\pi_i \vdash_{\mathcal{G} + R} S_i\)  for \(i < n\) then there is a locally \(R\)-free \(\pi \vdash_{\mathcal{G} + R} S\).
    \item An \(n\)-ary rule \(R\) is \emph{\(i\)-invertible}  in \(\mathcal{G}\) (where \(i < n\)) if the rule
      \(
        \set{(S,S_i) \mid (S_0,\ldots,S_{n-1},S) \in R}
      \)
      is admissible.
      \(R\) is \emph{invertible} if it is \(i\)-invertible for each \(i < n\).
  \end{enumerate}
We will talk about invertibility preserving local height and/or local rules with the obvious meaning.
\end{definition}
Given an admissible rule \(R\) in \(\mathcal{G}\), an instance \((S_0,\ldots,S_{n-1},S) \in R\) and proofs \(\pi_i \vdash_{\mathcal{G}} S_i\) for \(i < n\), we will write \(R(\pi_0,\ldots,\pi_{n-1})\) to mean a proof of \(S\) in \(\mathcal{G}\) that exists by admissibility.
For the invertibility of a rule \(R\) we will write instead \(\inv{R}(\pi)\).

Note that derivability of a rule implies its eliminability just by replacing every instance of the rule by the corresponding derivation.
To relate the other notions,  there is the following key result of local progress proof theory (for details see~\cite{coalgebraic}).

\begin{theorem}\label{local-adm-and-eliminability}
  Let \(\mathcal{G}\) be a local progress sequent calculus, then \(R\) is eliminable in \(\mathcal{G}\) iff \(R\) is locally admissible in \(\mathcal{G}\).
  If \(\mathcal{G}\) is wellfounded, then both are equivalent to \(R\) is admissible in \(\mathcal{G}\).
\end{theorem}

Finally, sometimes we will need to work with non-wellfounded proofs that have a particular finite representation.
To define this notion we introduce the notion of trees with backedges.
A \emph{tree with backedges} is an ordered pair \(\tau = (T,(\cdot)^\circ)\) such that \(T\) is a finite tree and \((\cdot)^\circ\) is a function from a subset of the leaves of \(T\) to the nodes of \(T\) such that if \(w\) is in the domain then \(w^\circ < w\), the nodes in the domain of \((\cdot)^\circ\) are called \emph{repeat nodes}.
The set of repeated notes of \(T\) is denoted as \(\rep(T)\).

\begin{definition}
  Given a local progress calculus \(\mathcal{G} = (\mathcal{R}, (L_R)_{R \in \mathcal{R}})\), a \emph{cyclic preproof in \(\mathcal{G}\)} is a tree with backedges \(\pi = (T, (\cdot)^\circ)\) on \(\text{Seq} \times \mathcal{R}\) such that for any non-repeat node \(w\) with immediate successors \(w0\), \ldots, \(w(n-1)\), we have that \((S_0,\ldots,S_{n-1},S) \in R\), where \(S\) is the sequent at \(w\),  \(R\) is the rule at \(w\) and \(S_i\) is the sequent at \(wi\),
    and for any repeat node \(w\), \(w\) and \(w^\circ\) have the same sequent and rule.
    A \emph{cyclic proof in \(\mathcal{G}\)} is a cyclic preproof such that for any repeat node \(w\) there is a progressing node in \((w^\circ,w]\).
\end{definition}
In cyclic preproofs we will annotate repeat nodes with the word \(\rep\) at the right, instead of the rule at the node.

\subsection{Game Theory}
We need some basic notions and results in combinatorial game theory.
We start with the definition of a game.

\begin{definition}
  A \emph{ruleset} is a tuple \(\mathscr{G} = (P,\leadsto, P_{\pI})\) such that
  \begin{enumerate}
    \item \(P\) is a set whose elements are called \emph{positions},
    \item \(\leadsto\) is a binary relation on \(P\), for \(G \in P\) the elements of \(\set{G' \mid G \leadsto G'}\) are called the \emph{moves at \(G\)},
    \item \(P_{\pI} \subseteq P\) whose elements are called \emph{positions of Player \(\pI\)}, the elements of \(P_{\pII} = P \setminus P_{\pI}\) are called \emph{positions of Player \(\pII\)}.
  \end{enumerate}
  A \emph{game} is a pair \((\mathscr{G},G)\) where \(\mathscr{G}\) is a ruleset and \(G\) is a position of \(\mathscr{G}\).
  Such a pair will usually be denoted as \(\mathscr{G} @ G\) or just \(G\) if \(\mathscr{G}\) is clear from context.
\end{definition}

In the following definition we explain how games are played and won.

\begin{definition}
  Given a game \(\mathscr{G} @ G\) we define:
  \begin{enumerate}
    \item A \emph{finite run} of \(\mathscr{G} @ G\) is a non-empty sequence \((G_i)_{i < k}\) where \(k \in \mathbb{N} \setminus \set{0} \) such that \(G_0 = G\) and \(G_i \leadsto G_{i+1}\) for \(i + 1 < k\).
      The set of finite runs of \(\mathscr{G} @ G\) is denoted as \(\run_{<\omega}(\mathscr{G} @ G)\) or \(\run_{<\omega}(G)\) if the ruleset is clear from context.
    \item An \emph{infinite run} of \(\mathscr{G} @ G\) is a sequence \((G_i)_{i < \omega}\) such that \(G_0 = G\) and \(G_i \leadsto G_{i+1}\) for \(i < \omega\).
      The set of infinite runs of \(\mathscr{G} @ G\) is denoted as \(\run_{\omega}(\mathscr{G} @ G)\) or \(\run_{\omega}(G)\) if the ruleset is clear from context.
    \item A \emph{run} of \(\mathscr{G} @ G\) is a finite or infinite run of \(\mathscr{G} @ G\).
      The set of runs of \(\mathscr{G} @ G\) is denoted as \(\run(\mathscr{G} @ G)\) or \(\run(G)\) if the ruleset is clear from context.
    \item A \emph{play} of \(\mathscr{G} @ G\) is just a maximal run of \(\mathscr{G} @ G\), i.e., it is a run \((G_i)_{i < K}\) such that either \(K = \omega\) or \(K \in \mathbb{N} \setminus \set{0}\) and there are no possible moves at \(G_{K-1}\).
    A finite play is \emph{won by \(\pI\)} (resp.\ \(\pII\)) if its last element belongs to \(P_\pII\) (resp.\ \(P_\pI\)).\qedhere
  \end{enumerate}
  Given a run \(w = (G_0,\ldots,G_{k-1})\) we will write \(\hat{w} = G_{k-1}\), i.e., \(\hat{w}\) denotes the last position of the run.
\end{definition}

Finally, we can introduce the notion of strategy.
A strategy is a function that tells a player which move to play in each position, based on the history of the game.

\begin{definition}
  A (positional) strategy for \(\pI\) in a game \(\mathscr{G}@G\) is a function
  \[
    s : \set{G \in P_{\pI} \mid \text{exists }G' \text{ s.t. }G \leadsto G'} \longrightarrow P
  \]
  such that for any \(G \in \domain(s)\) we have that \(G \leadsto s(G)\).
  Strategies for \(\pII\) are defined similarly.

  For a strategy \(s_{\pI}\) for \(\pI\) and a run \((G_i)_{i < k}\) of \(\mathscr{G} @ G\), we say that \((G_i)_{i < k}\) is \emph{\(s_{\pI}\)-consistent} if for any \(i < k - 1\) such that \(G_i \in P_{\pI}\) we have that \(G_{i+1} = s_{\pI}(G_i)\).
  Consistent runs for strategies of \(\pII\) are defined similarly.
  For a strategy \(s\) (of player \(\pI\) or \(\pII\)), the set of \(s\)-consistent (finite, infinite) runs is denoted as \(\run(G | s)\) (\(\run_{<\omega}(G | s)\), \(\run_{\omega}(G | s)\)).

  A strategy \(s\) for \(\pI\) is said to be a \emph{winning strategy in the game \(\mathscr{G} @ G\)} if every \(s\)-consistent play of \(\mathscr{G} @ G\) is won by \(\pI\).
  Winning strategies for \(\pII\) are defined similarly.
\end{definition}

Finally, we want to introduce a class of well-behaved games.
All the games we are going to consider belong to this class.

\begin{definition}
  Given two games \(G, G'\) we say that \(G'\) is a \emph{subgame} of \(G\) if \(G = G'\) or \(G \leadsto^+ G'\), where \(\leadsto^+\) is the transitive closure of \(\leadsto\).
A game \(\mathscr{G} @ G\) is called \emph{short} if \(\mathscr{G} @ G\) has finitely many different subgames, and \(\mathscr{G} @ G\) has no infinite runs.
\end{definition}

Note that the second condition implies that \(\leadsto\) on the subgames of \(G\) is conversely wellfounded and together with the first condition it is a finite conversely wellfounded relation on the subgames of \(G\).
We conclude the section with a fundamental theorem of combinatorial game theory.
\begin{theorem}[Determinacy of short games~\cite{Zermelo1913}]
  For any short game exactly one of the players has a winning strategy.
\end{theorem}

\section{Proof theory for GLP}\label{sec:proof-theory-GLP}

In this section we define a \emph{Gentzen-style} (i.e., non-labelled, non-nested, etc) sequent calculus for \(\GLP\).
In the next section we will show that the calculus is analytic, so if a sequent is provable then it is possible to find a proof just using subformulas of the sequent.
Nevertheless, we will also show that cut is not eliminable.
For now we will content ourselves with just introducing the calculus and show its equivalence (in the presence of arbitrary cuts) to the Hilbert presentation of \(\GLP\).

\subsection{The sequent calculus}

A \emph{sequent} is an ordered pair \((\Gamma, \Delta)\) of finite multisets of formulas.
The sequent \((\Gamma, \Delta)\) is usually denoted as \(\Gamma \Rightarrow \Delta\).
A sequent \(\Gamma \Rightarrow \Delta\) is said to be a \emph{set-sequent} if \(\Gamma,\Delta\) are multisets without repetitions, i.e., each element of \(\Gamma\) occurs exactly once and each element of \(\Delta\) occurs exactly once.
Given two sequents \(\Gamma \Rightarrow \Delta\), \(\Gamma' \Rightarrow \Delta'\) we will write \((\Gamma \Rightarrow \Delta) \subseteq (\Gamma' \Rightarrow \Delta')\) if for any formula \(\phi\), \(\phi \in \Gamma\) implies \(\phi \in \Gamma'\) and \(\phi \in \Delta\) implies \(\phi \in \Delta'\).
Note that for containment we do not take repetitions into account, so \((\phi,\phi \Rightarrow \psi) \subseteq (\phi \Rightarrow \psi)\) (and at the same time \((\phi \Rightarrow \psi) \subseteq (\phi,\phi \Rightarrow \psi)\) so for sequents \(S \subseteq S' \subseteq S\) does not imply \(S = S'\), although for set-sequents the implication holds).

Given a multiset of formulas \(\Sigma\) we will write \(\nec_i \Sigma\) to mean the multiset obtained from \(\Sigma\) by adding \(\nec_i\) in front of each formula.
We will write \(\necd \Sigma\) to mean the multiset \(\Sigma,\nec \Sigma\).
In case \(\phi\) is a formula we will write \(\necd_i \phi\) to mean the multiset \(\set{\phi, \nec_i \phi}\).
Note that \(\necd_i \phi\) is not a formula, but \(\bigwedge \necd_i \phi\) or \(\bigvee \necd_i \phi\) is.

The rules that we will use to define the wellfounded sequent calculus for \(\GLP\) are displayed in Figure~\ref{fig:rules-gGLP}.
The displayed formula at the conclusion of \((\toL)\), \((\toR)\) and \((\modal[n]{\GLP})\) is called the \emph{principal formula} (of the rule instance).
The formula \(\nec_n \phi\) at the premise of \((\modal[n]{\GLP})\) is called the \emph{diagonal formula} (of the rule instance) and the formulas of \(\set{\nec_i \Sigma_i}_{i \leq n}, \set{\nec_i \Theta_i}_{i < n}\) in the conclusion are called \emph{auxiliary formulas} (of the rule instance).
The formulas of \(\Gamma, \Delta\) in \((\ax)\), \((\botL)\), \((\modal[n]{\GLP})\) are called \emph{weakening formulas} (of the rule instance).
Note that one can delete or add weakening formulas from a rule instance and the rule instance will still belong to the same rule.
In the next section, we will show that these rules do not suffice: we need to add the cut rule, however only \emph{analytic cuts} will be necessary.

\begin{figure}
  \begin{align*}
    &\AxiomC{\(\)}
    \RightLabel{\(\ax\)}
    \UnaryInfC{\(p, \Gamma \Rightarrow p, \Delta\)}
    \DisplayProof
    &&\AxiomC{\(\)}
    \RightLabel{\(\botL\)}
    \UnaryInfC{\(\bot, \Gamma \Rightarrow \Delta\)}
    \DisplayProof
    \quad
    \AxiomC{\(\Gamma \Rightarrow \Delta\)}
    \RightLabel{\(\botR\)}
    \UnaryInfC{\(\Gamma \Rightarrow \Delta, \bot\)}
    \DisplayProof
  \end{align*}
  \begin{align*}
    &\AxiomC{\(\psi, \Gamma \Rightarrow \Delta\)}
    \AxiomC{\(\Gamma \Rightarrow \phi, \Delta\)}
    \RightLabel{\(\toL\)}
    \BinaryInfC{\(\phi \to \psi, \Gamma \Rightarrow \Delta\)}
    \DisplayProof
    &&\AxiomC{\(\phi, \Gamma \Rightarrow \psi, \Delta\)}
    \RightLabel{\(\toR\)}
    \UnaryInfC{\(\Gamma \Rightarrow \phi \to \psi, \Delta\)}
    \DisplayProof
  \end{align*}
  \[
    \AxiomC{\(\set{\necd_i \Sigma_i}_{i \leq n}, \nec_n \phi \Rightarrow  \phi, \set{\nec_i \Theta_i}_{i < n}\)}
    \RightLabel{\(\modal[n]{\GLP}\)}
    \UnaryInfC{\(\set{\nec_i \Sigma_i}_{i \leq n}, \Gamma \Rightarrow \nec_n \phi, \set{\nec_i \Theta_i}_{i < n}, \Delta\)}
    \DisplayProof
  \]

  \caption{Rules of \(\g{\GLP}\)}
  \label{fig:rules-gGLP}
  \vspace{-.5cm}
  \separator
\end{figure}

\begin{definition}
  We define the sequent calculus \(\g{\GLP}\) as the wellfounded sequent calculus given by the rules of Figure~\ref{fig:rules-gGLP}.
\end{definition}

In the presence of the rules \((\toL)\), \((\toR)\), \((\botL)\), \((\botR)\) the remaining propositional rules
\[
  \AxiomC{\(\Gamma \Rightarrow \phi, \Delta\)}
  \RightLabel{\(\negL\)}
  \UnaryInfC{\(\neg \phi, \Gamma \Rightarrow \Delta\)}
  \DisplayProof
  \qquad
  \AxiomC{\(\phi, \psi, \Gamma \Rightarrow \Delta\)}
  \RightLabel{\(\wedgeL\)}
  \UnaryInfC{\(\phi \wedge \psi, \Gamma \Rightarrow \Delta\)}
  \DisplayProof
  \qquad
  \AxiomC{\(\Gamma \Rightarrow \phi, \Delta\)}
  \AxiomC{\(\Gamma \Rightarrow \psi, \Delta\)}
  \RightLabel{\(\wedgeR\)}
  \BinaryInfC{\(\Gamma \Rightarrow \phi \wedge \psi, \Delta\)}
  \DisplayProof
\]

\[
  \AxiomC{\(\phi, \Gamma \Rightarrow \Delta\)}
  \RightLabel{\(\negR\)}
  \UnaryInfC{\(\Gamma \Rightarrow \neg \phi, \Delta\)}
  \DisplayProof
  \qquad
  \AxiomC{\(\phi, \Gamma \Rightarrow\Delta\)}
  \AxiomC{\(\psi, \Gamma \Rightarrow \Delta\)}
  \RightLabel{\(\veeL\)}
  \BinaryInfC{\(\phi \vee \psi,\Gamma \Rightarrow  \Delta\)}
  \DisplayProof
  \qquad
  \AxiomC{\( \Gamma \Rightarrow \phi, \psi,\Delta\)}
  \RightLabel{\(\veeR\)}
  \UnaryInfC{\(\Gamma \Rightarrow \phi \vee \psi, \Delta\)}
  \DisplayProof
\]
are derivable, and thus we will freely use them as if they were rules of the calculus.
Additionally, even if the axiomatic rule is restricted to propositional variables, we can show that the extended version of the rule is derivable.

\begin{lemma}
  The rule
  \[
    \AxiomC{\(\)}
    \RightLabel{\(\Ax\)}
    \UnaryInfC{\(\phi, \Gamma \Rightarrow \phi, \Delta\)}
    \DisplayProof
  \]
  is derivable in \(\g{\GLP}\).
\end{lemma}
\begin{proof}
   By induction on \(|\phi|\).
\end{proof}

A sequent \(\Gamma \Rightarrow \Delta\) is called \emph{extended axiomatic} if \(\bot \in \Gamma\) or if \(\Gamma \cap \Delta \neq \varnothing\), i.e., if it is an instance of \((\Ax)\) or \((\botL)\).
We display some common structural rules in Figure~\ref{fig:structural-rules}.
The following lemma states that \(\g{\GLP}\) has some good structural properties.

\begin{figure}
  \begin{align*}
    &\AxiomC{\(\Gamma \Rightarrow \Delta\)}
    \RightLabel{\(\wk\)}
    \UnaryInfC{\(\Gamma, \Gamma' \Rightarrow \Delta, \Delta'\)}
    \DisplayProof
    &&\AxiomC{\(\phi,\phi, \Gamma \Rightarrow \Delta\)}
    \RightLabel{\(\ctr\)}
    \UnaryInfC{\(\phi, \Gamma\Rightarrow \Delta\)}
    \DisplayProof
    \quad
    \AxiomC{\(\Gamma \Rightarrow \phi,\phi, \Delta\)}
    \RightLabel{\(\ctr\)}
    \UnaryInfC{\(\Gamma \Rightarrow \phi, \Delta\)}
    \DisplayProof
  \end{align*}
  \[
    \AxiomC{\(\Gamma \Rightarrow \Delta, \chi\)}
    \AxiomC{\(\chi, \Gamma \Rightarrow \Delta\)}
    \RightLabel{\(\cut\)}
    \BinaryInfC{\(\Gamma \Rightarrow \Delta\)}
    \DisplayProof
  \]

  \caption{Structural rules}
  \label{fig:structural-rules}
  \vspace{-.5cm}
  \separator
\end{figure}

\begin{lemma}
  In \(\g{\GLP}\) and \(\g{\GLP} + \cut\) we have the following.
  \begin{enumerate}
    \item \((\wk)\) is admissible preserving height.
    \item \((\botR)\), \((\toL)\) and \((\toR)\) are invertible preserving height.
    \item \((\ctr)\) is admissible preserving height.
  \end{enumerate}
\end{lemma}
\begin{proof}
  The proof can be found in Appendix~\ref{sec:definition-of-auxilary-functions}.
\end{proof}

\subsection{Correspondence to Hilbert calculus}
As usual, using the cut rule it is possible to show that \(\GLP\) and \(\g{\GLP} + \cut\) are equivalent.
The first part of the correspondence is shown in the following lemma.

\begin{lemma}
  \label{lm:from-hilbert-to-sequent}
  Let \(\GLP \vdash \phi\), then \(\g{\GLP} + \cut \vdash { \Rightarrow \phi}\).
\end{lemma}
\begin{proof}
  It suffices to show that the set \(\set{\phi \mid \g{\GLP} + \cut \vdash {\Rightarrow\phi}}\) contains the axioms of \(\GLP\) and is closed under modus ponens and necessitation of \(\nec_0\).
  We show that it contains the axioms with the following proofs.

  \[
    \AxiomC{}
    \RightLabel{\(\Ax\)}
    \UnaryInfC{\( { \nec_i (\phi \to \psi), \necd_i \phi, \nec_i \psi \Rightarrow \phi, \psi}\)}
    \AxiomC{}
    \RightLabel{\(\Ax\)}
    \UnaryInfC{\( { \psi, \nec_i (\phi \to \psi), \necd_i \phi, \nec_i \psi \Rightarrow \psi}\)}
    \RightLabel{\(\toL\)}
    \BinaryInfC{\( { \necd_i (\phi \to \psi), \necd_i \phi, \nec_i \psi \Rightarrow \psi}\)}
    \RightLabel{\(\modal[i]{\GLP}\)}
    \UnaryInfC{\( { \nec_i (\phi \to \psi), \nec_i \phi \Rightarrow  \nec_i \psi}\)}
    \doubleLine
    \RightLabel{\(\toR\)}
    \UnaryInfC{\( { \Rightarrow \nec_i (\phi \to \psi) \to \nec_i \phi \to \nec_i \psi}\)}
    \DisplayProof
  \]
  \vspace{0.3cm}
  \[
    \AxiomC{}
    \RightLabel{\(\Ax\)}
    \UnaryInfC{\( { \nec_i (\nec_i \phi \to \phi), \nec_i \phi \Rightarrow \phi, \nec_i \phi}\)}
    \AxiomC{}
    \RightLabel{\(\Ax\)}
    \UnaryInfC{\( { \phi, \nec_i (\nec_i \phi \to \phi), \nec_i \phi \Rightarrow \phi}\)}
    \RightLabel{\(\toL\)}
    \BinaryInfC{\( { \necd_i (\nec_i \phi \to \phi), \nec_i \phi \Rightarrow \phi}\)}
    \RightLabel{\(\modal[i]{\GLP}\)}
    \UnaryInfC{\( {\nec_i (\nec_i \phi \to \phi) \Rightarrow \nec_i \phi}\)}
    \RightLabel{\(\toR\)}
    \UnaryInfC{\( {\Rightarrow \nec_i (\nec_i \phi \to \phi) \to \nec_i \phi}\)}
    \DisplayProof
  \]
  \vspace{0.3cm}
  \[
    \AxiomC{}
    \RightLabel{\(\Ax\)}
    \UnaryInfC{\(\nec_i \neg \phi, \nec_j \pos_i \phi \Rightarrow \nec_i \neg \phi\)}
    \RightLabel{\(\negR\)}
    \UnaryInfC{\(\nec_j \pos_i \phi \Rightarrow \nec_i \neg \phi, \pos_i \phi\)}
    \RightLabel{\(\modal[j]{\GLP}\)}
    \UnaryInfC{\(\Rightarrow \nec_i \neg \phi, \nec_j \pos_i \phi\)}
    \RightLabel{\(\negL\)}
    \UnaryInfC{\(\pos_i \phi \Rightarrow \nec_j \pos_i \phi\)}
    \RightLabel{\(\toR\)}
    \UnaryInfC{\(\Rightarrow \pos_i \phi \to \nec_j \pos_i \phi\)}
    \DisplayProof
    \qquad
    \AxiomC{\(\)}
    \RightLabel{\(\Ax\)}
    \UnaryInfC{\(\necd_i \phi, \nec_j \phi \Rightarrow  \phi\)}
    \RightLabel{\(\modal[j]{\GLP}\)}
    \UnaryInfC{\(\nec_i \phi \Rightarrow \nec_j \phi\)}
    \RightLabel{\(\toR\)}
    \UnaryInfC{\( \Rightarrow \nec_i \phi \to \nec_j \phi\)}
    \DisplayProof
  \]
  where we used that \(i < j\).

  Let us show that the set is closed under \((\MP)\), so assume \(\pi \vdash {\Rightarrow \phi \to \psi}\) and \(\tau \vdash {\Rightarrow \phi}\) in \(\g{\GLP} + \cut\).
  Then the desired proof is
  \[
    \AxiomC{\(\wk(\tau)\)}
    \noLine
    \UnaryInfC{\(\Rightarrow \phi, \psi\)}
    \AxiomC{\(\inv{\toR}(\pi)\)}
    \noLine
    \UnaryInfC{\(\phi \Rightarrow \psi\)}
    \RightLabel{\(\cut\)}
    \BinaryInfC{\(\Rightarrow \psi\)}
    \DisplayProof
  \]
  Finally, to show that the set is closed under \((\NEC[0])\), assume that \(\pi \vdash {\Rightarrow \phi}\) in \(\g{\GLP} + \cut\).
  Then
  \[
    \AxiomC{\(\wk(\pi)\)}
    \noLine
    \UnaryInfC{\(\nec_0 \phi \Rightarrow \phi\)}
    \RightLabel{\(\modal[0]{\GLP}\)}
    \UnaryInfC{\(\Rightarrow \nec_0 \phi\)}
    \DisplayProof
  \]
  is the desired proof.
\end{proof}

To show the opposite direction we first need to define how to understand sequents as formulas.
As usual, given a sequent \(S = \Gamma \Rightarrow \Delta\) we define the formula
\[
  S^\flat = \bigwedge \Gamma \to \bigvee \Delta.
\]
Given a rule \(R\) we will say that it is \emph{sound} if for any rule instance \((S_0,\ldots,S_{k-1},S) \in R\) we have that \(\GLP \vdash S^\flat_i\) for \(i < k\) implies \(\GLP \vdash S^\flat\).

\begin{lemma}
  The rules of \(\g{\GLP} + \cut\) are sound.
\end{lemma}
\begin{proof}
  Let \(R\) be a rule of \(\g{\GLP}\).
  If \(R\) is one of \((\ax)\), \((\botL)\), \((\botR)\), \((\toL)\), \((\toR)\) or \((\cut)\) we proceed as follows.
  For any instance \((S_0,\ldots,S_{k-1},S)\) we have that \(\bigwedge_{i < k} S^\flat_i \to S^\flat\) is a propositional tautology, so \(\GLP \vdash \left(\bigwedge_{i < k} S^\flat_i\right) \to S^\flat\) from which the desired result trivially follows.

  Finally, assume that \(R = (\modal[n]{\GLP})\) and we have an instance
  \[
    \AxiomC{\(\set{\necd_i \Sigma_i}_{i \leq n}, \nec_n \phi \Rightarrow  \phi, \set{\nec_i \Theta_i}_{i < n}\)}
    \RightLabel{\(\modal[n]{\GLP}\)}
    \UnaryInfC{\(\set{\nec_i \Sigma_i}_{i \leq n}, \Gamma \Rightarrow \nec_n \phi, \set{\nec_i \Theta_i}_{i < n}, \Delta\)}
    \DisplayProof
  \]
  Then we have the following reasoning.
  \begin{align*}
    & \bigwedge \set{\necd_i \Sigma_i}_{i \leq n} \wedge \nec_n \phi \to  \phi \vee \bigvee \set{\nec_i \Theta_i}_{i < n},
    &&\text{by assumption}, \\
    & \bigwedge \set{\necd_i \Sigma_i}_{i \leq n} \wedge \bigwedge \set{\pos_i \neg \Theta_i}_{i < n} \to (\nec_n \phi \to \phi),
    &&\text{by propositional reasoning}, \\
    & \bigwedge \set{\nec_n \necd_i \Sigma_i}_{i \leq n} \wedge \bigwedge \set{\nec_n\pos_i \neg \Theta_i}_{i < n} \to \nec_n(\nec_n \phi \to \phi),
    &&\text{by \((\NEC)\) and \((\Kax)\)}, \\
    & \bigwedge \set{\nec_i \Sigma_i}_{i \leq n} \wedge \bigwedge \set{\nec_n\pos_i \neg \Theta_i}_{i < n} \to \nec_n(\nec_n \phi \to \phi),
    &&\text{by \((4)\), \((\Max)\) and Lemma~\ref{GLP-internalized-completeness}}, \\
    & \bigwedge \set{\nec_i \Sigma_i}_{i \leq n} \wedge \bigwedge \set{\pos_i \neg \Theta_i}_{i < n} \to \nec_n(\nec_n \phi \to \phi),
    &&\text{by \((\Cax^{\pos})\)}, \\
    & \bigwedge \set{\nec_i \Sigma_i}_{i \leq n} \wedge \bigwedge \set{\pos_i \neg \Theta_i}_{i < n} \to \nec_n\phi,
    &&\text{by \((\Lax)\)}, \\
    & \bigwedge \set{\nec_i \Sigma_i}_{i \leq n} \wedge \bigwedge \Gamma \to \nec_n\phi \vee \bigvee \set{\nec_i\Theta_i}_{i < n} \vee \bigvee \Delta,
    &&\text{by propositional reasoning}.
  \end{align*}
  As desired.
\end{proof} 

Thanks to this lemma we can establish the desired correspondence.

\begin{theorem}
  For any sequent \(S\) we have that \(\GLP \vdash S^\flat\) if and only if \(\g{\GLP}+\cut \vdash S\).
\end{theorem}
\begin{proof}
  To show the if direction it suffices to use induction on the height of the \(\g{\GLP}+\cut\) proof and use the soundness of the rules.
  For the only if direction notice that for any sequent \(\Gamma \Rightarrow \Delta\) we obtain from Lemma~\ref{lm:from-hilbert-to-sequent} that \(\g{\GLP} + \cut \vdash { \Rightarrow \bigwedge \Gamma \to \bigvee \Delta}\).
  Then using invertibility of the propositional rules\footnote{As the propositional rules are derivable with \((\botL), (\botR), (\toL), (\toR)\) and all these rules are invertible we will have that all the propositional rules are invertible.} in \(\g{\GLP} + \cut\) we obtain the desired \(\g{\GLP} + \cut \vdash \Gamma \Rightarrow \Delta\).
\end{proof}

\subsection{Fragments}

For technical purposes it will be convenient to understand \(\GLP\) as the limit of a hierarchy of logics \((\GLP_l)_{l < \omega}\) where more modalities are added in each step.

\begin{definition}
  We define language \(\mathcal{L}_{< l}\) for \(l \leq \omega\) as the one given by the following Backus-Naur form:
  \[
    \phi := p \mid \bot \mid \phi \to \phi \mid \nec_i \phi
  \]
  where \(p \in \var\) and \(i < l\).

  We also define the following sets of formulas:
  \begin{multicols}{2}
  \begin{enumerate}
    \item \((\Kax[l])\) \(\nec_i (\phi \to \psi) \to \nec_i \phi \to \nec_i \psi\) for \(i < l\).
    \item \((\Lax[l])\) \(\nec_i (\nec_i \phi \to \phi) \to \nec_i \phi\) for \(i < l\).
    \item \((\Cax[l]^{\pos})\) \(\pos_i \phi \to \nec_j \pos_i \phi\) for \(i < j < l\).
    \item \((\Max[l])\) \(\nec_i \phi \to \nec_j \phi\) for \(i < j < l\).
  \end{enumerate}
  \end{multicols}
  Then we define the set of formulas \(\GLP_l\) to mean the smallest set of formulas containing:
  \begin{enumerate}
    \item classical propositional tautologies in the language of \(\mathcal{L}_{< l}\),
    \item the set of formulas \((\Kax[l])\), \((\Lax[l])\), \((\Cax[l]^{\pos})\), \((\Max[l])\),
  \end{enumerate}
  and closed under the rules \((\MP)\) and \((\NEC[0])\) from Definition~\ref{definition-GLP}.\footnote{The rule \((\NEC[0])\) can only be applied if \(0 < l\) since \(\mathcal{L}_{<0}\) has no \(\nec\)-formulas.}
\end{definition}
Notice that \(\GLP_0\) is classical propositional logic and \(\GLP_\omega\) is \(\GLP\).
We can define a sequent calculus for each of the logics \(\GLP_l\) for \(l \leq \omega\) by restricting the possible formulas and the modal rule.

\begin{definition}
  Given \(l \leq \omega\) we define \(\g{\GLP_l}\) as the sequent calculus in the language \(\mathcal{L}_{< l}\) with the rules \((\ax)\), \((\botL)\), \((\botR)\), \((\toL)\), \((\toR)\), \((\modal[i]{\GLP})\) for \(i < l\) from Figure~\ref{fig:rules-gGLP}.
\end{definition}

With the exact same proofs we had for \(\GLP\) we can prove the following results.

\begin{lemma}
  Let \(l \leq \omega\), \(\phi\) be an \(\mathcal{L}_{< l}\)-formula and \(\Gamma, \Delta\) be finite multisets of \(\mathcal{L}_{< l}\)-formulas.
  Then \(\g{\GLP_l} \vdash \phi, \Gamma \Rightarrow \phi, \Delta\).
\end{lemma}

\begin{lemma}
  Let \(l \leq \omega\), in \(\g{\GLP_l}\) and \(\g{\GLP_l} + \cut\) we have the following.
  \begin{enumerate}
    \item \((\wk)\) is admissible preserving height.
    \item \((\botR)\), \((\toL)\) and \((\toR)\) are invertible preserving height.
    \item \((\ctr)\) is admissible preserving height.
  \end{enumerate}
\end{lemma}

\begin{theorem}
  Let \(l \leq \omega\), for any \(\mathcal{L}_{< l}\)-sequent \(S\) we have that \(\GLP_l \vdash S^\flat\) if and only if \(\g{\GLP_l}+\cut \vdash S\).
\end{theorem}

Additionally, using that Hilbert and sequent proofs are finite, we can prove the following proposition.

\begin{proposition}\label{localalize-in-fragment}
  We have the following.
  \begin{enumerate}
    \item If \(\GLP \vdash \phi\), then there is an \(l\) with \(1 \leq l < \omega\) such that \(\GLP_l \vdash \phi\).
    \item If \(\g{\GLP} + \cut \vdash \Gamma \Rightarrow \Delta\), then there is an \(l\) with \(1 \leq l < \omega\) such that \(\g{\GLP_l} + \cut \vdash \Gamma \Rightarrow \Delta\).
  \end{enumerate}
\end{proposition}

However, it is not straightforward that if \(\phi\) is an \(\mathcal{L}_{< l}\) formula and \(\GLP \vdash \phi\) then \(\GLP_l \vdash \phi\).
The reason for this is that in a Hilbert proof of \(\phi\) there may occur formulas that are not subformulas of \(\phi\).
The same can be said for \(\mathcal{L}_{< l}\)-sequents \(S\) such that \(\g{\GLP} + \cut \vdash S\), since the rule \((\cut)\) may introduce a formula in the proof that is not a subformula of \(S\).
In the next section we will fix this by showing that if a sequent is provable it has an \emph{analytic proof}, i.e., a proof using only subformulas of the sequent.

\section{Cut restriction}\label{sec:cut-restriction}

In this section we will show two facts:
\begin{enumerate}
  \item \((\cut)\) is not eliminable in \(\g{\GLP}\).
  \item A restriction of the \((\cut)\) rule suffices to prove every \(\g{\GLP} + \cut\) sequent.
\end{enumerate}
The first result is a negative result: there is no hope of making the calculus \(\g{\GLP}\) cut-free.
On the other hand, the second is a positive amendment of the first result: even if \((\cut)\) cannot be eliminated it is possible to restrict it to a well-behaved shape.

\begin{definition}
An instance of the cut rule
\[
  \AxiomC{\(\Gamma \Rightarrow \Delta, \chi\)}
  \AxiomC{\(\chi, \Gamma \Rightarrow \Delta\)}
  \RightLabel{\(\cut\)}
  \BinaryInfC{\(\Gamma \Rightarrow \Delta\)}
  \DisplayProof
\]
is said to be
\begin{enumerate}
  \item \emph{trivial} if \(\chi \in \Gamma \cup \Delta\),
  \item \emph{analytic} if \(\chi \in \sub(\Gamma,\Delta)\),
  \item \emph{irreducible} if it is analytic and \(\chi\) is a \(\nec\)-formula.
\end{enumerate}
An instance of \((\cut)\) which is not irreducible will be called \emph{reducible}.
The rule of \((\cut)\) restricted to irreducible cuts will be denoted as \((\icut)\).
A proof will be called reducible if it has a reducible cut and irreducible otherwise.
\end{definition}

The notion of irreducibility gives the following properties straightforwardly.

\begin{proposition}[Subproof of irreducible]
  \label{irreducible-subproofs}
  Let \(l \leq \omega\), \(\pi\) be an irreducible proof in \(\g{\GLP_l} + \cut\) and \(\pi'\) a subproof of \(\pi\).
  Then \(\pi'\) is irreducible.
\end{proposition}

\begin{proposition}[Subformula property]
  Let \(R\) be a rule of \(\g{\GLP_l} + \icut\) for some \(l \leq \omega\) and \((S_0,\ldots,S_{K-1},S)\) be an instance of \(R\).
  Then \(\sub(S_k) \subseteq \sub(S)\) for \(k < K\).
  As a corollary, if \(\pi \vdash S\) is an irreducible proof in \(\g{\GLP_l} + \cut\) and \(S'\) is a sequent occurring in the proof we have that every formula of \(S'\) is in \(\sub(S)\).
\end{proposition}

The purpose of this section is to show that for any sequent \(S\), \(\g{\GLP} + \cut \vdash S\) implies \(\g{\GLP} + \icut \vdash S\); or in words that any \((\g{\GLP} + \cut)\)-provable sequent has an irreducible proof.
For this purpose it will be convenient to use the fragments \(\GLP_l\) of \(\GLP\) with \(l < \omega\).
In fact, we will show that \(\g{\GLP_l} + \cut \vdash S\) implies \(\g{\GLP_l} + \icut \vdash S\) for \(l < \omega\) and we will obtain the desired result as a corollary.
With this in mind, we take the following convention.
\begin{convention*}
For the rest of this section let \(l\) be such that \(l < \omega\).
\end{convention*}

Our first step is to define a measure that we will use to do an inductive proof.
Due to the existence of multiple modalities (and since all of them are not necessarily preserved in the application of the modal rule) this measure needs to be a bit more involved than its \(\GL\) analogue (see~\cite{ian-cut-elim, iSL-uip, becker2026solovaysconstructionproofsearch} for an analogous simpler measure for \(\GL\)).
We define the set \(\bwff[i] = \set{\nec_i \phi \mid \phi \in \mathcal{L}_{< l}}\) and given a set of formulas \(\Gamma\) we define the set of its \emph{\(\nec_i\)-subformulas} for \(i < l\) as \(\sub_{\nec_i}(\Gamma) = \sub(\Gamma) \cap \bwff[i]\).
We are ready to define the measure.

\begin{definition}
  Given an \(\mathcal{L}_{< l}\)-sequent \(\Gamma \Rightarrow \Delta\) and an \(\mathcal{L}_{< l}\)-formula \(\chi\) we define the measure
  \[
    m(\Gamma \Rightarrow \Delta; \chi) := \omega^{l}|\chi| + \sum_{i < l}\omega^{l - 1 - i}|\sub_{\nec_i}(\Gamma, \Delta, \chi) \setminus (\Gamma \cap \bwff[i])|.
  \]
  Then, given a derivation \(\rho\) we define its \emph{cut measure}, denoted \(m(\rho)\), as the multiset
   \[
    m(\rho) = \set{m(\Gamma_w \Rightarrow \Delta_w;\chi) \mid w \text{ reducible cut of }\rho \text{ with cut formula }\chi}.
  \]
  where \(\Gamma_w \Rightarrow \Delta_w\) is the sequent at node \(w\).
\end{definition}
The idea is that if we reduce the complexity of the cut formula we reduce the measure, and additionally if we maintain the complexity of the cut formula but we increase the distinct \(\nec\)-formulas that are on the left side the measure will also decrease.
However, due to the nature of \(\GLP\) this is a bit more involved.
Particularly, note that if we have a modal rule with principal \(\nec_n \phi\) formula we will erase all the \(\nec_m\)-formulas for \(n < m < l\) from the left side.
Then, in some sense, the measure advances further if it adds \(\nec_n\)-formulas on the left side for smaller \(n\), this fact is reflected in the sum which defines the measure.
The following lemmas will give a more precise intuition on how the measure works.
\begin{lemma}
  \label{propositional-step-measure}
  If \(R \in \set{(\botR),(\toL),(\toR)}\) and we have an instance
  \[
    \AxiomC{\(\Gamma_0 \Rightarrow \Delta_0\)}
    \AxiomC{\(\cdots\)}
    \AxiomC{\(\Gamma_{K-1} \Rightarrow \Delta_{K-1}\)}
    \RightLabel{\(R\)}
    \TrinaryInfC{\(\Gamma \Rightarrow \Delta\)}
    \DisplayProof
  \]
  Then \(m(\Gamma_k \Rightarrow \Delta_k; \chi) \leq m(\Gamma \Rightarrow \Delta; \chi)\) for \(k < K\).
\end{lemma}
\begin{proof}
  Clearly, the \(\omega^{l}\) coefficient of the measure stays the same, so let us show that none of the others strictly increase.
  Let \(k < K\), by the subformula property, we have that \(\sub(\Gamma_k, \Delta_k) \subseteq \sub(\Gamma, \Delta)\) so \(\sub_{\nec_i}(\Gamma_k, \Delta_k, \chi) \subseteq \sub_{\nec_i}(\Gamma, \Delta, \chi)\) for \(i < l\).
  Additionally, since none of \((\botR)\), \((\toL)\), \((\toR)\) remove \(\nec\)-formulas from conclusion to premise we have that \(\Gamma \cap \bwff[i] \subseteq \Gamma_k \cap \bwff[i]\) for \(i < l\).
  Then it is trivial that \(\sub_{\nec_i}(\Gamma_k, \Delta_k,\chi) \setminus (\Gamma_k \cap \bwff[i]) \subseteq \sub_{\nec_i}(\Gamma, \Delta, \chi) \setminus (\Gamma \cap \bwff[i])\) for \(i < l\), which gives the desired property of the measure.
\end{proof}

For the next lemma we need to introduce the notion of a maximal instance of a modal rule.

\begin{definition}
  An instance of \(\modal[n]{\GLP}\) of shape
  \[
    \AxiomC{\(\set{\necd_i \Sigma_i}_{i \leq n}, \nec_n \phi \Rightarrow \phi, \set{\nec_i \Theta_i}_{i < n}\)}
    \RightLabel{\(\modal[n]{\GLP}\)}
    \UnaryInfC{\(\set{\nec_i \Sigma_i}_{i \leq n}, \Gamma \Rightarrow \nec_n \phi, \set{\nec_i \Theta_i}_{i < n}, \Delta\)}
    \DisplayProof
  \]
  is said to be \emph{maximal} if \(\Gamma\) does not contain any \(\nec_i\)-formula for \(i \leq n\) and \(\Delta\) does not contain any \(\nec_i\)-formula for \(i < n\).
  A proof is said to be \emph{maximal} if every instance of \((\modal[n]{\GLP})\) for \(n \in \mathbb{N}\) occurring in it is maximal.
\end{definition}

\begin{lemma}
\label{modal-step-measure-reduction}
  Let \(\chi\) be a formula and
  \[
    \AxiomC{\(\set{\necd_i \Sigma_i}_{i \leq m}, \nec_m \phi \Rightarrow \phi, \set{\nec_i \Theta_i}_{i < m}\)}
    \RightLabel{\(\modal[m]{\GLP}\)}
    \UnaryInfC{\(\set{\nec_i \Sigma_i}_{i < l}, \Gamma \Rightarrow \nec_m \phi, \set{\nec_i \Theta_i}_{i < l}, \Delta\)}
    \DisplayProof
  \]
  where \(\Gamma, \Delta\) do not contain \(\nec\)-formulas, so it is a maximal instance.
  Let us denote the conclusion as \(S\) and the premise as \(S'\), then \(\nec_m \phi \not\in \nec_m \Sigma_m\) implies \(m(S'; \chi) < m(S;\chi)\).
\end{lemma}
\begin{proof}
  Clearly the \(\omega^l\)-coefficient of \(m(S';\chi)\) and \(m(S;\chi)\) are the same.
  Let us check that the \(\omega^{l-1}, \ldots, \omega^{l - m}\)-coefficients do not increase and the \(\omega^{l - 1 - m}\)-coefficient strictly decreases.
  Pick \(0 \leq i < m\), it is clear that the \(\omega^{l - 1 - i}\)-coefficient of the measure does not increase from \(S\) to \(S'\) since \(\sub(S') \subseteq \sub(S)\) and any \(\nec_i\)-formula present in the left side of \(S\) is still present in the left side of \(S'\), thanks to \(i < m\).
  For the \(\omega^{l - 1 - m}\)-coefficient we have the same with \(\nec_m\)-formulas, but additionally we know that a new \(\nec_m\)-formula that was not in the left side of \(S\) occurs in the left side of \(S'\): the diagonal formula \(\nec_m \phi\).
  This guarantees that the size of the set difference is strictly smaller, since \(\nec_m \phi\) is a subformula of \(S'\).
\end{proof}

\begin{lemma}
\label{weakening-measure-reduction}
  Let \(\Gamma \Rightarrow \Delta\) be a sequent and \(\Xi, \Lambda \subseteq \sub(\Gamma,\Delta, \chi)\).
  Then \(m(\Xi, \Gamma \Rightarrow \Delta,\Lambda; \chi) \leq m(\Gamma \Rightarrow \Delta;\chi)\).
\end{lemma}
\begin{proof}
  The \(\omega^{l}\) coefficient of the measure remains the same.
  All we need to show is that none of the other coefficients increases, so pick \(i < l\).
  By assumption we have that \(\sub_{\nec_i}(\Gamma,\Delta,\Xi,\Lambda,\chi) \subseteq \sub_{\nec_i}(\Gamma,\Delta,\chi)\), and it is trivial that \(\Gamma \cap \bwff[i] \subseteq (\Gamma \cup \Xi) \cap \bwff[i]\).
  Then \(\sub_{\nec_i}(\Gamma,\Delta,\Xi,\Lambda,\chi) \setminus ((\Gamma \cup \Xi) \cap \bwff[i]) \subseteq \sub_{\nec_i}(\Gamma,\Delta,\chi) \setminus (\Gamma \cap \bwff[i])\), which gives the desired property of the measure.
\end{proof}

\begin{corollary}
\label{cut-step-measure-reduction}
  Let us have a formula \(\chi\) and an instance
  \[
    \AxiomC{\(\Gamma \Rightarrow \Delta, \phi\)}
    \AxiomC{\(\phi, \Gamma \Rightarrow \Delta\)}
    \RightLabel{\(\cut\)}
    \BinaryInfC{\(\Gamma \Rightarrow \Delta\)}
    \DisplayProof
  \]
  such that \(\phi \in \sub(\Gamma,\Delta,\chi)\).
  Then \(m(\Gamma \Rightarrow \Delta, \phi; \chi), m(\phi, \Gamma \Rightarrow \Delta; \chi) \leq m(\Gamma \Rightarrow \Delta;\chi)\).
\end{corollary}
\begin{proof}
  Trivial from Lemma~\ref{weakening-measure-reduction}
\end{proof}

With this measure at hand we will be able to show the desired result, but first we need to prepare the ground by defining some auxiliary concepts.

\subsection{The core}

We take the notion of the core from~\cite{Ciabattoni2025}.
The idea is that the cut elimination will have problems when the cut formula belongs to the auxiliary formulas of the right side of a modal rule, which implies that it is a \(\nec\)-formula \(\nec_n \chi\).
Then the core of the proof for \(\nec_n \chi\) is the derivation that we get just by following the \(\nec_n \chi\) formula along the proof, cutting the tree at the points it becomes principal and then eliminating \(\nec_n \chi\) from the resulting tree.
This eliminates the cut formula and thus it will be essential for the analyticity proof.
Let us show how the process exactly works in the following lemma.

\begin{lemma}
  Let \(\pi \vdash \Gamma \Rightarrow \Delta, \nec_n \chi\) be an irreducible maximal proof in \(\g{\GLP_l} + \cut\) without trivial cuts.
  We define the \((\g{\GLP_l} + \cut)\)-derivation \(\core{\nec_n \chi}(\pi)\) such that
  \[
    \AxiomC{\(\left\{ \set{\nec_i \Sigma^k_i}_{i \leq n}, \Gamma^k \Rightarrow \set{\nec_i \Theta^k_i}_{i < n}, \Delta^k\right\}_{k < K}\)}
    \noLine
    \UnaryInfC{\(\core{\nec_n \chi}(\pi)\)}
    \noLine
    \UnaryInfC{\(\Gamma \Rightarrow \Delta\)}
    \DisplayProof
  \]
  for some \(K < \omega\) and sequents \({\left\{ \set{\nec_i \Sigma^k_i}_{i \leq n}, \Gamma^k \Rightarrow \set{\nec_i \Theta^k_i}_{i < n}, \Delta^k\right\}}_{k < K}\).
  In addition the following properties are fulfilled:
  \begin{enumerate}
    \item for each \(k < K\) there is a subproof \(\tau_k\) of \(\pi\) such that \(\tau_k \vdash \set{\necd_i \Sigma^k_i}_{i \leq n}, \nec_n \chi \Rightarrow \chi, \set{\nec_i \Theta^k_i}_{i < n}\),
    \item every sequent in the core contains formulas only in \(\sub(\Gamma, \Delta, \chi)\),
    \item if \(\chi'\) is a cut formula of a reducible cut in \(\core{\nec_n\chi}(\pi)\) then \(\chi' \in \sub(\chi)\), and
    \item every instance of a rule \(\modal[m]{\GLP}\) in \(\core{\nec_n \chi}(\pi)\) in the path from the root to an open assumption fulfills that \(n < m\),
  \end{enumerate}
\end{lemma}
\begin{proof}
  We proceed by induction on the height of \(\pi\) and the last rule \(R\) applied to \(\pi\).
  First, assume that \(R \in \set{(\ax), (\botL), (\botR), (\toL), (\toR)}\), so \(\pi\) is of shape
  \[
    \AxiomC{\(\cdots\)}
    \AxiomC{\(\pi_j\)}
    \noLine
    \UnaryInfC{\(\Gamma_j \Rightarrow \nec_n \chi, \Delta_j\)}
    \AxiomC{\(\cdots\)}
    \RightLabel{\(R\)}
    \TrinaryInfC{\(\Gamma \Rightarrow \nec_n \chi, \Delta\)}
    \DisplayProof
  \]
  i.e., \(\nec_n \chi\) can only be an auxiliary formula and it appears in all the premises.
  Then the desired proof will result from applying \(\core{\nec_n \chi}\) to each of the immediate subproofs, thus obtaining the derivation
  \[
    \AxiomC{\(\cdots\)}
    \AxiomC{\(\core{\nec_n \chi}(\pi_j)\)}
    \noLine
    \UnaryInfC{\(\Gamma_j \Rightarrow \Delta_j\)}
    \AxiomC{\(\cdots\)}
    \RightLabel{\(R\)}
    \TrinaryInfC{\(\Gamma \Rightarrow \Delta\)}
    \DisplayProof
  \]
  The first, third and fourth properties are obtained by the induction hypothesis on the \(\pi_j\)'s.
  The second property follows from the induction hypothesis using the fact that \(\sub(\Gamma_j,\Delta_j) \subseteq \sub(\Gamma,\Delta)\) by the subformula property.

  Assume \(R = (\cut)\), then \(\pi\) is of shape
  \[
    \AxiomC{\(\pi_0\)}
    \noLine
    \UnaryInfC{\(\Gamma \Rightarrow \nec_n \chi, \Delta,\nec_m \chi'\)}
    \AxiomC{\(\pi_1\)}
    \noLine
    \UnaryInfC{\(\nec_m \chi', \Gamma \Rightarrow \nec_n \chi, \Delta\)}
    \RightLabel{\(\cut\)}
    \BinaryInfC{\(\Gamma \Rightarrow \nec_n \chi, \Delta\)}
    \DisplayProof
  \]
  where \(\nec_m \chi' \in \sub(\Gamma, \Delta, \nec_n \chi)\) as the cut must be irreducible.
  Additionally, \(\nec_m \chi' \neq \nec_n \chi\) as the cut cannot be trivial.
  Then the desired derivation is
  \[
    \AxiomC{\(\core{\nec_n \chi}(\pi_0)\)}
    \noLine
    \UnaryInfC{\(\Gamma \Rightarrow \Delta,\nec_m \chi'\)}
    \AxiomC{\(\core{\nec_n \chi}(\pi_1)\)}
    \noLine
    \UnaryInfC{\(\nec_m \chi', \Gamma \Rightarrow \Delta\)}
    \RightLabel{\(\cut\)}
    \BinaryInfC{\( \Gamma \Rightarrow \Delta\)}
    \DisplayProof
  \]
  Then the first and fourth properties are obtained by the induction hypothesis on \(\pi_0\) and \(\pi_1\).
  The second condition follows from the induction hypothesis on \(\pi_0\) and \(\pi_1\) together with the fact that \(\nec_m \chi' \in \sub(\Gamma, \Delta, \nec_n \chi) \setminus \set{\nec_n \chi}\).
  For the third condition we reason as follows.
  If the cut belongs to \(\core{\nec_n \chi}(\pi_0)\) or \(\core{\nec_n \chi}(\pi_1)\) then it follows from the induction hypothesis that its cut formula belongs to \(\sub(\chi)\), as desired.
  The only cut left is the cut at the root of the derivation, i.e., the displayed cut in the desired derivation.
  This cut would only count if it is reducible which would mean that it is non-analytic, and then since \(\nec_m \chi' \in \sub(\Gamma, \Delta, \chi)\) and \(\nec_m \chi' \not \in \sub(\Gamma,\Delta)\) we obtain that \(\nec_m \chi' \in \sub(\chi)\).

  Finally, assume that \(R = (\modal[m]{\GLP})\) for some \(m < l\).
  Let \(\Gamma = \set{\nec_i \Sigma_i}_{i < l}, \Gamma'\) where \(\Gamma'\) is free of \(\nec\)-formulas and \(\Delta = \nec_n \chi, \set{\nec_i \Theta_i}_{i < l}, \Delta'\) where \(\Delta'\) is free of \(\nec\)-formulas.
  We have three subcases.
  \begin{enumerate}
    \item If \(\nec_n \chi\) is a weakening formula, then \(\pi\) is of shape
    \[
      \AxiomC{\(\pi_0\)}
      \noLine
      \UnaryInfC{\(\set{\necd_i \Sigma_i}_{i \leq m}, \nec_m \phi \Rightarrow\phi, \set{\nec_i \Theta_i}_{i < m}\)}
      \RightLabel{\(\modal[m]{\GLP}\)}
      \UnaryInfC{\(\set{\nec_i \Sigma_i}_{i < l}, \Gamma' \Rightarrow \nec_n \chi, \set{\nec_i \Theta_i}_{i < l}, \Delta'\)}
      \DisplayProof
    \]
    where \(m \leq n\) and \(\nec_m \phi \in \nec_m \Theta_m\).
    Then the desired derivation is 
    \[
      \AxiomC{\(\pi_0\)}
      \noLine
      \UnaryInfC{\(\set{\necd_i \Sigma_i}_{i \leq m}, \nec_m \phi \Rightarrow\phi, \set{\nec_i \Theta_i}_{i < m}\)}
      \RightLabel{\(\modal[m]{\GLP}\)}
      \UnaryInfC{\(\set{\nec_i \Sigma_i}_{i < l}, \Gamma' \Rightarrow \set{\nec_i \Theta_i}_{i < l}, \Delta'\)}
      \DisplayProof
    \]
    without assumptions, so the first and fourth condition are trivial.
    Notice that, as \(\pi_0\) is a subproof of an irreducible proof, it is itself irreducible.
    Then the second property follows from the subformula property of irreducible proofs and the third property follows from the irreducibility of \(\pi_0\).
    \item If \(\nec_n \chi\) is the principal formula, then \(\pi\) is of shape
    \[
      \AxiomC{\(\pi_0\)}
      \noLine
      \UnaryInfC{\(\set{\necd_i \Sigma_i}_{i \leq n}, \nec_n \chi \Rightarrow\chi, \set{\nec_i \Theta_i}_{i < n}\)}
      \RightLabel{\(\modal[n]{\GLP}\)}
      \UnaryInfC{\(\set{\nec_i \Sigma_i}_{i < l}, \Gamma' \Rightarrow \nec_n\chi, \set{\nec_i \Theta_i}_{i < l}, \Delta'\)}
      \DisplayProof
    \]
    Then the desired derivation is the single node
    \[
      \AxiomC{\(\set{\nec_i \Sigma_i}_{i < l}, \Gamma' \Rightarrow \set{\nec_i \Theta_i}_{i < l}, \Delta'\)}
      \DisplayProof
    \]
    with a unique assumption, and the desired subproof of \(\pi\) is simply \(\pi_0\) so the first property is satisfied.
    The second, third and fourth properties are straightforwardly satisfied.
    \item Assume that \(\nec_n \chi\) is not a weakening formula, nor principal.
    Then \(\pi\) is of shape
    \[
      \AxiomC{\(\pi_0\)}
      \noLine
      \UnaryInfC{\(\set{\necd_i \Sigma_i}_{i \leq m}, \nec_m \phi \Rightarrow\nec_n \chi, \phi, \set{\nec_i \Theta_i}_{i < m}\)}
      \RightLabel{\(\modal[m]{\GLP}\)}
      \UnaryInfC{\(\set{\nec_i \Sigma_i}_{i < l}, \Gamma' \Rightarrow \nec_n \chi, \set{\nec_i \Theta_i}_{i < l}, \Delta'\)}
      \DisplayProof
    \]
    for some \(m\) such that \(n < m < l\) and \(\nec_m \phi \in \nec_m \Theta_m\).
    There are two possibilities for the desired derivation.
    \begin{enumerate}
      \item If \(\nec_m \phi \in \nec_m \Sigma_m\) the desired derivation is
      \[
        \AxiomC{\(\)}
        \RightLabel{\(\Ax\)}
        \UnaryInfC{\(\set{\nec_i \Sigma_i}_{i < l}, \Gamma' \Rightarrow \set{\nec_i \Theta_i}_{i < l}, \Delta'\)}
        \DisplayProof
      \]
      which is a cut-free proof in \(\g{\GLP_l}\) and thus fulfills all necessary properties.
      \item If \(\nec_m \phi \not\in \nec_m \Sigma_m\), then the desired derivation is 
    \[
      \AxiomC{\(\core{\nec_n \chi}(\pi_0)\)}
      \noLine
      \UnaryInfC{\(\set{\necd_i \Sigma_i}_{i \leq m}, \nec_m \phi \Rightarrow \phi, \set{\nec_i \Theta_i}_{i < m}\)}
      \RightLabel{\(\modal[m]{\GLP}\)}
      \UnaryInfC{\(\set{\nec_i \Sigma_i}_{i < l}, \Gamma' \Rightarrow \set{\nec_i \Theta_i}_{i < l}, \Delta'\)}
      \DisplayProof
    \]
    The first and third properties are established by the induction hypothesis on \(\pi_0\).
    The second property follows by the induction hypothesis and the subformula property.
    The fourth property is established by the induction hypothesis on \(\pi_0\) and the fact that for the displayed \((\modal[m]{\GLP})\) we have that \(n < m\).
    \qedhere
    \end{enumerate}
  \end{enumerate}
\end{proof}

We finish the subsection with a special case of weakening for derivations.

\begin{lemma}\label{weakening-in-derivations}
  Let \(\rho\) be a derivation in \(\g{\GLP_l} + \cut\) of shape
  \[
    \AxiomC{\(\left\{\Gamma_k \Rightarrow \Delta_k\right\}_{k < K}\)}
    \noLine
    \UnaryInfC{\(\rho\)}
    \noLine
    \UnaryInfC{\(\Gamma \Rightarrow \Delta\)}
    \DisplayProof
  \]
  such that \(m > n\) for every instance of \(\modal[m]{\GLP}\) on any path from the conclusion to an open assumption.
  Then for any families of multisets \(\set{\nec_i \Xi_i}_{i \leq n}, \set{\nec_i \Pi_i}_{i \leq n}\), \(\set{\nec_i \Lambda_i}_{i \leq n}\) there is a derivation \(\wk_{\nec}(\rho)\) in \(\g{\GLP_l} + \cut\) such that
  \[
    \AxiomC{\({\left\{\set{\nec_i \Xi_i}_{i \leq n}, \set{\necd_i \Pi_i}_{i \leq n}, \Gamma_k \Rightarrow \Delta_k, \set{\nec_i \Lambda_i}_{i \leq n}\right\}}_{k < K} \cup {\left\{\set{\necd_i \Xi_i}_{i \leq n}, \set{\necd_i \Pi_i}_{i \leq n}, \Gamma_k \Rightarrow \Delta_k, \set{\nec_i \Lambda_i}_{i \leq n}\right\}}_{k < K}\)}
    \noLine
    \UnaryInfC{\(\wk_{\nec}(\rho)\)}
    \noLine
    \UnaryInfC{\(\set{\nec_i \Xi_i}_{i \leq n}, \set{\necd_i \Pi_i}_{i \leq n}, \Gamma \Rightarrow \Delta, \set{\nec_i \Lambda_i}_{i \leq n}\)}
    \DisplayProof
  \]
  Additionally, if \(\chi\) is the cut formula of a reducible cut in \(\wk_{\nec}(\rho)\) then it is the cut formula of a reducible cut in \(\rho\).
  In particular, if \(\rho\) is irreducible so is \(\wk_{\nec}(\rho)\).
\end{lemma}
\begin{proof}
  We define the sequents
  \begin{align*}
    &S_k = \Gamma_k \Rightarrow \Delta_k, \\
    &S'_k = \set{\nec_i \Xi_i}_{i \leq n}, \set{\necd_i \Pi_i}_{i \leq n}, \Gamma_k \Rightarrow \Delta_k, \set{\nec_i \Lambda_i}_{i \leq n}, \\
    &S''_k =\set{\necd_i \Xi_i}_{i \leq n}, \set{\necd_i \Pi_i}_{i \leq n}, \Gamma_k \Rightarrow \Delta_k, \set{\nec_i \Lambda_i}_{i \leq n},
  \end{align*}
  for \(k < K\).
  We proceed by induction on the height of \(\rho\).
  If \(\rho\) is only an open assumption, i.e., it is
  \[
    \AxiomC{\(\Gamma \Rightarrow \Delta\)}
    \DisplayProof
  \]
  then \(\wk_{\nec}(\rho)\) is
  \[
    \AxiomC{\(\set{\nec_i \Xi_i}_{i \leq n}, \set{\necd_i \Pi_i}_{i \leq n}, \Gamma \Rightarrow \Delta, \set{\nec_i \Lambda_i}_{i \leq n}\)}
    \DisplayProof
  \]
  which clearly fulfills the desired properties.

  Assume the last rule of \(\rho\) is one of \(\set{(\ax), (\botL), (\botR), (\toL), (\toR)}\) then it is of shape
  \[
    \AxiomC{\(\cdots\)}
    \AxiomC{\(\left\{S_k\right\}_{k < K}\)}
    \noLine
    \UnaryInfC{\(\rho_j\)}
    \noLine
    \UnaryInfC{\(\Gamma_j \Rightarrow \Delta_j\)}
    \AxiomC{\(\cdots\)}
    \RightLabel{\(R\)}
    \TrinaryInfC{\(\Gamma \Rightarrow \Delta\)}
    \DisplayProof
  \]
  Then the desired derivation is
  \[
    \AxiomC{\(\cdots\)}
    \AxiomC{\(\left\{S'_k\right\}_{k < K} \cup \left\{S''_k\right\}_{k < K}\)}
    \noLine
    \UnaryInfC{\(\wk_{\nec}(\rho_j)\)}
    \noLine
    \UnaryInfC{\(\set{\nec_i \Xi_i}_{i \leq n}, \set{\necd_i \Pi_i}_{i \leq n}, \Gamma_j \Rightarrow \Delta_j, \set{\nec_i \Lambda_i}_{i \leq n}\)}
    \AxiomC{\(\cdots\)}
    \RightLabel{\(R\)}
    \TrinaryInfC{\(\set{\nec_i \Xi_i}_{i \leq n}, \set{\necd_i \Pi_i}_{i \leq n}, \Gamma \Rightarrow \Delta, \set{\nec_i \Lambda_i}_{i \leq n}\)}
    \DisplayProof
  \]
  where the condition on cut formulas follows by the induction hypothesis.

  Assume the last rule of \(\rho\) is \((\cut)\).
  Then \(\rho\) is of shape
  \[
  \AxiomC{\(\left\{S_k\right\}_{k < K}\)}
  \noLine
  \UnaryInfC{\(\rho_0\)}
  \noLine
  \UnaryInfC{\(\Gamma \Rightarrow \Delta, \chi\)}
  \AxiomC{\(\left\{S_k\right\}_{k < K}\)}
  \noLine
  \UnaryInfC{\(\rho_1\)}
  \noLine
  \UnaryInfC{\(\chi, \Gamma \Rightarrow \Delta\)}
  \RightLabel{\(\cut\)}
  \BinaryInfC{\(\Gamma \Rightarrow \Delta\)}
  \DisplayProof
  \]
  The desired derivation is
  \[
  \AxiomC{\(\left\{S'_k\right\}_{k < K} \cup \left\{S''_k\right\}_{k < K}\)}
  \noLine
  \UnaryInfC{\(\wk_{\nec}(\rho_0)\)}
  \noLine
  \UnaryInfC{\(\set{\nec_i \Xi_i}_{i \leq n}, \set{\necd_i \Pi_i}_{i \leq n}, \Gamma \Rightarrow \Delta, \set{\nec_i \Lambda_i}_{i \leq n}, \chi\)}
  \AxiomC{\(\left\{S'_k\right\}_{k < K} \cup \left\{S''_k\right\}_{k < K}\)}
  \noLine
  \UnaryInfC{\(\wk_{\nec}(\rho_1)\)}
  \noLine
  \UnaryInfC{\(\chi, \set{\nec_i \Xi_i}_{i \leq n}, \set{\necd_i \Pi_i}_{i \leq n}, \Gamma \Rightarrow \Delta, \set{\nec_i \Lambda_i}_{i \leq n}\)}
  \RightLabel{\(\cut\)}
  \BinaryInfC{\(\set{\nec_i \Xi_i}_{i \leq n}, \set{\necd_i \Pi_i}_{i \leq n},\Gamma \Rightarrow \Delta, \set{\nec_i \Lambda_i}_{i \leq n}\)}
  \DisplayProof
  \]
  The condition on cut formulas follows from the induction hypothesis and the observation that the displayed cut in \(\wk_{\nec}(\rho)\) is reducible implies that the displayed cut in \(\rho\) is also reducible.

  Assume the last rule of \(\rho\) is \((\modal[m]{\GLP})\).
  In this case \(\rho\) is of shape
  \[
  \AxiomC{\(\set{S_k}_{k < K}\)}
  \noLine
  \UnaryInfC{\(\rho_0\)}
  \noLine
  \UnaryInfC{\(\set{\necd_i \Sigma_i}_{i \leq m}, \nec_m \phi\Rightarrow \phi, \set{\nec_i \Theta_i}_{i < m}\)}
  \RightLabel{\((\modal[m]{\GLP})\)}
  \UnaryInfC{\(\set{\nec_i \Sigma_i}_{i \leq m}, \Gamma' \Rightarrow \nec_m \phi, \set{\nec_i \Theta_i}_{i < m}, \Delta'\)}
  \DisplayProof
  \]
  where \(\Gamma = \set{\nec_i \Sigma_i}_{i \leq m}, \Gamma'\) and \(\Delta = \nec_m \phi, \set{\nec_i \Theta_i}_{i < m}, \Delta'\).
  There are two cases.
  \begin{enumerate}
    \item Assume \(m \leq n\), so \(\rho\) is of shape
    \[
      \AxiomC{\(\rho_0\)}
      \noLine
      \UnaryInfC{\(\set{\necd_i \Sigma_i}_{i \leq m}, \nec_m \phi\Rightarrow \phi, \set{\nec_i \Theta_i}_{i < m}\)}
      \RightLabel{\((\modal[m]{\GLP})\)}
      \UnaryInfC{\(\set{\nec_i \Sigma_i}_{i \leq m}, \Gamma' \Rightarrow \nec_m \phi, \set{\nec_i \Theta_i}_{i < m}, \Delta'\)}
      \DisplayProof
    \]
    where \(\rho_0\) must not have any open assumption, as otherwise we would get a contradiction from the assumptions of the lemma.
    Then \(\rho_0\) is a proof and the desired derivation is the following proof
    \[
      \AxiomC{\(\rho_0\)}
      \noLine
      \UnaryInfC{\(\set{\necd_i \Sigma_i}_{i \leq m}, \nec_m \phi\Rightarrow \phi, \set{\nec_i \Theta_i}_{i < m}\)}
      \RightLabel{\((\modal[m]{\GLP})\)}
      \UnaryInfC{\(\set{\nec_i \Xi_i}_{i \leq n}, \set{\necd_i \Pi_i}_{i \leq n}, \set{\nec_i \Sigma_i}_{i \leq m}, \Gamma' \Rightarrow \nec_m \phi, \set{\nec_i \Theta_i}_{i < m}, \Delta', \set{\nec_i \Lambda_i}_{i \leq n}\)}
      \DisplayProof
    \]
    Notice that, as this is a proof, it is also a derivation from \(\set{S'_k}_{k < K} \cup \set{S''_k}_{k < K}\).
    The condition on cut formulas follows straightforwardly as \(\rho_0\) is a subderivation of \(\rho\).
    
    \item Assume \(m > n\).
    Then the desired derivation is as follows:\footnote{Contrary to the previous case we need to continue the recursive definition of the weakening. This is necessary as if we just added the necessary sets in the weakening part of the \((\modal[m]{\GLP})\) rule it would be the case that the derivation would be from \(\set{S_k}_{k < K}\) instead of the desired \(\set{S'_k}_{k < K} \cup \set{S''_k}_{k < K}\).}
    \[
      \AxiomC{\(\set{S''_k}_{k < K}\)}
      \noLine
      \UnaryInfC{\(\wk_{\nec}(\rho_0)\)}
      \noLine
      \UnaryInfC{\(\set{\necd_i \Xi_i}_{i \leq n}, \set{\necd_i \Pi_i}_{i \leq n}, \set{\necd_i \Sigma_i}_{i \leq m}, \nec_m \phi\Rightarrow \phi, \set{\nec_i \Theta_i}_{i < m},\set{\nec_i \Lambda_i}_{i \leq n}\)}
      \RightLabel{\((\modal[m]{\GLP})\)}
      \UnaryInfC{\(\set{\nec_i \Xi_i}_{i \leq n}, \set{\necd_i \Pi_i}_{i \leq n}, \set{\nec_i \Sigma_i}_{i \leq m}, \Gamma' \Rightarrow \nec_m \phi, \set{\nec_i \Theta_i}_{i < m}, \set{\nec_i \Lambda_i}_{i \leq n}, \Delta'\)}
      \DisplayProof
    \]
    where \(\wk_{\nec}(\rho_0)\) is obtained via recursion but using the families: \(\set{\varnothing}_{i \leq n}\), \(\set{\nec_i(\Xi_i \cup \Pi_i)}_{i \leq n}\) and \(\set{\nec_i \Lambda_i}_{i \leq n}\).
    Notice that as it is a derivation from \(\set{S''_k}_{k < K}\) it is also a derivation from \(\set{S'_k}_{k < K} \cup \set{S''_k}_{k < K}\).
    The condition of cut formulas follows trivially from the induction hypothesis. \qedhere
  \end{enumerate}
\end{proof}

\subsection{Irreducible boolean maximal proofs without trivial cuts}

In order to perform the transformation into an irreducible proof we will need to transform irreducible proofs into a special shape.
We will need that any irreducible proof can be transformed into an \emph{irreducible boolean maximal proof without trivial cuts}.
The only new concept we need to introduce is that of booleanity, which we proceed to define.

\begin{definition}
  Let \(\pi\) be a proof and \(w,v\) be nodes in \(\pi\).
  We say that \(w\) and \(v\) \emph{belong to the same boolean fragment in \(\pi\)}, denoted \(w \sim_{\mathcal{B}} v\) if the smallest path from \(w\) to \(v\) does not pass through a modal rule.
  The \emph{boolean fragments} of \(\pi\) are the equivalence classes of \(\sim_{\mathcal{B}}\).
  The \emph{local fragment} of \(\pi\) is the boolean fragment of the root.
  A proof \(\pi\) is said to be \emph{boolean} if for any nodes \(w \sim_{\mathcal{B}} v\) such that \(w \geq v\) (i.e., \(w\) is above \(v\)) if \(R_w = (\cut)\) then \(R_v = (\cut)\).
  This implies that if \(R_v \neq (\cut)\) then \(R_w \neq (\cut)\).
  A boolean proof is said to be \emph{locally cut free} if its local fragment does not contain instances of \((\cut)\).
\end{definition}

\begin{figure}
  \centering
\begin{tikzpicture}
  \fragment{A}{0,0}{2.8}{3.2}{.5}
  \fragment{B}{$(A-tl)!.1!(A-tr)$}{1.6}{2}{.45}
  \fragment{C}{$(A-tl)!.9!(A-tr)$}{1.6}{2}{.55}
  \fragment{D}{$(B-tl)!.15!(B-tr)$}{.9}{1.3}{.45}
  \fragment{E}{$(B-tl)!.85!(B-tr)$}{.9}{1.3}{.5}
  \fragment{F}{$(C-tl)!.5!(C-tr)$}{.9}{1.3}{0}  

  \modalstep{A}{.1}
  \modalstep{A}{.9}
  \modalstep{B}{.15}
  \modalstep{B}{.85}
  \modalstep{C}{.5}

  \node[below=3pt] at (A-root) {$\Gamma \Rightarrow \Delta$};
  \draw[decorate, decoration={brace, mirror, amplitude=5pt}]
     (3.1,0) -- node[right=7pt, font=\small, align=left] {Boolean\\fragment} (3.1,3.2);

  \begin{scope}[shift={(-.2,-1.2)}, font=\footnotesize,
                key/.style={inner sep=0pt, minimum width=10pt, minimum height=7pt}]
    \node[key, prop zone] at (-3.4,0) {}; \node[anchor=base west] at (-3.2,-.1) {Propositional rules};
    \node[key, cut zone]  at (.45,0)  {}; \node[anchor=base west] at (.65,-.1)  {Cuts};
    \node[modal]          at (2.35,0)    {}; \node[anchor=base west] at (2.5,-.1) {Modal rule};
  \end{scope}

  \path let \p1=(current bounding box.east) in (-\x1,0);
\end{tikzpicture}
\caption{A Boolean proof. Each triangle is a Boolean fragment, in which
all cuts occur below the propositional rules. A fragment may contain no
cuts. Fragments are connected by applications of the modal rule; all other
leaves are axioms.}
\label{fig:boolean-proof}
  \vspace{-.5cm}
\separator
\end{figure}
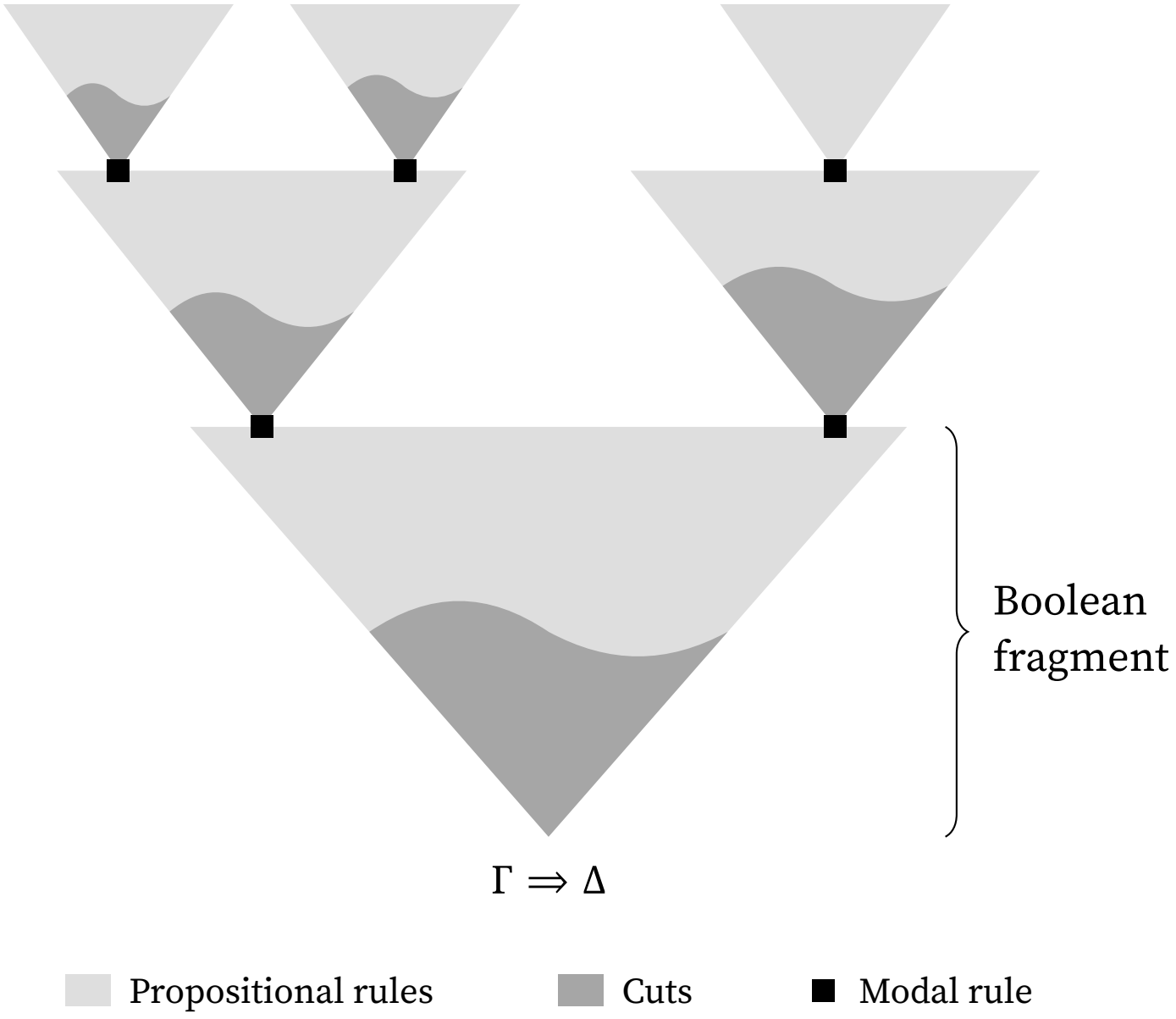

In Figure~\ref{fig:boolean-proof} we can see a pictorical description of boolean proofs.
Notice that in each boolean fragment the cuts are below or there are no cuts at all.
Boolean proofs will play a fundamental role in this paper, since as the next lemma shows, boolean irreducible proofs are structurally well-behaved.
However, if we omit booleanity this nice behaviour may be lost.

\begin{lemma}\label{irreducibility-properties-in-structural-rules}
  We have that in \(\g{\GLP_l} + \cut\) the following holds.
  \begin{enumerate}
    \item \((\wk)\) is admissible preserving height, local cut-freeness, booleanity and irreducibility.
    \item \((\botR)\), \((\toR)\) are invertible preserving height, local cut-freeness, booleanity and irreducibility.
    \item \((\toL)\) is invertible preserving height, local cut-freeness and booleanity. Additionally, it also preserves irreducibility in the class of local cut-free proofs.
    \item \((\ctr)\) is admissible preserving height, local cut-freeness and booleanity.
    Additionally, it also preserves irreducibility in the class of boolean proofs.
  \end{enumerate}
\end{lemma}
\begin{proof}
  A full proof can be found in Appendix~\ref{sec:definition-of-auxilary-functions}.
\end{proof}

With the help of this lemma we can show how to transform any proof into a boolean proof, at the possible cost of increasing the height.

\begin{theorem}\label{proof-to-boolean}
  Every proof can be transformed into a boolean proof of the same sequent.
  Additionally, this process preserves irreducibility.
\end{theorem}
\begin{proof}
  It suffices to show that the class of boolean proofs is closed under the rules \((\botR)\), \((\toL)\), \((\toR)\), i.e., if we have boolean proofs of the premises of any instance of those rules we have a boolean proof of the conclusion of the instance.
  Additionally, it will be easy to see that if the original proofs are irreducible so is the produced proof.

  \emph{Case of \((\botR)\)}.
  Assume we have a boolean proof \(\pi \vdash \Gamma \Rightarrow \Delta\), we want to obtain a boolean proof of \(\Gamma \Rightarrow \bot,\Delta\).
  We proceed by induction on the height of \(\pi\) and cases on the last rule \(R\) of \(\pi\).
  If \(R \neq (\cut)\) we know that \(\pi\) is locally cut-free and then it suffices to apply \((\botR)\) to \(\pi\) to obtain the desired proof.
  If \(R = (\cut)\) we have that \(\pi\) is of shape
  \[
    \AxiomC{\(\pi_0\)}
    \noLine
    \UnaryInfC{\(\Gamma \Rightarrow \Delta, \chi\)}
    \AxiomC{\(\pi_1\)}
    \noLine
    \UnaryInfC{\(\chi, \Gamma \Rightarrow \Delta\)}
    \RightLabel{\(\cut\)}
    \BinaryInfC{\(\Gamma \Rightarrow \Delta\)}
    \DisplayProof
  \]
  Apply the induction hypothesis to \(\pi_0\) and \(\pi_1\) obtaining boolean proofs \(\tau_0 \vdash \Gamma \Rightarrow \Delta, \chi, \bot\) and \(\tau_1 \vdash \chi, \Gamma \Rightarrow \Delta,\bot\).
  The desired boolean proof is
  \[
    \AxiomC{\(\tau_0\)}
    \noLine
    \UnaryInfC{\(\Gamma \Rightarrow \Delta, \bot, \chi\)}
    \AxiomC{\(\tau_1\)}
    \noLine
    \UnaryInfC{\(\chi, \Gamma \Rightarrow \Delta, \bot\)}
    \RightLabel{\(\cut\)}
    \BinaryInfC{\(\Gamma \Rightarrow \Delta, \bot\)}
    \DisplayProof
  \]

  \emph{Case of \((\toL)\)}.
  Assume we have boolean proofs \(\pi \vdash \psi,\Gamma \Rightarrow \Delta\) and \(\pi' \vdash \Gamma \Rightarrow \phi, \Delta\), we want to obtain a boolean proof of \(\phi \to \psi, \Gamma \Rightarrow \Delta\).
  We proceed by induction on \(\hg(\pi) + \hg(\pi')\) and cases on the last rule \(R\) of \(\pi\) and \(R'\) of \(\pi'\).
  If \(R \neq (\cut)\) and \(R' \neq (\cut)\) then both \(\pi,\pi'\) are locally cut free and the desired proof will be just applying \((\toL)\) to \((\pi,\pi')\).

  If \(R = (\cut)\) then \(\pi\) will be of shape 
  \[
    \AxiomC{\(\pi_0\)}
    \noLine
    \UnaryInfC{\(\psi, \Gamma \Rightarrow \Delta, \chi\)}
    \AxiomC{\(\pi_1\)}
    \noLine
    \UnaryInfC{\(\chi, \psi, \Gamma \Rightarrow \Delta\)}
    \RightLabel{\(\cut\)}
    \BinaryInfC{\(\psi, \Gamma \Rightarrow \Delta\)}
    \DisplayProof
  \]
  As weakening preserves booleanity we can apply the induction hypothesis to \((\pi_0, \wk(\pi'))\) obtaining a boolean proof \(\tau_0 \vdash \phi \to \psi, \Gamma \Rightarrow \Delta, \chi\).
  Similarly we can apply the induction hypothesis to \((\pi_1, \wk(\pi'))\) (with a different weakening) obtaining a boolean proof \(\tau_1 \vdash \chi, \phi \to \psi, \Gamma \Rightarrow \Delta\).
  Then the desired proof is
  \[
    \AxiomC{\(\tau_0\)}
    \noLine
    \UnaryInfC{\(\phi \to \psi, \Gamma \Rightarrow \Delta, \chi\)}
    \AxiomC{\(\tau_1\)}
    \noLine
    \UnaryInfC{\(\chi, \phi \to \psi, \Gamma \Rightarrow \Delta\)}
    \RightLabel{\(\cut\)}
    \BinaryInfC{\(\phi \to \psi, \Gamma \Rightarrow \Delta\)}
    \DisplayProof
  \]

  If \(R' = (\cut)\) then \(\pi'\) will be of shape
  \[
    \AxiomC{\(\pi'_0\)}
    \noLine
    \UnaryInfC{\( \Gamma \Rightarrow \phi,\Delta, \chi\)}
    \AxiomC{\(\pi'_1\)}
    \noLine
    \UnaryInfC{\(\chi,  \Gamma \Rightarrow \phi,\Delta\)}
    \RightLabel{\(\cut\)}
    \BinaryInfC{\(\Gamma \Rightarrow \phi, \Delta\)}
    \DisplayProof
  \]
  As weakening preserves booleanity we can apply the induction hypothesis to \((\wk(\pi), \pi'_0)\) obtaining a boolean proof \(\tau_0 \vdash \phi \to \psi, \Gamma \Rightarrow \Delta, \chi\).
  Similarly we can apply the induction hypothesis to \((\wk(\pi), \pi'_1)\) (with a different weakening) obtaining a boolean proof \(\tau_1 \vdash \chi, \phi \to \psi, \Gamma \Rightarrow \Delta\).
  Then the desired proof is
  \[
    \AxiomC{\(\tau_0\)}
    \noLine
    \UnaryInfC{\(\phi \to \psi, \Gamma \Rightarrow \Delta, \chi\)}
    \AxiomC{\(\tau_1\)}
    \noLine
    \UnaryInfC{\(\chi, \phi \to \psi, \Gamma \Rightarrow \Delta\)}
    \RightLabel{\(\cut\)}
    \BinaryInfC{\(\phi \to \psi, \Gamma \Rightarrow \Delta\)}
    \DisplayProof
  \]

  \emph{Case of \((\toR)\)}.
  Assume we have a boolean proof \(\pi \vdash \phi, \Gamma \Rightarrow \psi, \Delta\), we want to obtain a proof of \(\Gamma \Rightarrow \phi \to \psi, \Delta\).
  We proceed by induction on \(\hg(\pi)\) and cases on the last rule \(R\) of \(\pi\).
  If \(R \neq (\cut)\) then \(\pi\) is locally cut free and the desired proof will be just applying \((\toR)\) to \(\pi\).

  If \(R = (\cut)\) then \(\pi\) is of shape
  \[
    \AxiomC{\(\pi_0\)}
    \noLine
    \UnaryInfC{\(\phi, \Gamma \Rightarrow \Delta, \psi, \chi\)}
    \AxiomC{\(\pi_1\)}
    \noLine
    \UnaryInfC{\(\chi, \phi, \Gamma \Rightarrow \Delta, \psi\)}
    \RightLabel{\(\cut\)}
    \BinaryInfC{\(\phi, \Gamma \Rightarrow \Delta, \psi\)}
    \DisplayProof
  \]
  Applying the induction hypothesis to \(\pi_0\) and \(\pi_1\) we obtain boolean proofs \(\tau_0 \vdash \Gamma \Rightarrow \phi \to \psi, \Delta, \chi\) and \(\tau_1 \vdash \chi, \Gamma \Rightarrow \phi \to \psi, \Delta\).
  The desired boolean proof is
  \[
    \AxiomC{\(\tau_0\)}
    \noLine
    \UnaryInfC{\(\Gamma \Rightarrow \phi \to \psi, \Delta, \chi\)}
    \AxiomC{\(\tau_1\)}
    \noLine
    \UnaryInfC{\(\chi, \Gamma \Rightarrow \phi \to \psi, \Delta\)}
    \RightLabel{\(\cut\)}
    \BinaryInfC{\(\Gamma \Rightarrow \phi \to \psi, \Delta\)}
    \DisplayProof
  \]

  It is easy to see in the three cases that if the original proofs are irreducible so are the constructed proofs.
\end{proof}

Also, irreducible boolean proofs can be made maximal and without trivial cuts without increasing the height.

\begin{theorem}\label{maximal-irreducible-without-trivial-cuts}
  If \(\Gamma \Rightarrow \Delta\) has an irreducible boolean proof in \(\g{\GLP_l} + \cut\) then it has an irreducible boolean maximal proof in \(\g{\GLP_l} + \cut\) without trivial cuts.
  Additionally, this process preserves the height and the local cut-freeness.
\end{theorem}
\begin{proof}
  Let \(\pi\) be an irreducible boolean proof in \(\g{\GLP_l} + \cut\), we proceed by induction on the height of \(\pi\) and cases on its last rule \(R\).
  If \(R\) is one of \((\ax)\), \((\botL)\), \((\botR)\), \((\toL)\), \((\toR)\) then it is a matter of applying the induction hypothesis on the immediate subproofs and reapply the rule, this trivially preserves the height.
  Additionally, since \(\pi\) is boolean and ends in one of the rules \((\ax)\), \((\botL)\), \((\botR)\), \((\toL)\), \((\toR)\) we also have that the immediate subproofs of \(\pi\) are locally cut-free, so when we apply the induction hypothesis we obtain a boolean locally cut-free proof and then reapplying the rule \(R\) keeps the proof boolean and locally cut-free.

  Case \(R = (\modal[n]{\GLP})\), so \(\pi\) is of shape
  \[
    \AxiomC{\(\pi_0\)}
    \noLine
    \UnaryInfC{\(\set{\necd_i \Sigma'_i}_{i \leq n},\nec_n \phi \Rightarrow \phi, \set{\nec_i \Theta'_i}_{i < n}\)}
    \RightLabel{\(\modal[n]{\GLP}\)}
    \UnaryInfC{\(\set{\nec_i \Sigma_i}_{i < l}, \Gamma' \Rightarrow \nec_n \phi, \set{\nec_i \Theta_i}_{i < l}, \Delta'\)}
    \DisplayProof
  \]
  where \(\Gamma',\Delta'\) do not contain \(\nec\)-formulas, \(\Sigma'_i \subseteq \Sigma_i\) for \(i \leq n\) and \(\Theta'_i \subseteq \Theta_i\) for \(i < n\).
  We can apply weakening to obtain a proof \(\wk(\pi_0) \vdash \set{\necd_i \Sigma_i}_{i \leq n},\nec_n \phi \Rightarrow \phi, \set{\nec_i \Theta_i}_{i < n}\).
  Note that, by previous lemma, this proof is boolean, irreducible and \(\hg(\wk(\pi_0)) \leq \hg(\pi_0) < \hg(\pi)\).
  By the induction hypothesis then we can obtain an irreducible boolean maximal proof without trivial cuts \(\tau_0 \vdash \set{\necd_i \Sigma_i}_{i \leq n},\nec_n \phi \Rightarrow \phi, \set{\nec_i \Theta_i}_{i < n}\) such that \(\hg(\tau_0) \leq \hg(\wk(\pi_0)) < \hg(\pi)\).
  Then the desired proof is
  \[
    \AxiomC{\(\tau_0\)}
    \noLine
    \UnaryInfC{\(\set{\necd_i \Sigma_i}_{i \leq n},\nec_n \phi \Rightarrow \phi, \set{\nec_i \Theta_i}_{i < n}\)}
    \RightLabel{\(\modal[n]{\GLP}\)}
    \UnaryInfC{\(\set{\nec_i \Sigma_i}_{i < l}, \Gamma' \Rightarrow \nec_n \phi, \set{\nec_i \Theta_i}_{i < l}, \Delta'\)}
    \DisplayProof
  \]
  as the displayed application of \((\modal[n]{\GLP})\) is maximal.
  This clearly preserves the height and since the resulting proof is always locally cut-free the preservation property is fulfilled.

  Case \(R = (\cut)\), so \(\pi\) is of shape
  \[
    \AxiomC{\(\pi_0\)}
    \noLine
    \UnaryInfC{\(\Gamma \Rightarrow \Delta, \nec_n \chi\)}
    \AxiomC{\(\pi_1\)}
    \noLine
    \UnaryInfC{\(\nec_n \chi, \Gamma \Rightarrow \Delta\)}
    \RightLabel{\(\cut\)}
    \BinaryInfC{\(\Gamma \Rightarrow \Delta\)}
    \DisplayProof
  \]
  where \(\nec_n \chi \in \sub(\Gamma,\Delta)\).
  If the cut is non-trivial we just apply the induction hypothesis to \(\pi_0\), \(\pi_1\) (since these are boolean irreducible proofs) and reapply the cut.
  The reapplication of the cut is clearly irreducible, the height is trivially preserved and the condition on local cut-freeness is vacuously true as the original proof is not locally cut free.
  
  Assume the cut is trivial, this means that \(\nec_n \chi \in \Gamma \cup \Delta\).
  We treat the case of \(\nec_n \chi \in \Gamma\), if \(\nec_n \chi \in \Delta\) the reasoning is analogous.
  Then \(\Gamma = \nec_n \chi, \Gamma'\), and so \(\ctr(\pi_1) \vdash \Gamma \Rightarrow \Delta\).
  Additionally, since \(\pi_1\) is boolean and irreducible, we will have that \(\ctr(\pi_1)\) is also boolean and irreducible.
  Since \(\hg(\ctr(\pi_1)) \leq \hg(\pi_1) < \hg(\pi)\) we can apply the induction hypothesis to obtain the desired irreducible boolean maximal proof without trivial cuts.
  The condition on the height is trivially true and, again, in this case the original proof is not locally cut free so the preservation of local cut-freeness is true vacuously.
\end{proof}

\subsection{Irreducibility of proofs}

We are finally ready to show that any provable sequent has an irreducible proof.
We start by establishing a lemma for the case where the cut formula is a propositional variable and the proofs are locally cut-free.

\begin{lemma}\label{cut-irreducibility-prop-variable}
  Let \(\pi \vdash \Gamma \Rightarrow \Delta, p\) and \(\tau \vdash p, \Gamma \Rightarrow \Delta\) be locally cut-free irreducible boolean proofs in \(\g{\GLP_l} + \cut\).
  Then there is an irreducible proof of \(\Gamma \Rightarrow \Delta\) in \(\g{\GLP_l} + \cut\).
\end{lemma}
\begin{proof}
  We proceed by induction on the height of \(\pi\) and cases on the last rule \(R\) of \(\pi\).
  As \(\pi\) is locally cut-free, we can discard the case when \(R = (\cut)\).

  Case \(R\) is \((\ax)\) and \(p\) does not belong to the weakening part.
  In this case \(\Gamma = p, \Gamma'\) so \(\pi\) and \(\tau\) are of shape
  \[
    \AxiomC{}
    \RightLabel{\(\ax\)}
    \UnaryInfC{\(p, \Gamma' \Rightarrow \Delta, p\)}
    \DisplayProof
    \qquad
    \AxiomC{\(\tau\)}
    \noLine
    \UnaryInfC{\(p, p, \Gamma' \Rightarrow \Delta\)}
    \DisplayProof
  \]
  The desired proof is \(\ctr(\tau) \vdash p, \Gamma' \Rightarrow \Delta\), which is irreducible since \(\ctr\) preserves irreducibility in the class of boolean proofs by Lemma~\ref{irreducibility-properties-in-structural-rules}.

  Case \(R\) is one of \((\botL), (\modal[n]{\GLP})\) or \((\ax)\) where \(p\) belongs to the weakening part.
  In these cases \(p\) must belong to the weakening part of the rule at the conclusion, so it suffices to delete \(p\) from the conclusion and we will obtain an irreducible proof of the desired sequent.

  Case \(R\) is one of \((\botR), (\toL), (\toR)\).
  In these cases \(\pi\) is of shape
  \[
    \AxiomC{\(\ldots\)}
    \AxiomC{\(\pi_j\)}
    \noLine
    \UnaryInfC{\(\Gamma_j \Rightarrow \Delta_j, p\)}
    \AxiomC{\(\ldots\)}
    \RightLabel{\(R\)}
    \TrinaryInfC{\(\Gamma \Rightarrow \Delta, p\)}
    \DisplayProof
  \]
  We can apply invertibility of \(R\) preserving local cut-freeness, booleanity and irreducibility (in the class of locally cut-free proofs in the case of \((\toL)\)) to \(\tau\) obtaining locally cut-free irreducible boolean proofs \(\tau_j \vdash p, \Gamma_j \Rightarrow \Delta_j\).
  Applying the induction hypothesis to \((\pi_j, \tau_j)\), since \(\hg(\pi_j) < \hg(\pi)\), we obtain irreducible proofs \(\rho_j \vdash \Gamma_j \Rightarrow \Delta_j\).
  The desired irreducible proof is
  \[
    \AxiomC{\(\ldots\)}
    \AxiomC{\(\rho_j\)}
    \noLine
    \UnaryInfC{\(\Gamma_j \Rightarrow \Delta_j\)}
    \AxiomC{\(\ldots\)}
    \RightLabel{\(R\)}
    \TrinaryInfC{\(\Gamma \Rightarrow \Delta\)}
    \DisplayProof
  \]
\end{proof}

The next lemma will be the key step in the proof of irreducibility, in it we show how we can, given irreducible proofs of the premises of a cut, how to obtain a (possibly reducible) proof whose cut measure is strictly smaller than the one obtained by simply applying the cut.
The iteration of this process will produce irreducible proofs.

\begin{lemma}\label{cut-reduction}
  Let \(\pi \vdash \Gamma \Rightarrow \Delta, \chi\) and \(\tau \vdash \chi, \Gamma \Rightarrow \Delta\) be irreducible boolean maximal proofs without trivial cuts in \(\g{\GLP_l} + \cut\).
  Then there is a proof \(\rho \vdash \Gamma \Rightarrow \Delta\) in \(\g{\GLP_l} + \cut\) such that \(\alpha \in m(\rho)\) implies \(\alpha < m(\Gamma \Rightarrow \Delta; \chi)\).
\end{lemma}
\begin{proof}
  We start by induction on \(\hg(\pi) + \hg(\tau)\) and a case distinction on whether the last rule of either proof is a cut.

  Case either \(\pi\) or \(\tau\) end in a cut.
  Assume \(\pi\) ends in a cut, the case for \(\tau\) is analogous.
  Then \(\pi\) is of shape
  \[
    \AxiomC{\(\pi_0\)}
    \noLine
    \UnaryInfC{\(\Gamma \Rightarrow \Delta, \chi, \chi'\)}
    \AxiomC{\(\pi_1\)}
    \noLine
    \UnaryInfC{\(\chi', \Gamma \Rightarrow \Delta, \chi\)}
    \RightLabel{\(\cut\)}
    \BinaryInfC{\(\Gamma \Rightarrow \Delta, \chi\)}
    \DisplayProof
  \]
  Since \(\pi\) is irreducible and does not have trivial cuts we have that \(\chi' \in \sub(\Gamma,\Delta, \chi) \setminus \set{\chi}\).
  Note that \(\pi_0\) and \(\pi_1\) are irreducible boolean maximal proofs without trivial cuts, and since \(\tau\) is an irreducible boolean proof so are the proofs \(\wk(\tau) \vdash \chi, \Gamma \Rightarrow \Delta, \chi'\) and \(\wk(\tau) \vdash \chi, \chi', \Gamma \Rightarrow \Delta\).
  Then we can apply Theorem~\ref{maximal-irreducible-without-trivial-cuts} and obtain irreducible boolean maximal proofs without trivial cuts \(\tau_0 \vdash \chi, \Gamma \Rightarrow \Delta, \chi'\) and \(\tau_1 \vdash \chi, \chi', \Gamma \Rightarrow \Delta\) such that \(\hg(\tau_i) \leq \hg(\wk(\tau)) \leq \hg(\tau)\).
  We can apply the induction hypothesis to \((\pi_0, \tau_0)\) and to \((\pi_1, \tau_1)\) obtaining proofs \(\rho_0 \vdash \Gamma \Rightarrow \Delta, \chi'\) and \(\rho_1 \vdash \chi', \Gamma \Rightarrow \Delta\) such that for \(\alpha \in m(\rho_0)\) we have that \(\alpha < m(\Gamma \Rightarrow \Delta, \chi'; \chi)\) and for \(\alpha \in m(\rho_1)\) we have that \(\alpha < m(\chi', \Gamma \Rightarrow \Delta; \chi)\).
  Then the desired proof \(\rho\) is
  \[
    \AxiomC{\(\rho_0\)}
    \noLine
    \UnaryInfC{\(\Gamma \Rightarrow \Delta, \chi'\)}
    \AxiomC{\(\rho_1\)}
    \noLine
    \UnaryInfC{\(\chi', \Gamma \Rightarrow \Delta\)}
    \RightLabel{\(\cut\)}
    \BinaryInfC{\(\Gamma \Rightarrow \Delta\)}
    \DisplayProof
  \]
  Let us show that if \(\alpha \in m(\rho)\) then \(\alpha < m(\Gamma \Rightarrow \Delta;\chi)\).
  Assume \(\alpha\) is the measure of a cut in \(\rho_0\), the case for \(\rho_1\) is analogous.
  Then we have that \(\alpha < m(\Gamma \Rightarrow \Delta,\chi';\chi)\) but by Lemma~\ref{weakening-measure-reduction}, since \(\chi' \in \sub(\Gamma,\Delta,\chi)\), we have that \(m(\Gamma \Rightarrow \Delta, \chi'; \chi) \leq m(\Gamma \Rightarrow \Delta; \chi)\), obtaining the desired inequality.
  The only cut left to consider is the displayed cut of \(\rho\).
  If \(\chi' \in \sub(\Gamma, \Delta)\) then the cut is irreducible and we have nothing to do, so assume that \(\chi' \not \in \sub(\Gamma, \Delta)\).
  Since we had that \(\chi' \in \sub(\Gamma, \Delta, \chi) \setminus \set{\chi}\) we conclude \(\chi' \in \sub(\chi) \setminus \set{\chi}\).
  This means that \(|\chi'| < |\chi|\) and then \(m(\Gamma \Rightarrow \Delta; \chi') < m(\Gamma \Rightarrow \Delta; \chi)\), as desired.

  Case neither \(\pi\) nor \(\tau\) end in a cut.
  Since \(\pi\) and \(\tau\) are boolean this implies that \(\pi\) and \(\tau\) are locally cut-free.
  We proceed by subcases on the shape of \(\chi\).

  Subcase \(\chi = p\) propositional variable.
  It suffices to apply Lemma~\ref{cut-irreducibility-prop-variable} to obtain an irreducible proof of \(\Gamma \Rightarrow \Delta\).

  Subcase \(\chi = \bot\).
  It suffices to apply the invertibility of \((\botR)\) preserving irreducibility, Lemma~\ref{irreducibility-properties-in-structural-rules}, to \(\pi\) obtaining an irreducible proof of \(\Gamma \Rightarrow \Delta\).

  Subcase \(\chi = \chi_0 \to \chi_1\).
  We have that \(\pi \vdash \Gamma \Rightarrow \Delta, \chi_0 \to \chi_1\) and \(\tau \vdash \chi_0 \to \chi_1, \Gamma \Rightarrow \Delta\).
  Using invertibility of \((\toL)\) and \((\toR)\) preserving irreducibility in the class of locally cut-free proofs, Lemma~\ref{irreducibility-properties-in-structural-rules}, we obtain irreducible proofs \(\pi_0 \vdash \chi_0, \Gamma \Rightarrow \Delta, \chi_1\), \(\tau_0 \vdash \chi_1, \Gamma \Rightarrow \Delta\) and \(\tau_1 \vdash \Gamma \Rightarrow \Delta,\chi_0\).
  By admissibility of \((\wk)\) preserving irreducibility, Lemma~\ref{irreducibility-properties-in-structural-rules}, we obtain an irreducible proof \(\wk(\tau_0) \vdash \chi_1, \chi_0, \Gamma \Rightarrow \Delta\).
  Then the desired proof is
  \[
    \AxiomC{\(\tau_1\)}
    \noLine
    \UnaryInfC{\(\Gamma \Rightarrow \Delta, \chi_0\)}
    \AxiomC{\(\pi_0\)}
    \noLine
    \UnaryInfC{\(\chi_0, \Gamma \Rightarrow \Delta, \chi_1\)}
    \AxiomC{\(\wk(\tau_0)\)}
    \noLine
    \UnaryInfC{\(\chi_1,\chi_0, \Gamma \Rightarrow \Delta\)}
    \RightLabel{\(\cut\)}
    \BinaryInfC{\(\chi_0, \Gamma \Rightarrow \Delta\)}
    \RightLabel{\(\cut\)}
    \BinaryInfC{\( \Gamma \Rightarrow \Delta\)}
    \DisplayProof
  \]
  Notice that the condition on the measure is fulfilled since \(|\chi_0|,|\chi_1| < |\chi_0 \to \chi_1|\) and \(\pi_0, \wk(\tau_0), \tau_1\) are irreducible.

  Subcase \(\chi = \nec_n \chi_0\).
  We proceed by cases on the last rule \(R\) of \(\tau\), notice that \(R = (\cut)\) is discarded.
  If \(R = (\ax)\) or \(\botL\) then \(\nec_n \chi_0\) would belong to the weakening part of \(\tau\) and we can safely delete it and still have an irreducible proof.

  Assume \(R \in \set{(\botR), (\toL), (\toR)}\).
  In this case \(\tau\) is of shape
  \[
  \AxiomC{\(\cdots\)}
  \AxiomC{\(\tau_j\)}
  \noLine
  \UnaryInfC{\(\nec_n \chi_0, \Gamma_j \Rightarrow \Delta_j\)}
  \AxiomC{\(\cdots\)}
  \RightLabel{\(R\)}
  \TrinaryInfC{\(\nec_n \chi_0, \Gamma \Rightarrow \Delta\)}
  \DisplayProof
  \]
  where \(\nec_n \chi_0\) is an auxiliary formula so it appears in the conclusion of all the \(\tau_j\)'s.
  Then using invertibility preserving irreducibility (in the class of locally cut-free proofs in the case of \((\toL)\)), Lemma~\ref{irreducibility-properties-in-structural-rules}, we can obtain \(\pi_j \vdash \Gamma_j \Rightarrow \Delta_j, \nec_n \chi_0\) boolean irreducible proofs which we can assume (without increasing the height) to be maximal and without trivial cuts by Theorem~\ref{maximal-irreducible-without-trivial-cuts}.
  By the induction hypothesis applied to each pair \((\pi_j, \tau_j)\) we obtain proofs \(\rho_j \vdash \Gamma_j \Rightarrow \Delta_j\) in \(\g{\GLP_l} + \cut\) such that \(\alpha \in m(\rho_j)\) implies \(\alpha < m(\Gamma_j \Rightarrow \Delta_j; \chi)\).
  Then the desired proof is
  \[
  \AxiomC{\(\cdots\)}
  \AxiomC{\(\rho_j\)}
  \noLine
  \UnaryInfC{\(\Gamma_j \Rightarrow \Delta_j\)}
  \AxiomC{\(\cdots\)}
  \RightLabel{\(R\)}
  \TrinaryInfC{\(\Gamma \Rightarrow \Delta\)}
  \DisplayProof
  \]
  and the condition on the measure is fulfilled by using that \(m(\Gamma_j \Rightarrow \Delta_j; \chi) \leq m(\Gamma \Rightarrow \Delta; \chi)\) thanks to Lemma~\ref{propositional-step-measure}.

  Finally, assume that \(R = (\modal[m]{\GLP})\) for some \(m\).
  If \(\nec_n \chi_0\) belongs to the weakening part, again we can safely delete it.
  Otherwise, we have that \(\pi\) and \(\tau\) will be respectively of shape
  \[
    \AxiomC{\(\pi\)}
    \noLine
    \UnaryInfC{\(\set{\nec_i \Sigma_i}_{i < l}, \Gamma' \Rightarrow \nec_m \phi, \set{\nec_i \Theta_i}_{i < l}, \Delta', \nec_n \chi_0\)}
    \DisplayProof
    \qquad
    \AxiomC{\(\tau_0\)}
    \noLine
    \UnaryInfC{\(\necd_n \chi_0, \set{\necd_i \Sigma_i}_{i \leq m}, \nec_m \phi \Rightarrow \phi, \set{\nec_i \Theta_i}_{i < m} \)}
    \RightLabel{\(\modal[m]{\GLP}\)}
    \UnaryInfC{\(\nec_n \chi_0, \set{\nec_i \Sigma_i}_{i < l}, \Gamma' \Rightarrow \nec_m \phi, \set{\nec_i \Theta_i}_{i < l}, \Delta' \)}
    \DisplayProof
  \]
  where \(n \leq m\), \(\Gamma = \set{\nec_i \Sigma_i}_{i < l}, \Gamma'\), \(\Delta = \nec_m \phi, \set{\nec_i \Theta_i}_{i < l}, \Delta'\) and \(\Gamma',\Delta'\) do not contain \(\nec\)-formulas by maximality.
  As \(\pi\) is an irreducible maximal proof without trivial cuts, we can take its core obtaining a derivation
  \[
    \AxiomC{\(\set{\set{\nec_j \Sigma^k_j}_{j \leq n}, \Gamma^k \Rightarrow \set{\nec_j \Theta^k_j}_{j < n}, \Delta^k}_{k < K}\)}
    \noLine
    \UnaryInfC{\(\core{\nec_n \chi_0}(\pi)\)}
    \noLine
    \UnaryInfC{\(\set{\nec_i \Sigma_i}_{i < l}, \Gamma' \Rightarrow \nec_m \phi, \set{\nec_i \Theta_i}_{i < l}, \Delta' \)}
    \DisplayProof
  \]
  and remember we have subproofs \(\pi_k\) of \(\pi\) (so each of them irreducible) for \(k < K\) such that \(\pi_k \vdash \set{\necd_j \Sigma^k_j}_{j \leq n}, \nec_n \chi_0 \Rightarrow \chi_0, \set{\nec_j \Theta^k_j}_{j < n}\).
  Define the set of \emph{active} formulas as \(\Xi = \Union_{k < K}\left(\Union_{j \leq n} \nec_j \Sigma^k_j \union \Union_{j < n} \nec_j \Theta^k_j\right)\).
  Then the desired proof will be
  \[
    \tag{PT1}
    \AxiomC{\(\left[\begin{matrix} \rho_{\Xi_0,\Xi_1} \\ \set{\nec_i \Sigma_i}_{i < l}, \Gamma', \Xi_0 \Rightarrow \nec_m \phi, \set{\nec_i \Theta_i}_{i < l}, \Delta', \Xi_1 \end{matrix} \right]_{\Xi_0 \uplus \Xi_1 = \Xi}\)}
    \RightLabel{\(\cut\)}
    \doubleLine
    \UnaryInfC{\(\set{\nec_i \Sigma_i}_{i < l}, \Gamma' \Rightarrow \nec_m \phi, \set{\nec_i \Theta_i}_{i < l}, \Delta'\)}
    \DisplayProof
  \]
where \(\Xi_0 \uplus \Xi_1 = \Xi\) means that \((\Xi_0, \Xi_1)\) is a partition of \(\Xi\).
It remains to define each of the \(\rho_{\Xi_0,\Xi_1}\), there are three cases.
\begin{enumerate}
  \item Assume there is a \(k < K\) such that \(\Union_{j \leq n} \nec_j \Sigma^k_j \subseteq \Xi_0\) and \(\Union_{j < n}\nec_j \Theta^k_j \subseteq \Xi_1\).
  Additionally, assume that \(\nec_m \phi \in \Union_{i < l} \nec_i \Sigma_i \union \Union_{j \leq n} \nec_j \Sigma^k_j\), then \(\rho_{\Xi_0,\Xi_1}\) is
  \[
    \AxiomC{}
    \RightLabel{\(\Ax\)}
    \UnaryInfC{\(\set{\nec_i \Sigma_i}_{i < l}, \Gamma', \Xi_0 \Rightarrow \nec_m \phi, \set{\nec_i \Theta_i}_{i < l}, \Delta', \Xi_1\)}
    \DisplayProof
  \]
  \item Assume there is a \(k < K\) such that \(\Union_{j \leq n} \nec_j \Sigma^k_j \subseteq \Xi_0\) and \(\Union_{j < n}\nec_j \Theta^k_j \subseteq \Xi_1\).
  Additionally, assume that \(\nec_m \phi \not \in \Union_{i < l} \nec_i \Sigma_i \union \Union_{j \leq n} \nec_j \Sigma^k_j\).
  We remember that we have a subproof \(\pi_k\) of \(\pi\) such that \(\pi_k \vdash \set{\necd_j \Sigma^k_j}_{j \leq n}, \nec_n \chi_0 \Rightarrow \chi_0, \set{\nec_j \Theta^k_j}_{j < n}\).
  The desired proof is
  {\small
  \[
    \tag{PT2}
    \AxiomC{\(\pi_k\)}
    \noLine
    \UnaryInfC{\(\set{\necd_j \Sigma^k_j}_{j \leq n}, \nec_n \chi_0 \Rightarrow \chi_0, \set{\nec_j \Theta^k_j}_{j < n}\)}
    \RightLabel{\(\modal[n]{\GLP}\)}
    \UnaryInfC{\(\nec_m \phi, \Pi \Rightarrow \phi, \Lambda, \nec_n \chi_0\)}
    \AxiomC{\(\wk(\pi_k)\)}
    \noLine
    \UnaryInfC{\(\nec_m \phi, \nec_n \chi_0, \Pi \Rightarrow \phi, \chi_0, \Lambda\)}
    \AxiomC{\(\wk(\tau_0)\)}
    \noLine
    \UnaryInfC{\(\necd_n \chi_0, \nec_m \phi, \Pi \Rightarrow \phi, \Lambda\)}
    \RightLabel{\(\cut\)}
    \BinaryInfC{\(\nec_n \chi_0,\nec_m \phi, \Pi \Rightarrow \phi, \Lambda\)}
    \RightLabel{\(\cut\)}
    \BinaryInfC{\( \nec_m \phi, \Pi \Rightarrow \phi, \Lambda\)}
    \dashedLine
    \UnaryInfC{\(\set{\necd_i \Sigma_i}_{i \leq m}, \set{\necd_j \Sigma^k_j}_{j \leq n}, \nec_m \phi \Rightarrow \phi, \set{\nec_i \Theta_i}_{i < m}, \set{\nec_j \Theta^k_j}_{j < n}\)}
    \RightLabel{\(\modal[m]{\GLP}\)}
    \UnaryInfC{\(\set{\nec_i \Sigma_i}_{i < l}, \Gamma', \Xi_0 \Rightarrow \nec_m \phi, \set{\nec_i \Theta_i}_{i < l}, \Delta', \Xi_1\)}
    \DisplayProof
  \]
  }
  where \(\Pi = \set{\necd_i \Sigma_i}_{i \leq m}, \set{\necd_j \Sigma^k_j}_{j \leq n}\) and \(\Lambda =\set{\nec_i \Theta_i}_{i < m}, \set{\nec_j \Theta^k_j}_{j < n}\).
  Remember that \(n \leq m\), as otherwise the displayed modal rule would not work.
  \item Assume for each \(k < K\) either \(\Union_{j \leq n} \nec_j \Sigma^k_j \not\subseteq \Xi_0\) or \(\Union_{j < n} \nec_j \Theta^k_j \not\subseteq \Xi_1\).
  This means that for any \(k < K\) there is a \(\psi \in \bigcup_{j \leq n} \nec_j \Sigma^k_j\) such that \(\psi \not\in \Xi_0\) or there is a \(\psi \in \Union_{j < n} \nec_j \Theta^k_j\) such that \(\psi \not\in \Xi_1\).
  Since \(\Xi_0 \uplus \Xi_1 = \Xi\) in the first case \(\psi \in \Xi_1\) and in the second case \(\psi \in \Xi_0\).
  Let \(\Xi_0 = \set{\nec_j \Xi_{0,j}}_{j \leq n}\), then we define \(\rho_{\Xi_0,\Xi_1}\) as
  {\small
  \[
    \hspace*{-\leftmargin}
    \AxiomC{\(\left\{\overline{\set{\nec_j \Sigma^k_j}_{j \leq n}, \Gamma^k, \Xi_0 \Rightarrow \set{\nec_j \Theta^k_j}_{j < n}, \Delta^k, \Xi_1}\raisebox{1em}{\(\Ax\)}\right\}_{k < K} \cup \left\{\overline{\set{\nec_j \Sigma^k_j}_{j \leq n}, \Gamma^k, \set{\necd_j \Xi_{0,j}}_{j \leq n} \Rightarrow \set{\nec_j \Theta^k_j}_{j < n}, \Delta^k, \Xi_1}\raisebox{1em}{\(\Ax\)}\right\}_{k < K}\)}
    \noLine
    \UnaryInfC{\(\wk_{\nec}(\core{\nec_n \chi_0}(\pi))\)}
    \noLine
    \UnaryInfC{\(\set{\nec_i \Sigma_i}_{i < l}, \Gamma', \set{\nec_j \Xi_{0,j}}_{j \leq n} \Rightarrow \nec_m \phi, \set{\nec_i \Theta_i}_{i < l}, \Delta', \Xi_1\)}
    \dashedLine
    \UnaryInfC{\(\set{\nec_i \Sigma_i}_{i < l}, \Gamma', \Xi_0 \Rightarrow \nec_m \phi, \set{\nec_i \Theta_i}_{i < l}, \Delta', \Xi_1\)}
    \DisplayProof
  \]
  }
  where \(\wk_{\nec}\) has been applied with families of formulas \(\Xi_0\), \(\varnothing\) and \(\Xi_1\).
\end{enumerate}

It remains to show the condition on the measure.
First, let us consider the displayed cuts at proof tree (PT1).
As these formulas appear in \(\core{\nec_n \chi_0}(\pi)\) we have that \(\Xi \subseteq \sub(\Gamma, \Delta, \chi_0)\).
If the cut formula belongs to \(\sub(\Gamma, \Delta)\) then the cut is irreducible (as it will be analytic with a \(\nec\)-formula).
If the cut formula belongs to \(\sub(\chi_0)\) then the measure is smaller since the cut formula has smaller complexity than \(\chi = \nec_n \chi_0\).
It remains to consider the cuts at \(\rho_{\Xi_0,\Xi_1}\) for \(\Xi_0 \uplus \Xi_1 = \Xi\).
We have three cases corresponding to the three cases of the definition.
\begin{enumerate}
  \item In the first case since \(\rho_{\Xi_0,\Xi_1}\) is just an application of \(\Ax\) there is no cut.
  \item
    As \(\pi_k\) and \(\tau_0\) are subproofs of irreducible proofs they are still irreducible, Proposition~\ref{irreducible-subproofs}, so no reducible cuts occur on them.
    The application of \(\wk\) preserves irreducibility, Lemma~\ref{irreducibility-properties-in-structural-rules}, so in \(\rho_{\Xi_0;\Xi_1}\) there are only two cuts to consider, the two displayed cuts at proof tree (PT2).
    The top-most one has a cut formula with smaller complexity than \(\chi = \nec_n \chi_0\), so its measure is smaller.
    For the bottom most one we have the following
    \begin{align*}
      m(\nec_m \phi, \Pi \Rightarrow \phi, \Lambda; \nec_n \chi_0)
      &< m(\set{\nec_i \Sigma_i}_{i < l}, \Gamma', \set{\nec_i \Sigma^k_i}_{i \leq n} \Rightarrow \nec_m \phi, \set{\nec_i \Theta_i}_{i < l}, \Delta', \set{\nec_i \Theta^k_i}_{i < n}; \nec_n \chi_0)\\
      &\leq m(\set{\nec_i \Sigma_i}_{i < l}, \Gamma' \Rightarrow \nec_m \phi, \set{\nec_i \Theta_i}_{i < l}, \Delta'; \nec_n \chi_0)\\
      &= m(\Gamma \Rightarrow \Delta; \nec_n \chi_0)
    \end{align*}
      where the strict inequality is by Lemma~\ref{modal-step-measure-reduction} since \(\nec_m \phi \not \in \Union_{i < l}\nec_i \Sigma_i \cup \Union_{j \leq n} \nec_j \Sigma^k_j\) and \(\Gamma', \Delta'\) have no \(\nec\)-formulas and the weak inequality is by Lemma~\ref{weakening-measure-reduction} since \(\bigcup_{i \leq n} \nec_i \Sigma^k_i \subseteq \Xi_0 \subseteq \sub(\Gamma,\Delta,\chi)\) and \(\bigcup_{i < n} \nec_i \Theta^k_i \subseteq \Xi_1 \subseteq \sub(\Gamma, \Delta, \chi)\) as the formulas in \(\Xi_0, \Xi_1\) occur in \(\core{\nec_n \chi}(\pi)\).
    
      \item In the last case the only cuts are the one present in the derivation \(\wk_{\nec}^{\Xi_0;\Xi_1}(\core{\nec_n \chi_0}(\pi))\), as the proof obtained via \(\Ax\) does not have any cuts.
  Notice that in \(\core{\nec_n \chi_0}(\pi)\) every cut is irreducible or its cut formula belongs to \(\sub(\chi_0)\) and by Lemma~\ref{weakening-in-derivations} we know that this still holds in \(\wk_{\nec}(\core{\nec_n \chi_0}(\pi))\).
  Then every reducible cut will have a smaller measure since the complexity of its cut formula is smaller than the complexity of \(\nec_n \chi_0\), as desired. \qedhere
\end{enumerate}
\end{proof}

We can show the desired theorem.

\begin{theorem}\label{irreducibility}
  If \(\g{\GLP_l} + \cut \vdash S\) then \(S\) has an irreducible proof.
\end{theorem}
\begin{proof}
  Let \(\pi \vdash S\) be a reducible proof, we proceed by induction on the multiset ordering \(m(\pi)\).
  If \(m(\pi) = \varnothing\) then \(\pi\) is irreducible and we are done, otherwise there must be a top-most reducible cut so there is a subproof of \(\pi\) with shape
  \[
    \AxiomC{\(\pi_l\)}
    \noLine
    \UnaryInfC{\(\Gamma \Rightarrow \Delta, \chi\)}
    \AxiomC{\(\pi_r\)}
    \noLine
    \UnaryInfC{\(\chi, \Gamma \Rightarrow \Delta\)}
    \RightLabel{\(\cut\)}
    \BinaryInfC{\(\Gamma \Rightarrow \Delta\)}
    \DisplayProof
  \]
  for some irreducible \(\pi_l\), \(\pi_r\).
  Thanks to Theorem~\ref{proof-to-boolean} and Theorem~\ref{maximal-irreducible-without-trivial-cuts} there are irreducible boolean maximal proofs without trivial cuts \(\pi'_l \vdash \Gamma \Rightarrow \Delta,\chi\) and \(\pi'_r \vdash \chi, \Gamma \Rightarrow \Delta\).
  Then we can apply Lemma~\ref{cut-reduction} to obtain a proof \(\tau \vdash \Gamma \Rightarrow \Delta\) such that \(\alpha \in m(\tau)\) implies \(\alpha < m(\Gamma \Rightarrow \Delta; \chi)\).
  Let \(\rho\) be the result of replacing the subproof of \(\pi\) proving \(\Gamma \Rightarrow \Delta\) by \(\tau\), then it is easy to see that
  \[
    m(\rho) = (m(\pi) \setminus \set{m(\Gamma \Rightarrow \Delta; \chi)}) \union m(\tau).
  \]
  Since \(\alpha \in m(\tau)\) implies that \(\alpha < m(\Gamma \Rightarrow \Delta; \chi)\) and \(m(\tau)\) is a finite multiset we obtain that \(m(\rho) <_{\mathrm{ms}} m(\pi)\), so we can apply the induction hypothesis on it and obtain an irreducible proof.
\end{proof}

Combining this result with Proposition~\ref{localalize-in-fragment} and noticing that every proof in \(\g{\GLP_l} + \cut\) is a proof in \(\g{\GLP} + \cut\) for every \(l < \omega\), we obtain the following corollary.

\begin{corollary}\label{irreducibility-gGLP}
  If \(\g{\GLP} + \cut \vdash S\) then \(S\) has an irreducible proof.
\end{corollary}

Actually, thanks to this result we are able to obtain a converse of Proposition~\ref{localalize-in-fragment}.
First, let us make a definition.

\begin{definition}
  Given a formula \(\phi\) we define its \emph{modal height}, denoted \(\hg_{\nec}(\phi)\), as follows
  \begin{align*}
    &\hg_{\nec}(p) = 0,
    &&\hg_{\nec}(\bot) = 0, \\
    &\hg_{\nec}(\phi_0 \to \phi_1) = \max(\hg_{\nec}(\phi_0), \hg_{\nec}(\phi_1)),
    &&\hg_{\nec}(\nec_i \phi_0) = \max(i + 1, \hg_{\nec}(\phi_0)).
  \end{align*}
  Given a multiset \(\Gamma\) we define \(\hg_{\nec}(\Gamma) = \max \big(\set{\hg_{\nec}(\phi) \mid \phi \in \Gamma} \cup \set{0}\big)\), and given a sequent \(\Gamma \Rightarrow \Delta\) we define \(\hg_{\nec}(\Gamma \Rightarrow \Delta) = \max(\hg_{\nec}(\Gamma), \hg_{\nec}(\Delta))\).
\end{definition}

Then, using the subformula property in irreducible proofs, we obtain the desired converse of Proposition~\ref{localalize-in-fragment}.

\begin{corollary}
  If \(S\) is a sequent then \(\g{\GLP} + \cut \vdash S\) if and only if \(\g{\GLP_{\hg_{\nec}(S)}} + \cut \vdash S\).
\end{corollary}

We finish this section by proving that for \(\g{\GLP}\) this is the best we can do.
That is, we show an example of a provable sequent in the presence of cuts but that becomes impossible to prove in its absence.

\begin{theorem}
  The sequent \(\Rightarrow \nec_1 \nec_0 p, \nec_1 \neg \nec_0 p\) is provable in \(\g{\GLP} + \cut\) but not in \(\g{\GLP}\).
\end{theorem}
\begin{proof}
  The proof in \(\g{\GLP} + \cut\) is straightforward
  \[
    \AxiomC{}
    \RightLabel{\(\Ax\)}
    \UnaryInfC{\(\necd_0 p, \nec_1 \nec_0 p \Rightarrow \nec_0 p\)}
    \RightLabel{\(\modal[1]{\GLP}\)}
    \UnaryInfC{\(\nec_0 p \Rightarrow \nec_1 \nec_0 p, \nec_1 \neg \nec_0 p\)}
    \AxiomC{}
    \RightLabel{\(\Ax\)}
    \UnaryInfC{\(\nec_0 p, \nec_1 \neg\nec_0 p \Rightarrow \nec_0 p\)}
    \RightLabel{\(\negR\)}
    \UnaryInfC{\(\nec_1 \neg\nec_0 p \Rightarrow  \neg \nec_0 p, \nec_0 p\)}
    \RightLabel{\(\modal[1]{\GLP}\)}
    \UnaryInfC{\(\Rightarrow \nec_1 \nec_0 p, \nec_1 \neg \nec_0 p, \nec_0 p\)}
    \RightLabel{\(\cut\)}
    \BinaryInfC{\(\Rightarrow \nec_1 \nec_0 p, \nec_1 \neg \nec_0 p\)}
    \DisplayProof
  \]
  However, it is easy to see that a cut-free proof of that sequent can only be of the following two shapes:
  \[
    \AxiomC{}
    \noLine
    \UnaryInfC{\(\nec_0 p \Rightarrow p\)}
    \RightLabel{\(\modal[0]{\GLP}\)}
    \UnaryInfC{\(\nec_1 \nec_0 p \Rightarrow \nec_0 p\)}
    \RightLabel{\(\modal[1]{\GLP}\)}
    \UnaryInfC{\(\Rightarrow \nec_1 \nec_0 p, \nec_1 \neg \nec_0 p\)}
    \DisplayProof
    \qquad
    \AxiomC{}
    \noLine
    \UnaryInfC{\(\nec_0 p, \nec_1 \neg \nec_0 p \Rightarrow\)}
    \RightLabel{\(\botR\)}
    \UnaryInfC{\(\nec_0 p, \nec_1 \neg \nec_0 p \Rightarrow \bot\)}
    \RightLabel{\(\toR\)}
    \UnaryInfC{\(\nec_1 \neg \nec_0 p \Rightarrow \neg\nec_0 p\)}
    \RightLabel{\(\modal[1]{\GLP}\)}
    \UnaryInfC{\(\Rightarrow \nec_1 \nec_0 p, \nec_1 \neg \nec_0 p\)}
    \DisplayProof
  \]
  but neither of them is a proof and they cannot progress further.
\end{proof}

\section{Decidability and complexity of GLP}\label{sec:proof-search}
The decidability of \(\GLP\) has been proven multiple times via the finite model property.
That the theoremhood problem of \(\GLP\) is in \(\texttt{PSPACE}\) was proven by Shapirovsky in~\cite{Shapirovsky2008} using a polynomial time translation into \(\mathsf{J}\). Our proof will be rather different, we will proceed directly in \(\GLP\) using the sequent calculus \(\g{\GLP} + \icut\). This will directly show the decidability of the logic, for the complexity we will need to refine the proof search game.

\subsection{Saturated sequents}

We start with the notion of saturation.
The idea is that a sequent will be saturated when it is impossible to apply an invertible rule to it and obtain new information about the sequent.
For this it will be useful to work with set-sequents, so we remember that given a multiset \(\Gamma\) we will write \(\Gamma^s\) to mean the contraction of \(\Gamma\), i.e., \(\Gamma^s\) is a multiset with exactly the same formulas as \(\Gamma\) but each of them occurs exactly once.
Given a sequent \(S = (\Gamma \Rightarrow \Delta)\) we define \(S^s := (\Gamma^s \Rightarrow \Delta^s)\).

\begin{definition}
  Let \(\Gamma \Rightarrow \Delta\) be a set sequent.
  We say that \(\Gamma \Rightarrow \Delta\) is \emph{saturated} if
  \begin{enumerate}
    \item for every \(\phi \to \psi \in \Gamma\) we have \(\phi \in \Delta\) or \(\psi \in \Gamma\),
    \item for every \(\phi \to \psi \in \Delta\) we have \(\phi \in \Gamma\) and \(\psi \in \Delta\),
    \item for every \(\nec_n \phi \in \sub(\Gamma,\Delta)\) we have \(\nec_n \phi \in \Gamma \cup \Delta\).
  \end{enumerate}
  Given two set sequents \(S'\) and \(S\) we say that \(S'\) is a \emph{saturation of \(S\)} if
  \begin{enumerate}
    \item (Extension) \(S \subseteq S'\),
    \item (Saturation) \(S'\) is saturated, and
    \item (Analyticity) Every formula of \(S'\) is in \(\sub(S)\).
  \end{enumerate}
  We will denote the set of saturations of \(S\) as \(\sat(S)\).
\end{definition}

The following proposition is easy to establish using the definition of saturation.

\begin{proposition}
  For any set sequent \(\Gamma \Rightarrow \Delta\) we have the following.
  \begin{enumerate}
    \item \(\phi \to \psi \in \Gamma\), \(\phi \not \in \Delta\) and \(\psi \not \in \Gamma\) implies that \(\sat(\Gamma \Rightarrow \Delta) = \sat(\set{\psi} \cup \Gamma \Rightarrow \Delta) \cup \sat(\Gamma \Rightarrow \set{\phi} \cup \Delta)\).
    \item \(\phi \to \psi \in \Delta\) and (\(\phi \not \in \Gamma\) or \(\psi \not \in \Delta\)) implies that \(\sat(\Gamma \Rightarrow \Delta) = \sat(\set{\phi} \cup \Gamma \Rightarrow \set{\psi} \cup \Delta)\).
    \item \(\nec_n \phi \in \sub(\Gamma, \Delta)\) and \(\nec_n \phi \not \in \Gamma \cup \Delta\) implies that \(\sat(\Gamma \Rightarrow \Delta) = \sat(\set{\nec_n \phi} \cup \Gamma \Rightarrow \Delta) \cup \sat(\Gamma \Rightarrow \set{\nec_n \phi} \cup \Delta)\).
    \item \(\sat(S)\) is finite.
  \end{enumerate}
\end{proposition}

Finally, by admissibility of weakening and contraction, it is trivial that if a sequent \(S\) is provable in \(\g{\GLP} + \icut\) then all the saturations of its contraction \(S^s\) are provable in \(\g{\GLP} + \icut\).
We show the opposite direction.

\begin{lemma}
  The rule
  \[
    \AxiomC{\((\Gamma', \Phi \Rightarrow \Delta', \Psi)_{(\Gamma' \Rightarrow \Delta') \in \sat(\Gamma^s \Rightarrow \Delta^s)}\)}
    \RightLabel{\(\sat\)}
    \UnaryInfC{\(\Gamma, \Phi \Rightarrow \Delta, \Psi\)}
    \DisplayProof
  \]
  is derivable with rules \(\set{(\toL), (\toR), (\icut), (\wk), (\ctr)}\).
\end{lemma}
\begin{proof}
  We proceed by induction on the measure \(|\sub(\Gamma,\Delta) \setminus \Gamma| + |\sub(\Gamma,\Delta) \setminus \Delta|\) and cases on \(\Gamma^s \Rightarrow \Delta^s\) being saturated.
   If \(\Gamma^s \Rightarrow \Delta^s\) is saturated, then \((\Gamma^s \Rightarrow \Delta^s) \in \sat(\Gamma^s \Rightarrow \Delta^s)\) and the desired derivation is
  \[
    \AxiomC{\(\Gamma^s, \Phi \Rightarrow \Delta^s, \Psi\)}
    \RightLabel{\(\wk\)}
    \UnaryInfC{\(\Gamma, \Phi \Rightarrow \Delta, \Psi\)}
    \DisplayProof
  \]
Now assume that \(\Gamma^s \Rightarrow \Delta^s\) is not saturated, there are three cases.
\begin{enumerate}
  \item There is a \(\phi \to \psi \in \Gamma^s\) such that \(\phi \not \in \Delta^s\) and \(\psi \not \in \Gamma^s\).
  Since \(\sat(\Gamma^s \Rightarrow \Delta^s) = \sat(\set{\psi} \cup \Gamma^s \Rightarrow \Delta^s) \cup \sat(\Gamma^s \Rightarrow \Delta^s \cup \set{\phi})\) the desired derivation is
  \[
    \AxiomC{\((\Gamma_0, \Phi \Rightarrow \Delta_0, \Psi)_{(\Gamma_0 \Rightarrow \Delta_0) \in \sat(\set{\psi} \cup \Gamma^s \Rightarrow \Delta^s)}\)}
    \RightLabel{\(\sat\)}
    \UnaryInfC{\(\psi, \Gamma, \Phi \Rightarrow \Delta, \Psi\)}
    \AxiomC{\((\Gamma_1, \Phi \Rightarrow \Delta_1, \Psi)_{(\Gamma_1 \Rightarrow \Delta_1) \in \sat(\Gamma^s \Rightarrow \Delta^s \cup \set{\phi})}\)}
    \RightLabel{\(\sat\)}
    \UnaryInfC{\(\Gamma, \Phi \Rightarrow \Delta, \phi, \Psi\)}
    \RightLabel{\(\toL\)}
    \BinaryInfC{\(\phi \to \psi, \Gamma, \Phi \Rightarrow \Delta, \Psi\)}
    \RightLabel{\(\ctr\)}
    \UnaryInfC{\(\Gamma, \Phi \Rightarrow \Delta, \Psi\)}
    \DisplayProof
  \]
  \item There is a \(\phi \to \psi \in \Delta^s\) such that \(\phi \not \in \Gamma^s\) or \(\psi \not \in \Delta^s\).
  Since \(\sat(\Gamma^s \Rightarrow \Delta^s) = \sat(\set{\phi} \cup \Gamma^s \Rightarrow \Delta^s \cup \set{\psi})\) the desired derivation is
  \[
    \AxiomC{\((\Gamma_0, \Phi \Rightarrow \Delta_0, \Psi)_{(\Gamma_0 \Rightarrow \Delta_0) \in \sat(\set{\phi} \cup \Gamma^s \Rightarrow \Delta^s \cup \set{\psi})}\)}
    \RightLabel{\(\sat\)}
    \UnaryInfC{\(\set{\phi}, \Gamma, \Phi \Rightarrow \Delta, \set{\psi}, \Psi\)}
    \RightLabel{\(\toR\)}
    \UnaryInfC{\(\Gamma, \Phi \Rightarrow \Delta, \phi \to \psi, \Psi\)}
    \RightLabel{\(\ctr\)}
    \UnaryInfC{\(\Gamma, \Phi\Rightarrow \Delta, \Psi\)}
    \DisplayProof
  \]
  \item There is a \(\nec_n \phi \in \sub(\Gamma^s \cup \Delta^s)\) such that \(\nec_n \phi \not \in \Gamma^s \cup \Delta^s\).
  Since \(\sat(\Gamma^s \Rightarrow \Delta^s) = \sat(\set{\nec_n \phi} \cup \Gamma^s \Rightarrow \Delta^s) \cup \sat(\Gamma^s \Rightarrow \set{\nec_n \phi} \cup \Delta^s)\)  the desired derivation is
  \[
    \AxiomC{(\(\Gamma_0, \Phi \Rightarrow \Delta_0, \Psi)_{(\Gamma_0 \Rightarrow \Delta_0) \in \sat( \Gamma^s \Rightarrow \Delta^s\cup\set{\nec_n \phi})}\)}
    \RightLabel{\(\sat\)}
    \UnaryInfC{\(\Gamma, \Phi \Rightarrow \Delta,\set{\nec_n \phi}, \Psi\)}
    \AxiomC{(\(\Gamma_1, \Phi \Rightarrow \Delta_1, \Psi)_{(\Gamma_1 \Rightarrow \Delta_1) \in \sat(\set{\nec_n \phi} \cup \Gamma^s \Rightarrow \Delta^s)}\)}
    \RightLabel{\(\sat\)}
    \UnaryInfC{\(\set{\nec_n \phi}, \Gamma, \Phi \Rightarrow \Delta, \Psi\)}
    \RightLabel{\(\icut\)}
    \BinaryInfC{\(\Gamma, \Phi \Rightarrow \Delta, \Psi\)}
    \DisplayProof
  \]
\end{enumerate}
\end{proof}

\subsection{The proof search game}

In the proof search games two players, Verifier and Refuter, compete with each other.
Given a sequent \(S\), Verifier will try to show that it is provable in \(\g{\GLP} + \cut\) while Refuter will try to show that it is not provable.
If we want this game to be well-behaved, particularly if we want that the tree of all possible games given a starting position is finite, we will need to use the fact that irreducible proofs are enough, since otherwise to any sequent an arbitrary cut could be performed, giving infinitely many options.

\begin{definition}
  We define the \emph{proof search for \(\GLP\)}, denoted as \(\ps{\GLP}\), as the rule set such that
  \begin{enumerate}
    \item the positions of Player 0 form the set \(\mathrm{Seq} \times \set{0}\), Player 0 is also called \emph{Refuter};
    \item the positions of Player 1 form the set \(\set{S \in \mathrm{Seq} \mid S \text{ saturated and not extended axiomatic }} \times \set{1}\), Player 1 is also called \emph{Verifier};
    \item We define the moves on the arena as follows:
    \begin{enumerate}
      \item \((S,0) \rightsquigarrow (S',1)\) if \(S'\) is a saturation of \(S^s\) that is not extended axiomatic, and
      \item \((S,1) \rightsquigarrow (S',0)\) if \((S',S)\) is a maximal instance of \((\modal[n]{\GLP})\) for some \(n\). \qedhere
    \end{enumerate}
  \end{enumerate}
  Given a sequent \(S\) we will write \(\ps{\GLP} @ S\) to mean \(\ps{\GLP} @ (S,0)\).
\end{definition}

\begin{lemma}
  For any sequent \(S\) the game \(\ps{\GLP} @ S\) is short.
\end{lemma}
\begin{proof}
  Let \(S\) be an \(\mathcal{L}_{< l}\)-sequent, we note that \(\rightsquigarrow\) is conversely wellfounded as for any position \((\Gamma \Rightarrow \Delta,b)\) we can define the measure
  \[
    \Big(\sum_{i < l} \omega^{l - i} |\sub_{\nec_i}(\Gamma,\Delta) \setminus (\Gamma \cap \mathrm{Box}_i)|\Big) + (1 - b).
  \]
  Since \(S_1\) being a saturation of \(S_0^s\) implies that \(S_0 \subseteq S_1 \subseteq \sub(S_0)\) we clearly have that \((S_0,0) \rightsquigarrow (S_1,1)\) implies that the measure does not increase in the \(\omega^l,\ldots,\omega\)-coefficients and strictly decreases in the \(\omega^0\)-coefficient.
  Using that the positions of verifier are not extended axiomatic sequents, and by virtue of the shape of maximal instances of \((\modal[n]{\GLP})\), with a reasoning analogous to Lemma~\ref{modal-step-measure-reduction} we obtain that in a move of shape \((S_0, 1) \rightsquigarrow (S_1, 0)\) the measure strictly decreases.
  Then the measure strictly decreases after every move, so every run must be finite.

  At the same time, by induction on the measure above, we can show that every game has finitely many subgames.
  In particular, for this to work it is necessary that any sequent has finitely many saturations and for any sequent there are only finitely many instances of the modal rule such that the sequent can be its conclusion.
\end{proof}

As is widely known, short games are effectively positionally determined~\cite{Zermelo1913}.

\begin{theorem}
  For any sequent \(S\), the proof search game \(\ps{\GLP}@S\) is positionally determined.
  Additionally the player with the positional winning strategy can be calculated effectively.
\end{theorem}

\subsection{Decidability}

To establish the decidability of \(\GLP\) via proof search there is only one missing step: prove the correspondence between proofs and positional winning strategies of verifier.

\begin{lemma}\label{proofs-and-winning-strategies}
  For any sequent \(S\) we have the following.
  \begin{enumerate}
    \item \(\g{\GLP} + \icut \vdash S\) if and only if Verifier has a positional winning strategy of \(\ps{\GLP} @ S\).
    \item \(\g{\GLP} + \icut \not\vdash S\) if and only if Refuter has a positional winning strategy of \(\ps{\GLP} @ S\).
  \end{enumerate}
\end{lemma}
\begin{proof}
  \emph{Proof of 1}.
  We start with the only if direction, we claim that it suffices to prove the following two claims:
  \begin{enumerate}
    \item for any saturated and not extended axiomatic sequent \(S_0\) such that \(\g{\GLP} + \icut \vdash S_0\) there is a sequent \(S_1\) such that \((S_0,1) \rightsquigarrow (S_1,0)\) and \(\g{\GLP}+ \icut \vdash S_1\), and
    \item for any sequent \(S_0\) if \(\g{\GLP} + \icut \vdash S_0\) and \((S_0,0) \rightsquigarrow (S_1,1)\) then \(\g{\GLP} + \icut \vdash S_1\).
  \end{enumerate}
  Let us show that these conditions suffice.
  We define a function \(s_1\) such that given a saturated and not extended axiomatic sequent \(S_0\) such that \(\g{\GLP} + \icut \vdash S_0\) it picks an element from the non-empty set \(\set{S_1 \mid (S_0,1) \rightsquigarrow (S_1,0) \text{ and } \g{\GLP} + \icut \vdash S_1}\) and picks an arbitrary move in case the sequent is not provable, such a function exists thanks to the first claim.
  It is straightforward that any \(s_1\)-consistent play is won by verifier, as in any \(s_1\)-consistent play every reachable sequent is provable in \(\g{\GLP} + \icut\) (note that the starting sequent \(S\) is provable in \(\g{\GLP} + \icut\) by assumption) and then \(s_1\) always provides a move for verifier.
  It remains to prove both claims.

  \emph{Proof of claim 1}.
  In fact we are going to show that for any saturated and not extended axiomatic sequent \(S_0\) such that \(\g{\GLP} + \icut \vdash S_0\) with a boolean proof there is a sequent \(S_1\) such that \((S_0,1) \rightsquigarrow (S_1,0)\) and \(\g{\GLP}+ \icut \vdash S_1\).
  This will be enough as any irreducible proof can be transformed into a boolean irreducible proof of the same sequent by Theorem~\ref{proof-to-boolean}.
  
  Assume there is a boolean proof \(\pi \vdash \Gamma \Rightarrow \Delta\) in \(\g{\GLP} + \icut\) where \(\Gamma \Rightarrow \Delta\) is a saturated and not extended axiomatic sequent.
  We proceed by induction on the height of \(\pi\) and cases on the last rule \(R\) of \(\pi\).
  As the sequent is not extended axiomatic the cases of \(R = (\ax)\) or \(R = (\botL)\) are impossible.
  If \(R \in \set{(\botR), (\toL), (\toR), (\icut)}\) it suffices to use that \(\Gamma \Rightarrow \Delta\) is saturated together with the admissibility preserving height, booleanity and irreducibility of \(\wk\) and \(\ctr\) in the class of boolean proofs.
  Finally, assume that \(R = (\modal[n]{\GLP})\), then \(\pi\) is of shape
  \[
    \AxiomC{\(\pi_0\)}
    \noLine
    \UnaryInfC{\(\set{\necd_i \Sigma'_i}_{i \leq n}, \nec_n \phi \Rightarrow \phi, \set{\nec_i \Theta'_i}_{i < n}\)}
    \RightLabel{\(\modal[n]{\GLP}\)}
    \UnaryInfC{\(\set{\nec_i \Sigma_i}_{i < l}, \Gamma' \Rightarrow \set{\nec_i \Theta_i}_{i < l}, \Delta'\)}
    \DisplayProof
  \]
  where \(\phi \in \Theta_n\), \(\Sigma'_i \subseteq \Sigma_i\) for \(i \leq n\), \(\Theta'_i \subseteq \Theta_i\) for \(i < n\) and \(\Gamma',\Delta'\) do not have \(\nec\)-formulas.
  Then by admissibility of weakening we have that \(\g{\GLP} + \icut \vdash \set{\necd_i \Sigma_i}_{i \leq n}, \nec_n \phi \Rightarrow \phi, \set{\nec_i \Theta_i}_{i < n}\), which is the desired move for verifier.

  \emph{Proof of claim 2}.
  If \((S_0,0) \rightsquigarrow (S_1,1)\) then \(S_1\) is a saturation of \(S^s_0\), then if \(S_0\) is provable in \(\g{\GLP} + \icut\) we obtain that \(S_1\) is also provable in \(\g{\GLP} + \icut\) as we can apply contraction and weakening to obtain a proof of \(S_1\) in \(\g{\GLP} + \cut\) and from it obtain an irreducible proof by Theorem~\ref{irreducibility}.

  Finally, for the if direction it suffices to use an induction on the conversely-wellfounded order \(\rightsquigarrow\) using that in \(\g{\GLP} + \icut\) the rule \((\sat)\) is admissible (as weakening and contraction are).

  \emph{Proof of 2}. It follows directly from point 1 using that \(\ps{\GLP} @ S\) is positionally determined.
\end{proof}

As a straightforward corollary of the connection between proofs and winning strategies of the proof search game, we can obtain the decidability of \(\GLP\).

\begin{theorem}
  \(\GLP\) is decidable.
\end{theorem}
\begin{proof}
  Let \(\phi\) be a formula, execute the algorithm which determines if Verifier or Refuter has a winning strategy for \(\ps{\GLP} @ (\Rightarrow \phi)\).
  If it returns Verifier then we return YES thanks to Lemma~\ref{proofs-and-winning-strategies}, and if it returns Refuter then we return NO thanks to the same lemma.
\end{proof}

\subsection{Complexity of theoremhood}

Once we have a finite proof search game it is not hard to study the complexity of the theoremhood problem in \(\GLP\).
It is widely known (see~\cite{Ono1998, BussIemhoff2003, Das2020} or the original article relating \(\texttt{PSPACE}\) to alternation~\cite{ChandraKozenStockmeyer1981}) that, under reasonable conditions on the shape of the calculus, to show that this problem is in \(\texttt{PSPACE}\) it suffices to show that the length of any play of the proof search game is polynomially bounded by the number of elements of \(\sub(\Gamma,\Delta)\).
Since our sequent calculus only uses Gentzen sequents these reasonable conditions are clearly fulfilled.
However, the modal rule behaves badly in this respect, so we will need to show that verifier can always play a specific type of strategy that shortens the length of games.

\begin{lemma}
  The length of a play of \(\ps{\GLP} @ S\) can be exponential in \(|\sub(S)|\).
\end{lemma}
\begin{proof}
  Define the formulas \(\phi_n := \nec_0(p_0 \rightarrow \nec_1(p_1 \to \cdots \nec_{n-1}(p_{n-1} \to \nec_n p_n) \cdots))\).
  It is easy to show that \(|\sub(\phi_n)| = 3n + 2\) and that there is a branch in the proof search with \(2^{n+2}\) positions.
  Let us show the branch of the proof search for \(n = 2\), for this purpose let us define \(\psi_0 := p_0 \to \nec_1(p_1 \to \nec_2 p_2)\), \(\psi_1 := p_1 \to \nec_2 p_2\) and \(\psi_2 := p_2\).
  The trick will be to add \(\nec\)-formulas to the right when possible without making the sequent extended axiomatic and always apply modal rules for the maximum index available, as we can see below.

  \[
    \AxiomC{}
    \RightLabel{Verifier gets stuck}
    \UnaryInfC{\(\necd_0 \psi_0, \necd_1 \psi_1, \nec_2 \psi_2 \Rightarrow \psi_2\)}
    \RightLabel{Refuter}
    \UnaryInfC{\(\necd_0 \psi_0, \necd_1 \psi_1, \nec_2 \psi_2 \Rightarrow \psi_2\)}
    \RightLabel{Verifier}
    \UnaryInfC{\(\necd_0 \psi_0, \nec_1 \psi_1, p_1 \Rightarrow \psi_1, \nec_2 \psi_2\)}
    \RightLabel{Refuter}
    \UnaryInfC{\(\necd_0 \psi_0, \nec_1 \psi_1 \Rightarrow \psi_1\)}
    \RightLabel{Verifier}
    \UnaryInfC{\(\necd_0 \psi_0, \nec_2 \psi_2 \Rightarrow  \nec_1\psi_1, \psi_2, p_0\)}
    \RightLabel{Refuter}
    \UnaryInfC{\(\necd_0 \psi_0, \nec_2 \psi_2 \Rightarrow  \nec_1\psi_1, \psi_2\)}
    \RightLabel{Verifier}
    \UnaryInfC{\(\nec_0 \psi_0, p_0 \Rightarrow  \nec_1\psi_1, \nec_2 \psi_2, \psi_0\)}
    \RightLabel{Refuter}
    \UnaryInfC{\(\nec_0 \psi_0 \Rightarrow  \psi_0\)}
    \RightLabel{Verifier}
    \UnaryInfC{\(\necd_1 \psi_1, \nec_2 \psi_2 \Rightarrow \nec_0 \psi_0, \psi_2\)}
    \RightLabel{Refuter}
    \UnaryInfC{\(\necd_1 \psi_1, \nec_2 \psi_2 \Rightarrow \nec_0 \psi_0, \psi_2\)}
    \RightLabel{Verifier}
    \UnaryInfC{\(p_1, \nec_1 \psi_1 \Rightarrow \nec_0 \psi_0, \psi_1, \nec_2 \psi_2\)}
    \RightLabel{Refuter}
    \UnaryInfC{\(\nec_1 \psi_1 \Rightarrow \nec_0 \psi_0, \psi_1\)}
    \RightLabel{Verifier}
    \UnaryInfC{\(\nec_2 \psi_2 \Rightarrow \nec_0 \psi_0, \nec_1 \psi_1, \psi_2\)}
    \RightLabel{Refuter}
    \UnaryInfC{\(\nec_2 \psi_2 \Rightarrow \nec_0 \psi_0, \nec_1 \psi_1, \psi_2\)}
    \RightLabel{Verifier}
    \UnaryInfC{\( \Rightarrow \nec_0 \psi_0, \nec_1 \psi_1, \nec_2 \psi_2\)}
    \RightLabel{Refuter}
    \UnaryInfC{\( \Rightarrow \nec_0 \psi_0\)}
    \DisplayProof
  \]
  Such a branch will have \(2^{n+2}\) positions since all the possible sets of the modalities \(\nec_0,\ldots,\nec_n\) will appear on the left side, and for each of them there is a position of Refuter and on of Verifier which gives \(2^{n+1} \cdot 2 = 2^{n+2}\)-many positions.
\end{proof}

Notice that to get the exponential branches it is essential that when we apply a modal rule \((\modal[n]{\GLP})\) all the modalities \(\nec_m\) for \(m > n\) are deleted from the left side.
So the key to obtaining such long proof search branches is to apply the modal rules in a bad order, using always the largest available.
To avoid this behaviour we will force verifier to have monotone strategies, i.e., if at some position the winning strategy of Verifier is to play a modal rule \((\modal[n]{\GLP})\) then Verifier is only allowed from that point to use modal rules \((\modal[m]{\GLP})\) with \(m \geq n\).
This will block applying the modal rule of a bigger modality and then applying the modal rule for a smaller one.
For this we define a game that forces Verifier to play in this way.

\begin{definition}
  We define the \emph{monotone proof search for \(\GLP\)}, denoted as \(\ps{\GLP}^{\mathrm{M}}\), as the rule set such that
  \begin{enumerate}
    \item the positions of Player 0 form the set \(\mathrm{Seq} \times \omega \times \set{0}\), as usual Player 0 is called \emph{Refuter};
    \item the positions of Player 1 form the set \(\set{S \in \mathrm{Seq} \mid S \text{ saturated and not extended axiomatic }} \times \omega \times \set{1}\), as usual Player 1 is called \emph{Verifier};
    \item We define the moves on the arena as follows:
    \begin{enumerate}
      \item \((S, n, 0) \rightsquigarrow (S', n, 1)\) if \(S'\) is a saturation of \(S^s\) that is not extended axiomatic, and
      \item \((S, n, 1) \rightsquigarrow (S', m, 0)\) if \((S',S)\) is a maximal instance of \((\modal[m]{\GLP})\) for some \(m \geq n\). \qedhere
    \end{enumerate}
  \end{enumerate}
  We will write \(\ps{\GLP}^M @ (S,k)\) to mean \(\ps{\GLP}^M @ (S,k,0)\).
\end{definition}

So in a position we keep track of the possible modal rules that Verifier can still apply, to guarantee that Verifier never decreases the index of the modal rule.
To show that Verifier always has monotone winning strategies it suffices to establish the following lemma.

\begin{lemma}
  For any sequent \(S\) we have that Verifier has a positional winning strategy for \(\ps{\GLP}^{\mathrm{M}} @ (S,0) \) if and only if Verifier has a positional winning strategy for \(\ps{\GLP} @ S\).
\end{lemma}
\begin{proof}
  The only if direction is trivial, as any positional winning strategy for \(\ps{\GLP}^{\mathrm{M}} @ (S,0)\) is transformed into a positional winning strategy for \(\ps{\GLP} @ S\) just by ignoring the second component on the triples.
  The proof of the if direction is more involved, we will prove that if Verifier has a positional winning strategy for \(\ps{\GLP} @ (S,b)\) then Verifier has a positional winning strategy for \(\ps{\GLP}^M @ (S,0,b)\) by induction on the conversely wellfounded order \(\leadsto^+\) of the short game.

  Assume \(b = 0\) and let \(\sat(S^s) = \set{S_0,\ldots,S_{K-1}}\) that are not extended axiomatic, then Verifier has a positional winning strategy for \(\ps{\GLP} @ (S_k,1)\) for \(k < K\).
  Since \((S,0) \leadsto (S_k, 1)\) for \(k < K\), by the induction hypothesis we obtain positional winning strategies of Verifier for each of the games \(\ps{\GLP}^M @ (S_k,0,1)\) for \(k < K\).
  Then it is possible to define a positional winning strategy of Verifier for \(\ps{\GLP}^M @ (S, 0, 0)\), as desired.

  Assume \(b = 1\), let \(s'_1\) be the positional winning strategy of Verifier for \(\ps{\GLP} @ (S,1)\) and \((S',S)\) be a maximal instance of \((\modal[n]{\GLP})\).
  Define \((S',0) = s'_1(S,1)\), let \(\set{S'_0, \ldots, S'_{K-1}}\) be the saturations of \((S')^s\) that are not extended axiomatic, as those sequents will not produce moves for Refuter, so \((S',0) \leadsto (S'_k,1)\) for \(k < K\) in \(\ps{\GLP}\).
  Then by the induction hypothesis in \(\ps{\GLP}^M @ (S'_k, 0,1)\) Verifier has a positional winning strategy for \(k < K\).
  This implies that each of the following numbers is well-defined
  \[
    n_k = \max \set{m \mid \text{Verifier has a pos.\ winning strategy for }\ps{\GLP}^M @ (S'_k, m, 1)} \quad \text{for }k < K.
  \]
  There are two cases.
  \begin{enumerate}
    \item Assume \(n_k \geq n\) for \(k < K\), then we can define a strategy for Verifier such that at \((S,0,1)\) plays \((S',n,0)\) and then continues using the positional winning strategies of Verifier for \(\ps{\GLP}^M @ (S'_k, n_k, 1)\) for \(k < K\).
    \item Assume \(n_k < n\) for some \(k < K\).
    Define \((S''_k, n_k, 0)\) as the move given by the positional winning strategy of Verifier for \(\ps{\GLP}^M @ (S'_k, n_k, 1)\), notice that this uses the modal rule \((\modal[n_k]{\GLP})\) by maximality of \(n_k\).
    Let \(S = (\set{\nec_i \Sigma_i}_{i \leq n}, \Gamma \Rightarrow \nec_n \phi, \set{\nec_i \Theta_i}_{i < n}, \Delta)\) and \(S' = (\set{\necd_i \Sigma_i}_{i \leq n}, \nec_n \phi \Rightarrow \phi, \set{\nec_i \Theta_i}_{i < n})\), where \((S',S)\) is a maximal instance of \((\modal[n]{\GLP})\).
    Similarly, let  \(S'_k = (\set{\nec_i \Sigma^k_i}_{i \leq n_k}, \Gamma^k \Rightarrow \nec_{n_k} \psi, \set{\nec_i \Theta^k_i}_{i < n_k}, \Delta^k)\) and \(S''_k = (\set{\necd_i \Sigma^k_i}_{i \leq n_k}, \nec_{n_k } \psi \Rightarrow \psi, \set{\nec_i \Theta^k_i}_{i < n_k})\), where \((S''_k,S'_k)\) is a maximal instance of \((\modal[n_k]{\GLP})\).
    It suffices to show that \((S''_k, S)\) is a maximal instance of \((\modal[n_k]{\GLP})\), as then we could define a positional winning strategy for \(\ps{\GLP}^M @ (S,0,1)\) just by first playing \((S''_k, n_k, 0)\) and then continue using the positional winning strategy of Verifier for \(\ps{\GLP}^M @ (S'_k,n_k, 1)\).
    Thus, all we need to show is that \(\nec_i \Sigma_i = \nec_i \Sigma^k_i\) for \(i \leq n_k\), \(\nec_i \Theta_i = \nec_i \Theta^k_i\) for \(i < n_k\) and \(\nec_{n_k}\psi \in \nec_{n_k}\Theta_{n_k}\).

    As \(S\) and \(S'_k\) occur at positions of Verifier we know that both are set-sequents, so to show the equality of the multisets it will suffice to show both directions of the set containment.
    That \(\nec_i \Sigma_i \subseteq \nec_i \Sigma^k_i\) for \(i \leq n_k\) and \(\nec_i \Theta_i\subseteq \nec_i \Theta^k_i\) for \(i < n_k\) is easy to obtain since \((S',S)\) is a maximal instance of \((\modal[n]{\GLP})\) and \(S'_k\) is a saturation of \((S')^s\) so \(S' \subseteq S'_k\).
    Assume \(\nec_i \chi \in \nec_i \Sigma^k_i\) for \(i \leq n_k\), as \(S\) is saturated and \(S'_k \subseteq \sub(S)\) we will have that \(\nec_i \chi \in \nec_i \Sigma_i \cup \nec_i \Theta_i\).
    If \(\nec_i \chi \in \nec_i \Sigma_i\) we are done, so assume \(\nec_i \chi \in \nec_i \Theta_i\), then (as we proved earlier) \(\nec_i \chi \in \nec_i \Theta^k_i\).
    Then \(\nec_i \chi \in \nec_i \Sigma^k_i \cap \nec_i \Theta^k_i\) so \(S'_k\) will be extended axiomatic, a contradiction.
    To show that \(\nec_i \Theta^k_i \subseteq \nec_i \Theta_i\) for \(i < n_k\) and that \(\nec_{n_k}\psi \in \nec_{n_k}\Theta_{n_k}\) the reasoning is analogous.
    \qedhere
  \end{enumerate}
\end{proof}

The game \(\ps{\GLP}^{\mathrm{M}} @ S\) is better behaved than \(\ps{\GLP} @ S\) in terms of complexity, and we can show that the length of any play is polynomially bounded in |\(\sub(S)\)|.

\begin{lemma}
  Let \(S\) be a sequent, then the length of any play of \(\ps{\GLP}^{\mathrm{M}} @ S\) is polynomially bounded in |\(\sub(S)\)|.
\end{lemma}
\begin{proof}
  To simplify the proof we will slightly change the moves of refuter.
  Consider the rules
  \[
    \AxiomC{\(\psi, \phi \to \psi, \Gamma \Rightarrow \Delta\)}
    \AxiomC{\(\phi \to \psi, \Gamma \Rightarrow \phi,\Delta\)}
    \RightLabel{\(\toL_{\mathrm{sat}}\)}
    \BinaryInfC{\(\phi \to \psi, \Gamma \Rightarrow \Delta\)}
    \DisplayProof
    \qquad
    \AxiomC{\(\phi, \Gamma \Rightarrow \psi, \phi \to \psi,\Delta\)}
    \RightLabel{\(\toR_{\mathrm{sat}}\)}
    \UnaryInfC{\(\Gamma \Rightarrow \phi \to \psi, \Delta\)}
    \DisplayProof
  \]
  where
  \begin{itemize}
    \item in \(\toL_{\mathrm{sat}}\) we have that \(\psi \not \in \Gamma\), \(\phi \not\in \Delta\),
    \item in \(\toR_{\mathrm{sat}}\) we have that \(\phi \not \in \Gamma\) or \(\psi \not\in \Delta\),
    \item none of the premises are extended axiomatic.
  \end{itemize}
  Then, in a position of refuter, and in a sequent which is not extended axiomatic, refuter can move from \((S,m)\) to \((S',m)\) if \(S\) is the conclusion and \(S'\) is a premise of \((\toL_{\mathrm{sat}})\), \((\toR_{\mathrm{sat}})\) or of an irreducible cut whose cut formula is not in \(S\) (i.e., if \(S = \Gamma \Rightarrow \Delta\) then the cut formula will be a \(\nec\)-formula \(\nec_n \chi\) such that \(\nec_n \chi \in \sub(\Gamma,\Delta) \setminus (\Gamma \cup \Delta)\)).\footnote{The attentive reader will note that the only change is that instead of playing a saturation directly, Refuter constructs it step by step. This is helpful as it makes the moves of refuter more constructive and makes clearer what is the real length of the branch, since an algorithm will need to build the saturation.}

  Let \(k = |\sub(\Gamma,\Delta)|\), we know that all the sequents occurring in the proof search will have formulas only in \(\sub(\Gamma,\Delta)\).
  The first thing to note is that refuter cannot have more than \(k\) moves in a row, as every time refuter makes a move, Refuter adds a new formula in \(\sub(\Gamma,\Delta)\) that was not present in the sequent (as if it was present in the other side of the sequent then the sequent will be extended axiomatic) and no move of refuter eliminates formulas.
  Additionally, an implication cannot be in the left side and in the right side of a sequent, since then the sequent will be extended axiomatic so refuter will have no moves and the proof search will finish, which means that every implication can be the principal formula only once during the same row of turns of refuter, which gives the length of at most \(k\).
  Now let us analyse the turns of verifier, note that we have the following property:
  \[
    (\Gamma \Rightarrow \Delta,m) \leadsto (\Gamma' \Rightarrow \Delta', m') \text{ implies }\set{\nec_i \phi \in \Gamma \mid i \leq m' } \subseteq \set{\nec_i \phi \in \Gamma' \mid i \leq m'}
  \]
  So if we are in a position \((\Gamma \Rightarrow \Delta,m)\) we know that all \(\nec_i\)-formulas for \(i \leq m\) will still appear in the future positions of the game.
  Also, Verifier adds one new formula to this set of \(\nec\)-formulas in the left side that will appear in all the future sequents, as if the formula appeared already in the left side then the initial sequent will be extended axiomatic and it would not be a position of verifier.
  Since the size of that set is at most \(k\), as there are only \(k\) different formulas appearing in the sequents, we have that verifier can have at most \(k\) turns in the play.

  Then any play will look like this: a row of moves of refuter, a move of verifier, a row of moves of refuter, a move of verifier, and so on.
  So there are at most \(k\) Verifier moves and \(k + 1\) blocks of at most \(k\) Refuter moves, so any play has length at most \((k + 1) k + k\), and then it is bounded by the polynomial \(k^2 + 2k\), as desired.
\end{proof}

Thus this proof search provides the first syntactic proof of the \(\texttt{PSPACE}\)-complexity of \(\GLP\), a previous semantic proof via the Kripke semantics of the sublogic \(\mathsf{J}\) was done in~\cite{Shapirovsky2008}.

\begin{theorem}
  The theoremhood problem of \(\GLP\) is in \(\texttt{PSPACE}\).
\end{theorem}

\section{Arithmetical Completeness}\label{sec:arithmetical-compl}

With the proof search as a tool, we are ready to show the arithmetical completeness of \(\GLP\).

\begin{definition}
  Let \(T\) be an arithmetical theory and \(\prv(x)\) be an arithmetical formula with a single free variable \(x\).
  For any arithmetical sentence \(\alpha\) let us write \(\necg \alpha\) to mean \(\prv(\ulcorner \alpha \urcorner)\).
  We say that \(\prv(x)\) is a \emph{provability predicate of level \(n\) over \(T\)} if, for any arithmetical sentences \(\alpha, \beta\) we have that
  \begin{enumerate}
    \item \(\prv(x)\) is a strict \(\Sigma_{n+1}\)-formula of shape \(\exists p.\ \prf(p,x)\) where \(\prf(p,x)\) is called the \emph{proof predicate of \(\prv\)}.
    \item \(\prf(p,x)\) is \emph{single conclusion}\footnote{The restriction of single conclusion is not essential: given a provability predicate, it easy to define a new provability predicate equivalent to \(\prv\) in \(T\) whose proof predicate is single conclusion.}, i.e., \(T \vdash \forall p,x,y.\ \prf(p,x) \wedge \prf(p,y) \to x \approx y\).
    \item \((\NEC[\necg])\) \(T \vdash \alpha\) implies \(T \vdash \necg \alpha\).
    \item \((\Kax[\necg])\) \(T \vdash \necg(\alpha \to \beta) \to \necg \alpha \to \necg \beta\).
    \item \(\alpha \in \Sigma_{n+1}\) implies \(T \vdash \alpha \to \necg \alpha\).
  \end{enumerate}
  A sequence of formulas \((\prv[i])_{i < \omega}\) is called a \emph{strong sequence of provability predicates over \(T\)} if there is a sequence of natural numbers \(r_0 < r_1 < \cdots \) such that, for any \(n \geq 0\),
  \begin{enumerate}
    \item \(\prv[n](x)\) is a provability predicate of level \(r_n\) over \(T\),
    \item \(T \vdash \necg_n \alpha \to \necg_{n+1} \alpha\), for any arithmetical sentence \(\alpha\),
  \end{enumerate}
  where we wrote (and will continue writing) \(\necg_i \alpha\) to mean \(\prv[i](\ulcorner \alpha\urcorner)\) for each \(i < \omega\).
\end{definition}
  For such a sequence, we define \(\prv[n](\dot{\neg} x) := \exists p, y.\ \mathrm{Neg}(x,y) \wedge \prf[n](p,y)\) and \(\posg_n \alpha := \neg \necg_n \neg \alpha\).

Given a strong sequence of provability predicates \((\prv[n])_{n < \omega}\), an \emph{\((\prv[n])_{n < \omega}\)-arithmetical interpretation} is a function \((\cdot)^*\) from modal formulas to arithmetical sentences such that
\[
  \bot^* = \bot, \qquad
  (\phi \to \psi)^* = \phi^* \to \psi^*, \qquad
  (\nec_i \phi)^* = \necg_i \phi^*.
\]
Thus, once the strong sequence of provability predicates is fixed an arithmetical interpretation can be defined by giving its values on propositional variables.
This section is devoted to proving the following theorem.

\begin{theorem}
  Let \(T\) be an arithmetical theory and \((\prv[n])_{n < \omega}\) be a strong sequence of provability predicates over \(T\).
  Additionally, assume that
  \begin{enumerate}
    \item \(T\) is sound, i.e., if \(T \vdash \phi\) then \(\mathbb{N} \vDash \phi\).
    \item For each \(n < \omega\) and arithmetical sentence \(\alpha\), \(\mathbb{N} \vDash \necg_n \alpha\) implies \(\mathbb{N} \vDash \alpha\).
  \end{enumerate}
  Then, for any modal formula \(\phi\) such that \(\GLP \not\vdash \phi\) we have that there is an \((\prv[n])_{n < \omega}\)-arithmetical interpretation \((\cdot)^*\)  such that \(T \not\vdash \phi^*\).
\end{theorem}
So let \(\phi\) be such that \(\GLP \not \vdash \phi\) and let \(l = \hg_{\nec}(\phi)\), we can assume that \(l \geq 1\) as otherwise \(\phi\) is a non-modal propositional formula and then a simple interpretation using sentences \(\overline{0} \approx \overline{0}\) and \(\overline{0} \napprox \overline{0}\) would suffice.
Then we know that \(\g{\GLP} + \cut \not \vdash { \Rightarrow \phi}\) and so refuter has a winning strategy for \(\ps{\GLP} @ (\Rightarrow \phi)\), we denote this strategy by \(s_{\pII}\).
Note that, since if \(S'\) is a saturation of \(S^s\) we have that \(\sub(S') \subseteq \sub(S)\), we know that every sequent in a subgame of \((\Rightarrow \phi, 0)\) will be a sequent with formulas in \(\sub(\phi)\) and as such we will work just with \(\mathcal{L}_{< l}\)-sequents.
We start by doing some preliminary work.

Let \(\set{r_1,\ldots,r_k}\) be the set of \(s_{\pII}\)-consistent runs ending in a position of Verifier in \(\ps{\GLP} @ (\Rightarrow \phi)\), i.e., these are the runs \(((S_0,b_0),\ldots,(S_p,b_p))\) of \(\ps{\GLP}\) such that
\begin{enumerate}
  \item \(S_0 = (\Rightarrow \phi)\) and \(b_0 = 0\),
  \item \(b_p = 1\), i.e., the run ends in a position of Verifier
  \item for any \(i < p\) such that \(b_i = 0\) we have that \((S_{i + 1},b_{i+1}) = s_{\pII}(S_i,b_i)\).
\end{enumerate}
Additionally, we assume that we selected the indexes of the runs such that if \(r_j\) strictly extends \(r_i\) then \(i < j\), this condition implies that \(r_1 = ((\Rightarrow \phi, 0), s_{\pII}(\Rightarrow \phi, 0))\), so \(r_1\) ends in a sequent extending \(\Rightarrow \phi\).
We notice that the set \(\set{r_1,\ldots, r_k}\) is finite since the game is short.

\begin{figure}[t]
\centering
\begin{tikzpicture}[
  scale=0.78,                      
  >={Stealth[length=4.5pt]},
  every node/.style={font=\footnotesize},
  world/.style={circle, draw=black, fill=white, thick, inner sep=0pt, minimum size=13pt},
  refuter/.style={rectangle, draw=black, fill=gray!60, inner sep=0pt, minimum size=5pt},
]
  \draw[draw=black!60, fill=gray!15, thick] (0,0) -- (-5,6.7) -- (5,6.7) -- cycle;
  \node[world]               (0) at (0,-1.6)   {$0$};
  \node[world]               (1) at (0,0)      {$1$};
  \node[world]               (x) at (0,1.9)    {$x$};
  \node[world]               (y) at (-3.1,5.9) {$y$};
  \node[world]               (z) at (3.1,5.9)  {$z$};
  \node[refuter] (sy) at (-1.55,3.9) {};
  \node[refuter] (sz) at (1.55,3.9)  {};
  \draw[->, thick] (0) -- node[left] {$s_0$} node[right] {$\sqsubset_0$} (1);
  \draw[->, thick, black!60, decorate,
        decoration={snake, amplitude=1.2pt, segment length=8pt, post length=5pt}] (1) -- (x);
  \draw[thick]     (x)  -- node[pos=0.68, left=2.5pt]  {$\Box^{\mathsf{GLP}}_i$} (sy);
  \draw[->, thick] (sy) -- node[left=2pt]  {$s_0$}
                           node[pos=0.72, right=1pt] {$\sqsubset_0, \dots, \sqsubset_i$} (y);
  \draw[thick]     (x)  -- node[pos=0.68, right=2.5pt] {$\Box^{\mathsf{GLP}}_j$} (sz);
  \draw[->, thick] (sz) -- node[right=2pt] {$s_0$}
                           node[pos=0.72, left=1pt]  {$\sqsubset_0, \dots, \sqsubset_j$} (z);
\end{tikzpicture}
\caption{The tree embedded in arithmetic. Each step inside the triangle consists of a modal rule followed by Refuter's
strategy $s_0$. Node $0$ is an added root.}
\label{fig:refutation-tree}
  \vspace{-.5cm}
\separator
\end{figure}
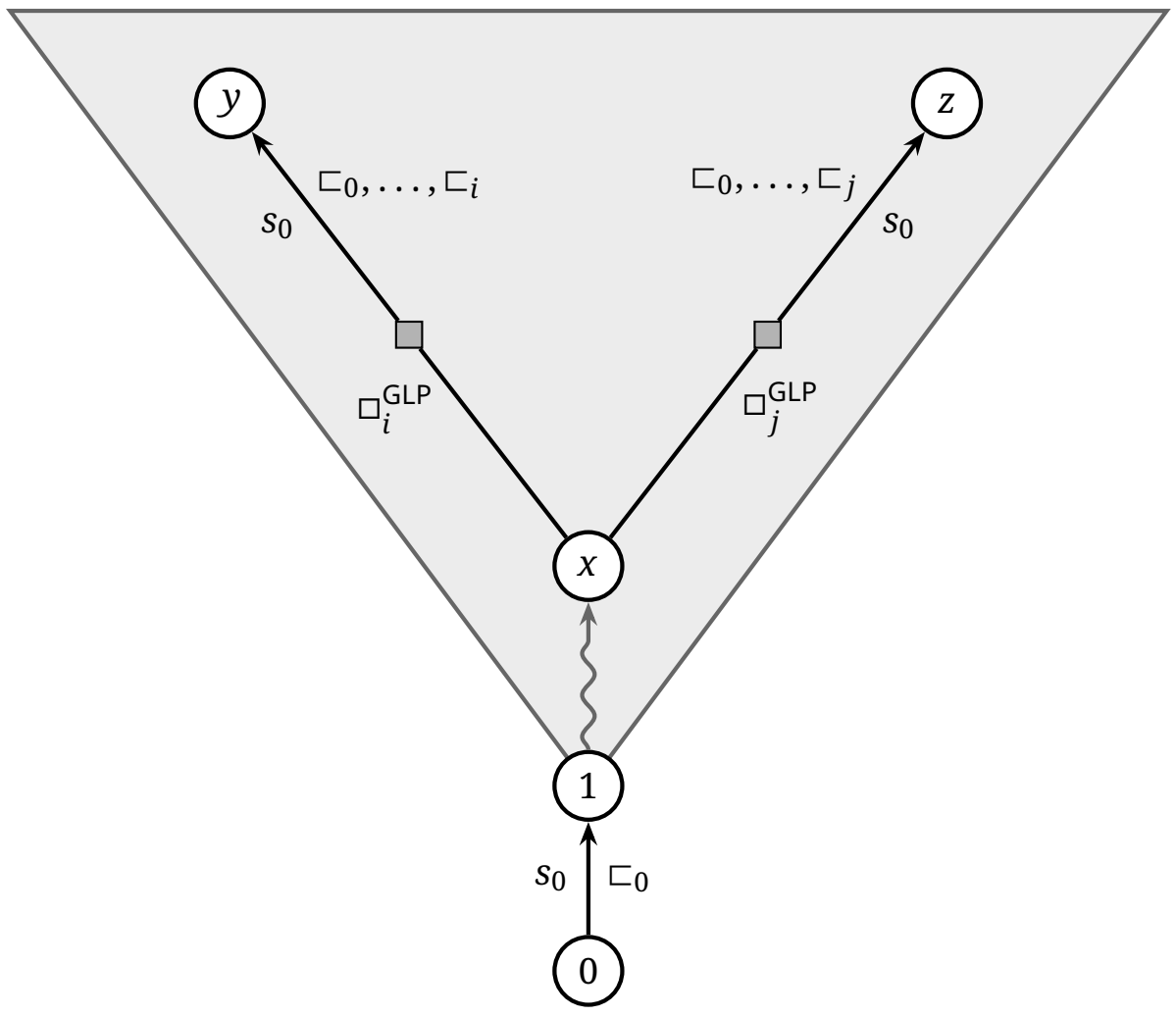

For each \(1 \leq i \leq k\) we define \(S_i = \Gamma_i \Rightarrow \Delta_i\) to be the last sequent of \(r_i\).
We also define the sequent \(S_0 = \Gamma_0 \Rightarrow \Delta_0 = (\Rightarrow \phi)\) and \(W = \set{0,\ldots,k}\).
For each \(n < l\) we define the relation \(\sqsubset_n\) on \(W\) such that \(x \sqsubset_n y\) if either
\begin{enumerate}
  \item \(x,y > 0\), \(r_x = ((\Rightarrow \phi,0),\ldots,(S_x,1))\), \(r_y = ((\Rightarrow \phi,0),\ldots,(S_x,1), (S',0), (S_y,1))\) and \((S',S_x)\) is a maximal instance of \((\modal[m]{\GLP})\) for \(n \leq m\), or
  \item \(n = 0\), \(x = 0\) and \(y = 1\).
\end{enumerate}
In words, for \(x, y > 0\) we have that \(x \sqsubset_n y\) if the run \(r_y\) is obtained by continuing the game where it was left at \(r_x\) by verifier playing an instance of the rule \((\modal[m]{\GLP})\) for some \(m \geq n\) and then Refuter plays according to the strategy \(s_{\pII}\).
A pictorical description of the tree can be found in Figure~\ref{fig:refutation-tree}.
For technical purposes we will also define \(\sqsubset_l\) as \(\varnothing\), the empty relation.

By definition, we have that if \(n \leq m < l\) then \(x \sqsubset_m y\) implies \(x \sqsubset_n y\).
We will also write \(\sqsubset\) to mean \(\sqsubset_0\).
Note that \(\sqsubset\) is the immediate successor relation of a finite rooted tree on \(W\), thanks to \(\ps{\GLP}@(\Rightarrow \phi)\) being a short game.

As usual, \(\sqsubset_n^+\) is the transitive closure of \(\sqsubset_n\), \(\sqsubseteq_n^+\) is the reflexive transitive closure and we define, for \(n < l\), the relation
\[
  x \simsqsubset_n y \text{ if and only if there is a }z \text{ such that }z \sqsubseteq^+_{n+1} x \text{ and } z \sqsubset_n^+ y.
\]
Note that \(x \simsqsubset_{l-1} y\) is just \(\sqsubset^+_{l-1}\).

In the following lemma we establish the behaviour of formulas through the refutation.

\begin{lemma}\label{movement-of-boxes}
  Let \(x,y \in W \setminus \set{0}\) and \(n \leq l\), then we have the following.
  \begin{enumerate}
    \item \(\Gamma_x \Rightarrow \Delta_x\) is saturated.
      Also \(\bot \not \in \Gamma_x\) and \(\Gamma_x \inter \Delta_x = \varnothing\).
    \item If \(x \sqsubset_n y\) and \(\nec_i \phi \in \Gamma_x\) with \(i \leq n\) then \(\nec_i \phi, \phi \in \Gamma_y\).
    \item If \(\nec_i \phi \in \Delta_x\) then there is a \(y\) such that \(x \sqsubset_i y\) and \(\phi \in \Delta_y\).
    \item If \(x \sqsubset_n y\), \(i < n\) then \(\nec_i \phi \in \Delta_x\) implies \(\nec_i \phi \in \Delta_y\).
    \item If \(x \sqsubset_n y\), \(i < n\) then \(\nec_i \phi \in \Gamma_y\) implies \(\nec_i \phi \in \Gamma_x\) and \(\nec_i \phi \in \Delta_y\) implies \(\nec_i \phi \in \Delta_x\).
  \end{enumerate}
\end{lemma}
\begin{proof}
  Proof of 1.
  This follows from the definition of the proof search game, as the positions of verifier are saturated sequents that are not extended axiomatic.

  Proof of 2.
  We know that there is a \(S'\) such that \((S',S_x)\) is a maximal instance of \((\modal[m]{\GLP})\) for \(n \leq m\) and \(S_y\) is a saturation of \((S')^s\).
  Since \(i \leq n \leq m\) by the shape of maximal instances of \((\modal[m]{\GLP})\) we have that \(\phi,\nec_i \phi\) are in the left side of \(S'\).
  Then \(S' \subseteq S_y\), as \(S_y\) is a saturation of \((S')^s\), which gives the desired result.

  Proof of 3.
  Let \(S_x = \set{\nec_i \Sigma^x_i}_{i < l}, \Gamma'_x \Rightarrow \set{\nec_i \Theta^x_i}_{i < l}, \Delta'_x\) where \(\Gamma'_x, \Delta'_x\) do not contain \(\nec\)-formulas.
  By assumption we know that \(\nec_i \phi \in \nec_i \Theta^x_i\), so define \(S' = \set{\necd_j \Sigma^x_j}_{j \leq i}, \nec_i \phi \Rightarrow \phi, \set{\nec_j \Theta^x_j}_{j < i}\) and let \(S''\) be the saturation prescribed by \(s_{\pII}\), i.e., \(s_{\pII}(S',0)\).
  Note that the run \(r_x \smallfrown ((S',0),(S'',1))\) is a \(s_{\pII}\)-consistent run,\footnote{As usual for any sequences \(x,y\) the expression \(x \smallfrown y\) denotes the concatenation of \(x\) and \(y\), in that order.} so there must be a \(y \in W \setminus \set{0}\) such that \(S_y = S''\).
  Then, by definition, we have \(x \sqsubset_i y\) and since \(S' \subseteq S_y\) we also obtain that \(\phi \in \Delta_y\).

  Proof of 4.
  We know that there is a \(S'\) such that \((S',S_x)\) is a maximal instance of \((\modal[m]{\GLP})\) for \(n \leq m\) and \(S_y\) is a saturation of \((S')^s\).
  Since \(i < n \leq m\) by the shape of maximal instances of \((\modal[m]{\GLP})\) we have that \(\nec_i \phi\) is in the right side of \(S'\).
  Then \(S' \subseteq S_y\), as \(S_y\) is a saturation of \((S')^s\), which gives the desired result.

  Proof of 5.
  We know that there is a \(S'\) such that \((S',S_x)\) is a maximal instance of \((\modal[m]{\GLP})\) for \(n \leq m\) and \(S_y\) is a saturation of \((S')^s\).
  This implies that \(\Gamma_y,\Delta_y \subseteq \sub(\Gamma_x,\Delta_x)\), so in either case we have that \(\nec_i \phi \in \sub(\Gamma_x, \Delta_x)\).
  As \(S_x\) is saturated this implies that \(\nec_i \phi \in \Gamma_x\) or \(\nec_i \phi \in \Delta_x\).
  Using points 1,2 and 4 we obtain the desired result.
\end{proof}

With these results at hand we are in position to proceed with the proof.

\subsection{The heart of the proof}
In this subsection we will define an arithmetical interpretation \((\cdot)^*\) such that \(T \not\vdash \phi^*\).
For this we will assume the existence of arithmetical sentences \((\lambda^n_x)_{x \in W, n < l}\) and \((\lambda_x)_{x \in W}\) such that
\begin{enumerate}
  \item[(S1)] \(T \vdash \bigvee_{x \in W} \lambda^n_x\) for \(n < l\).
  \item[(S2)] \(T \vdash \neg(\lambda^n_x \wedge \lambda^n_y)\) for \(x \neq y\), \(n < l\).
  \item[(S3)] \(T \vdash \lambda^n_x \to \posg_n \lambda_y\) for \(x \sqsubset_n y\), \(n < l\).
  \item[(S4)] \(T \vdash \lambda^n_x \to \necg_n (\bigvee_{y \mid x \sqsubseteq^+_n y}\lambda_y)\) for \(n < l\).
  \item[(S5)] \(T \vdash \lambda^n_x \to \necg_n \neg \lambda_x\) for \(x \neq 0\), \(n < l\).
  \item[(S6)] \(T \vdash \lambda^n_x \to \bigvee_{y \mid x \sqsubseteq^+_{n+1} y} \lambda_y\) for \(x \in W\), \(n < l\).
\end{enumerate}
where \(T \vdash \lambda_x \leftrightarrow \lambda^{l-1}_x\).
These sentences are called \emph{Solovay sentences} and the next subsection will be dedicated to construct them.\footnote{Compared to \(\GL\) the fundamental new property needed for \(\GLP\) is (S6). This property explains the interactions between the \(\GLP\) levels.}
We can straightforwardly derive some properties of these sentences from the Solovay conditions.

\begin{proposition}\label{real-limit}
  We have that \(\mathbb{N} \vDash \lambda_0\).
\end{proposition}
\begin{proof}
  Assume \(\mathbb{N} \not\vDash \lambda_0\), then \(\mathbb{N} \vDash \neg \lambda_0\), and since \(T\) is sound by (S1) and (S2) we have that \(\mathbb{N} \vDash \bigvee_{x \in W \setminus\set{0}} \lambda_x\).
  This means that for some \(x \in W \setminus \set{0}\) we would have that \(\mathbb{N}\vDash \lambda_x\), and again using soundness of \(T\) and (S5) we would get that \(\mathbb{N} \vDash \necg_{l - 1}\neg \lambda_x\).
  We conclude, by soundness of \(\prv[l-1]\), that \(\mathbb{N} \vDash \neg \lambda_x \) so \(\mathbb{N} \not\vDash \lambda_x\), a contradiction.
\end{proof}

\begin{proposition}\label{limit-at-zero}
  For \(n < l\) we have that \(T \vdash \lambda^n_0 \to \lambda_0\).
\end{proposition}
\begin{proof}
  This is obtained from (S6) by taking \(x = 0\) and noticing that \(0 \sqsubseteq^+_{n + 1} y\) if and only if \(y = 0\).
\end{proof}

\begin{proposition}\label{from-limit}
  For \(x \in W\) and \(n < l\) we have that \(T \vdash \lambda_x \to \bigvee_{y \mid y \sqsubseteq^+_{n+1} x} \lambda^n_y. \)
\end{proposition}
\begin{proof}
  By (S1) we know that \(T \vdash \bigvee_{x \in W} \lambda^n_x\), so it suffices to show that \(T \vdash \lambda_x \to \neg \lambda^n_y\) for \(y \not\sqsubseteq^+_{n+1} x\), or equivalently that \(T \vdash \lambda^n_y \wedge \lambda_x \to \bot\).
  (S6) gives that \(T \vdash \lambda^n_y \to \bigvee_{z \mid y \sqsubseteq^+_{n+1} z} \lambda_z\) but using (S2) to obtain \(T \vdash \neg(\lambda_x \wedge \lambda_z)\) for \(y \sqsubseteq^+_{n+1} z\) (as \(y \not \sqsubseteq^+_{n+1} x\) implies that \(x \neq z\)) we conclude the desired \(T \vdash \lambda^n_y \wedge \lambda_x \to \bot\).
\end{proof}

\begin{lemma}
  \label{solovay-prop-disjunction}
  \(T \vdash \lambda_x \to \necg_n(\bigvee_{y \mid x \simsqsubset_n y} \lambda_y)\) for \(x \neq 0\), \(n < l\).
\end{lemma}
\begin{proof}
  We have the following reasoning.
  \begin{align*}
    &T \vdash \lambda_x \to \bigvee_{y \mid y \sqsubseteq^+_{n+1} x} \lambda^n_y
    &&\text{Proposition~\ref{from-limit}}, \\
    &T \vdash \lambda_x \to \bigvee_{y \in W \setminus \set{0} \mid y \sqsubseteq^+_{n+1} x} \lambda^n_y
    &&\text{as \(T \vdash \lambda_x \to \neg \lambda^n_0\) since \(T \vdash \lambda_x \to \neg \lambda_0\) by (S2)}\\
    &
    &&\text{and \(T \vdash \neg \lambda_0 \to \neg \lambda^n_0\) by Proposition~\ref{limit-at-zero}}; \\
    &T \vdash \lambda_x \to \bigvee_{y \in W \setminus \set{0} \mid y \sqsubseteq_{n+1}^+ x} \necg_n \left(\bigvee_{z \mid y \sqsubset_n^+ z}\lambda_z\right)
    &&\text{by (S4) and (S5)};\\
    &T \vdash \lambda_x \to \necg_n \left(\bigvee_{y \in W \setminus \set{0} \mid y \sqsubseteq_{n+1}^+ x} \bigvee_{z\mid y \sqsubset_n^+ z}\lambda_z\right)
    &&\text{since \(T \vdash \necg_n \alpha \vee \necg_n \beta \to \necg_n(\alpha \vee \beta)\) for any \(\alpha,\beta\)};\\
    &T \vdash \lambda_x \to \necg_n \left(\bigvee_{z \mid x \simsqsubset_n z} \lambda_z\right)
    &&\text{by definition of \(\simsqsubset_n\)}.
  \end{align*}
  As desired.
\end{proof}

The desired arithmetical interpretation is
\[
  p^* = \bigvee_{x \mid p \in \Gamma_x} \lambda_x.
\]
Using this interpretation we can establish the Truth Lemma.

\begin{lemma}[Truth Lemma]
  For any \(x \neq 0\) we have that
  \begin{enumerate}
    \item \(\phi \in \Gamma_x\) implies \(T \vdash \lambda_x \to \phi^*\),
    \item \(\phi \in \Delta_x\) implies \(T \vdash \lambda_x \to \neg \phi^*\).
  \end{enumerate}
\end{lemma}
\begin{proof}
  By induction on the complexity of \(\phi\).
  The only interesting case is if \(\phi = \nec_n \psi\).
  Notice that then \(n < l\), as we know that the \(S_x\) for \(x \in W\) are \(\mathcal{L}_{< l}\)-sequents.

  Assume \(\nec_n \psi \in \Gamma_x\), we have the following reasoning.
  \begin{align*}
    &T \vdash \lambda_y \to \psi^* \text{ for \(x \simsqsubset_n y\)},
    &&\text{by I.H.\ and Lemma~\ref{movement-of-boxes} since}\\
    &
    &&\text{\(0 \neq x \simsqsubset_n y\) implies \(z \sqsubseteq^+_{n+1} x\) and \(z \sqsubset^+_n y\) for some \(z \in W \setminus\set{0}\)}; \\
    &T \vdash \bigvee_{y \mid x \simsqsubset_n y}\lambda_y \to \psi^*,
    &&\text{by logical reasoning}; \\
    &T \vdash \necg_n \left(\bigvee_{y \mid x \simsqsubset_n y}\lambda_y\right) \to \necg_n \psi^*,
    &&\text{by \((\NEC[\necg])\) and \((\Kax[\necg])\)}; \\
    &T \vdash \lambda_x \to (\nec_n \psi)^*,
    &&\text{by Lemma~\ref{solovay-prop-disjunction}}.
  \end{align*}

  Assume \(\nec_n \psi \in \Delta_x\).
  By Lemma~\ref{movement-of-boxes}, for any \(y\) such that \(y \sqsubseteq^+_{n+1} x\) we have that \(\nec_n \psi \in \Delta_y\) and for every such \(y \sqsubseteq^+_{n+1} x\) there is a \(y'\) such that \(y \sqsubset_{n} y'\) with \(\psi \in \Delta_{y'}\).
  We have the following reasoning.
  \begin{align*}
    &T \vdash \lambda_{y'} \to \neg \psi^* \text{ for \(y \sqsubseteq^+_{n+1} x\)},
    &&\text{by I.H.}; \\
    &T \vdash \psi^* \to \neg \lambda_{y'} \text{ for \(y \sqsubseteq^+_{n+1} x\)},
    &&\text{by propositional reasoning}; \\
    &T \vdash \necg_n \psi^* \to \necg_n \neg \lambda_{y'} \text{ for \(y \sqsubseteq^+_{n+1} x\)},
    &&\text{by (\(\NEC[\necg]\)) and (\(\Kax[\necg]\))}; \\
    &T \vdash  \posg_n \lambda_{y'} \to \neg \necg_n \psi^* \text{ for \(y \sqsubseteq^+_{n+1} x\)},
    &&\text{by propositional reasoning}; \\
    &T \vdash  \lambda^n_y \to \neg \necg_n \psi^* \text{ for \(y \sqsubseteq^+_{n+1} x\)},
    &&\text{since \(y \sqsubset_n y'\) using (S3)};\\
    &T \vdash  \bigvee_{y \mid y \sqsubseteq^+_{n+1} x}\lambda^n_y \to \neg \necg_n \psi^*,
    &&\text{by logical reasoning}; \\
    &T \vdash  \lambda_x \to \neg (\nec_n \psi)^*,
    &&\text{since \(T \vdash \lambda_x \to \bigvee_{y \mid y \sqsubseteq^+_{n+1} x} \lambda^n_y\) by Proposition~\ref{from-limit}}.
  \end{align*}
  As we wanted.
\end{proof}
We proceed to show that \(T \not \vdash \phi^*\).
Assume the opposite, i.e., that \(T \vdash \phi^*\).
By the truth lemma \(T \vdash \lambda_1 \to \neg \phi^*\) (as \(S_1\) is a saturation of \(\Rightarrow \phi\) it must be the case that \(\phi \in \Delta_1\)).
So from \(T \vdash \phi^*\) we obtain \(T \vdash \neg \lambda_1\).
Since \(\prv[0](x)\) is a provability predicate over \(T\) we have that \(T \vdash \necg_0 \neg \lambda_1\) and then \(T \vdash \neg \lambda^0_0\) by (S3).
Using Proposition~\ref{from-limit} together with \(y \sqsubseteq^+_1 0\) implies \(y = 0\), we have that \(T \vdash \neg \lambda_0\).
By soundness of \(T\) we get \(\mathbb{N} \not\vDash \lambda_0\), contradicting Proposition~\ref{real-limit}.

\subsection{Construction of Solovay Sentences}
In this subsection we construct the Solovay Sentences used in the previous subsection.
As usual, the implicit idea will be the use of a Solovay function, such a function will ``climb'' the tree of the refutation from the root to the leaves, without ever going back.
Then \(\lambda_x\) will claim that the limit of the function (it is easy to see that such a function always has a limit) will be the node \(x\).
The trick that will allow us to fulfill the Solovay properties will be that the function will only be allowed to go to world \(x\) if there is a proof that it would not stay in \(x\).
For the unimodal case this is enough, but since we are in the polymodal case we will need one such function for each \(n < l\).
The idea, from Beklemishev~\cite{Beklemishev2011}, is that the function corresponding to the level \(n+1\) will start at the limit of the function at level \(n\).
Additionally, the function at level \(n\) is only permitted to navigate through the relation \(\sqsubset_n\) and the proof showing that it does not stay in the node should be carried in the predicate \(\prv[n]\).
So we will have one sentence \(\lambda^n_x\) for each \(x \in W\) and \(n < l\), expressing that the limit of the \(n\)-function is \(x\).

Instead of defining the function explicitly, we will use uniform diagonalization in \(T\) to solve an equational system of arithmetical formulas.
Apart from the sentences \(\lambda^n_x\), we will also use sentences \(\rho^n_x\), which should be read as saying that \(x\) is in the image of the \(n\)-th function.
So we start by recursively defining the following arithmetical formulas over variables \(\vec{p} = (p_x)_{x \in W}\).
\begin{align*}
  &\chi^0_0(\vec{p}) := \top,\\
  &\chi^0_x(\vec{p}) := \chi^0_y(\vec{p}) \wedge \prv[0](\dot\neg p_x) \wedge \bigwedge_{z \mid y \sqsubset_0 z \neq x} \prv[0](\dot \neg p_x) < \prv[0](\dot \neg p_z) \text{ for \(x \in W \setminus \set{0}\), \(y \sqsubset_0 x\)};\\
  &\chi^{n+1}_x(\vec{p}) := \delta^n_x(\vec{p}) \vee \bigvee_{y \mid y \sqsubset_{n+1} x}\left(\chi^{n+1}_y(\vec{p}) \wedge \prv[n+1](\dot\neg p_x) \wedge \bigwedge_{z \mid y \sqsubset_{n+1} z \neq x} \prv[n+1](\dot \neg p_x) < \prv[n+1](\dot \neg p_z)\right) \text{ for \(x \in W\), \(n < l - 1\)};\\
  &\delta^n_x(\vec{p}) := \chi^n_x(\vec{p}) \wedge \bigwedge_{y \mid x \sqsubset_n y} \neg\prv[n](\dot{\neg} p_y) \text{ for \(x \in W\), \(n < l\)};
\end{align*}
This is well-defined since for each \(x \in W \setminus \set{0}\) there is a unique \(y\) such that \(y \sqsubset_0 x\).
For the levels of shape \(n+1\) we notice that the formula in parentheses will occur if there is a \(y\) such that \(y \sqsubset_{n+1}x\) (and thanks to the tree structure we have that in fact such a \(y\) must be unique) or it will be \(\bot\) if no such \(y\) exists.
The definition proceeds by first defining all the \(\chi^0_x\)'s formulas by recursion on the distance from the root, then the \(\delta^0_x\)'s are defined simultaneously, then the \(\chi^1_x\)'s formulas by recursion on the distance from the root, then the \(\delta^1_x\)'s formulas simultaneously, and so on.
Also notice that for every \(x \in W\) and \(n < l -1\) there can be at most one \(y\) such that \(y \sqsubset_{n+1} x\), so the disjunction of \(\chi^{n+1}_x\) is either \(\bot\) or the formula after the disjunction.
Following this process it is easy to show that the \(\chi^n_x\)'s are equivalent to \(\Sigma_{r_n + 1}\)-formulas and the \(\delta^{n}_x\)'s are equivalent to \(\Sigma_{r_n+2}\)-formulas.
Let \(\vec{\lambda} = (\lambda_x)_{x \in W}\) be a simultaneous fixpoint of the formulas \((\delta^{l-1}_x(\vec{p}))_{x \in W}\).
We define \(\lambda^n_x := \delta^n_x(\vec{\lambda})\) and \(\rho^n_x := \chi^n_x(\vec{\lambda})\).
Then we have the following equivalences.
\begin{align*}
  &T \vdash \rho^0_0 \leftrightarrow \top; \\
  &T \vdash \rho^0_x \leftrightarrow \rho^0_y \wedge \necg_0 \neg \lambda_x \wedge \bigwedge_{z \mid y \sqsubset_0 z \neq x} \necg_0 \neg \lambda_x < \necg_0 \neg \lambda_z \text{ for \(x \in W \setminus \set{0}\), \(y \sqsubset_0 x\)};\\
  &T \vdash \rho^{n+1}_x \leftrightarrow \lambda^n_x \vee \bigvee_{y \mid y \sqsubset_{n+ 1} x}\left(\rho^{n+1}_y \wedge \necg_{n+1}\neg \lambda_x \wedge \bigwedge_{z \mid y \sqsubset_{n+1} z \neq x} \necg_{n+1} \neg \lambda_x < \necg_{n+1} \neg \lambda_z\right) \text{ for \(x \in W\), \(n < l - 1\)};\\
  &T \vdash \lambda^n_x \leftrightarrow \rho^n_x \wedge \bigwedge_{y \mid x \sqsubset_n y} \posg_n \lambda_y \text{ for \(x \in W\), \(n < l\)}; \\
  &T \vdash \lambda^{l-1}_x \leftrightarrow \lambda_x.
\end{align*}
Remember that for \(x \neq y\) we have \(\lambda_x \neq \lambda_y\), i.e.,\ that for different elements of \(W\) the Solovay sentences are not syntactically equal.
Two of the Solovay properties are straightforward to establish.

\begin{corollary}\label{cor:basic-solovay}
  (S3) \(T \vdash \lambda^n_x \to \posg_n \lambda_y\) for \(x \sqsubset_n y\), \(n < l\).
\end{corollary}
\begin{proof}
  Trivial from definition.
\end{proof}

\begin{corollary}
  (S5) \(T \vdash \lambda^n_x \to \necg_n \neg \lambda_x\) for \(x \neq 0\).
\end{corollary}
\begin{proof}
  We proceed by induction on \(n\).
  If \(n = 0\) it follows from the definition.
  Now assume that \(T \vdash \lambda^n_x \to \necg_n \neg \lambda_x\) and let us show that \(T \vdash \lambda^{n+1}_x \to \necg_{n+1} \neg \lambda_x\).
  Since \(T \vdash \lambda^{n+1}_x \to \rho^{n+1}_x\) and \(T \vdash \rho^{n+1}_x \to \lambda^n_x \vee \necg_{n+1} \neg \lambda_x\), both facts by definition of the formulas (here it is important that \(x \neq 0\)), we have that \(T \vdash \lambda^{n+1}_x \to \necg_n \neg \lambda_x \vee \necg_{n+1} \neg \lambda_x\).
  Since \(T \vdash \necg_n \neg\lambda_x \to \necg_{n+1} \neg \lambda_x\) we obtain the desired proof.
\end{proof}

The properties (S1), (S4) and (S6) are consequences of the next theorem, but first we need to establish the following lemma.

\begin{lemma}\label{finding-minimum-glp}
  \(T \vdash \left(\bigvee_{y \mid x \sqsubset_n y}\necg_n \neg \lambda_y\right) \to \left(\bigvee_{y \mid x \sqsubset_n y}\necg_n \neg \lambda_y \wedge \bigwedge_{z \mid x \sqsubset_n z \neq y}\necg_n \neg \lambda_y < \necg_n \neg \lambda_z\right)\) for \(x \in W\), \(n < l\).
\end{lemma}
\begin{proof}
  It follows by \(\Pi_{r_n}\)-minimization in \(T\), since \(\prf[n]\) is a \(\Pi_{r_n}\)-formula, that \(T \vdash (\exists p.\ \prf[n](p,\Gdl{\neg \lambda_y})) \to (\exists p.\ \prf[n](p,\Gdl{\neg \lambda_y}) \wedge \forall q < p.\ \neg \prf[n](q, \Gdl{\neg \lambda_y}))\).
  Then the desired \(y\) will be the one whose smallest proof is the smallest among the \(n\)-provable \(\neg \lambda_y\) for \(y \sqsupset_n x\), where \(n\)-provable means provable according to \(\prf[n]\).
  The minimum is strict since \(\neg \lambda_y\) and \(\neg \lambda_z\) are different formulas for \(y \neq z\) and the predicate \(\prf[n]\) is single conclusion, then we obtain the desired witness comparisons.
\end{proof}

\begin{theorem}\label{th:motion}
  We have that \(T \vdash \rho^n_x \to \bigvee_{y \mid x \sqsubseteq_n^+ y}\lambda^n_y\) for \(x \in W, n < l\) and \(T \vdash \lambda^n_x \to \bigvee_{y \mid x \sqsubseteq^+_{n+1} y} \lambda^{n+1}_y\) for \(x \in W, n + 1 < l\).
\end{theorem}
\begin{proof}
  The second statement follows from the first using that \(T \vdash \lambda^n_x \to \rho^{n+1}_x\) by definition, so let us show the first statement.
  We proceed by induction on the conversely wellfounded order \(\sqsubset^+_n\), so assume that for any \(y \sqsupset^+_n x\) we have that \(T \vdash \rho^n_y \to \bigvee_{z \mid y \sqsubseteq^+_n z} \lambda^n_z\).
  By definition of \(\lambda^n_x\) we have that \(T \vdash \rho^n_x \wedge \bigwedge_{y \mid x \sqsubset_n y} \posg_n \lambda_y \to \lambda^n_x\) and then \(T \vdash \rho^n_x \wedge \bigwedge_{y \mid x \sqsubset_n y} \posg_n \lambda_y \to \bigvee_{y \mid x \sqsubseteq^+_n y} \lambda^n_y\).
  It suffices to show that \(T \vdash \rho^n_x \wedge \bigvee_{y \mid x \sqsubset_n y}\necg_n \neg \lambda_y \to \bigvee_{y \mid x \sqsubseteq^+_n y}\lambda^n_y\).
  We proceed as follows
  \begin{align*}
    &T \vdash \bigvee_{y \mid x \sqsubset_n y}\necg_n \neg \lambda_y \to \bigvee_{y \mid x \sqsubset_n y} \Big(\necg_n \neg \lambda_y \wedge \bigwedge_{z \mid x \sqsubset_n z \neq y} \necg_n \neg \lambda_y < \necg_n \neg \lambda_z\Big),
    &&\text{by Lemma~\ref{finding-minimum-glp}}; \\
    &T \vdash \Big(\rho^n_x \wedge \bigvee_{y \mid x \sqsubset_n y}\necg_n \neg \lambda_y\Big) \to \rho^n_x \wedge \bigvee_{y \mid x \sqsubset_n y} \Big(\necg_n \neg \lambda_y \wedge \bigwedge_{z \mid x \sqsubset_n z \neq y} \necg_n \neg \lambda_y < \necg_n \neg \lambda_z\Big),
    &&\text{by propositional reasoning}; \\
    &T \vdash \Big(\rho^n_x \wedge \bigvee_{y \mid x \sqsubset_n y}\necg_n \neg \lambda_y\Big) \to \bigvee_{y \mid x \sqsubset_n y} \Big(\rho^n_x \wedge \necg_n \neg \lambda_y \wedge \bigwedge_{z \mid x \sqsubset_n z \neq y} \necg_n \neg \lambda_y < \necg_n \neg \lambda_z\Big),
    &&\text{by propositional reasoning}; \\
    &T \vdash \Big(\rho^n_x \wedge \bigvee_{y \mid x \sqsubset_n y}\necg_n \neg \lambda_y\Big) \to \bigvee_{y \mid x \sqsubset_n y} \rho^n_y,
    &&\text{by definition of \(\rho^n_y\)}; \\
    &T \vdash \Big(\rho^n_x \wedge \bigvee_{y \mid x \sqsubset_n y}\necg_n \neg \lambda_y\Big) \to \bigvee_{y \mid x \sqsubset_n y}\bigvee_{z \mid y \sqsubseteq^+_n z} \lambda^n_z,
    &&\text{by induction hypothesis}; \\
    &T \vdash \Big(\rho^n_x \wedge \bigvee_{y \mid x \sqsubset_n y}\necg_n \neg \lambda_y\Big) \to \bigvee_{y \mid x \sqsubseteq^+_n y} \lambda^n_y,
    &&\text{by propositional reasoning}.
  \end{align*}
  We can conclude the desired result.
\end{proof}

Many of the properties will follow from the previous theorem, as shown in the following corollary.

\begin{corollary}\label{cor:motion}
  For \(n < l\) and \(x \in W\) we have the following.
  \begin{enumerate}
    \item (S6) \(T \vdash \rho^n_x \to \bigvee_{y \mid x \sqsubseteq_n^+ y}\lambda_y\) and \(T \vdash \lambda^n_x \to \bigvee_{y \mid x \sqsubseteq^+_{n+1} y} \lambda_y\).
    \item (S1) \(T \vdash \bigvee_{x \in W} \lambda^n_x\).
    \item (S4) We have that \(T \vdash \lambda^n_x \to \necg_n \left(\bigvee_{y \mid x \sqsubseteq^+_n y} \lambda_y\right)\).
  \end{enumerate}
\end{corollary}
\begin{proof}
  Proof of 1. Using the previous theorem by induction on \(i\) where \(n = l - 1 - i\) and that \(x \sqsubset_{n+1} y\) implies
 \(x \sqsubset_{n} y\).

  Proof of 2. By induction on \(n\), for \(n = 0\) it follows from the previous theorem using that \(\rho^0_0 = \top\).
  Assume \(T \vdash \bigvee_{x \in W} \lambda^n_x\), by the previous theorem we have that \(T \vdash \lambda^n_x \to \bigvee_{y \mid x \sqsubseteq^+_{n+1} y} \lambda^{n+1}_y\).
  Then the desired \(T \vdash \bigvee_{x \in W} \lambda^{n+1}_x\) follows by propositional reasoning.

  Proof of 3.
  Since \(T \vdash \rho^n_x \to \bigvee_{y \mid x \sqsubseteq^+_n y} \lambda_y\), by \((\NEC[\necg])\) and \((\Kax[\necg])\) we obtain \(T \vdash \necg_n \rho^n_x \to \necg_n \left(\bigvee_{y \mid x \sqsubseteq^+_n y} \lambda_y\right)\).
  As \(\rho^n_x\) is a \(\Sigma_{r_n+1}\)-sentence we have that \(T \vdash \rho^n_x \to \necg_n \rho^n_x\), and by \(T \vdash \lambda^n_x \to \rho^n_x\) we obtain the desired \(T \vdash \lambda^n_x \to \necg_n \left(\bigvee_{y \mid x \sqsubseteq^+_n y} \lambda_y\right)\).
\end{proof}

It remains to show that none of the functions can have two different limits.
We start with a lemma saying that if the \((n+1)\)-th function passes through \(x\) then the \(n\)-function needs to reach its limit in a node that sees \(x\) through \(\sqsubseteq^+_{n+1}\).

\begin{lemma}
  \label{previous-limit}
  For any \(n < l - 1\) and \(x \in W\) we have that \(T \vdash \rho^{n+1}_x \to \bigvee_{y \mid y \sqsubseteq^+_{n+1} x} \lambda^n_y\).
\end{lemma}
\begin{proof}
  We proceed by induction on the distance to the root from \(x\), so by the induction hypothesis we have that \(T \vdash \rho^{n+1}_y \to \bigvee_{z \mid z \sqsubseteq^+_{n+1} y} \lambda^n_z\) for \(y \sqsubset_{n + 1} x\).
  We have the following reasoning
  \begin{align*}
    &T \vdash \rho^{n+1}_x \to \lambda^n_x \vee \bigvee_{y \mid y \sqsubset_{n+1} x} \rho^{n+1}_y,
    &&\text{by definition}; \\
    &T \vdash \rho^{n+1}_x \to \lambda^n_x \vee \bigvee_{y \mid y \sqsubset_{n+1} x} \bigvee_{z \mid z \sqsubseteq^+_{n+1} y}\lambda^n_z,
    &&\text{by I.H.\ as \(y \sqsubset_{n+1} x\)};\\
    &T \vdash \rho^{n+1}_x \to \bigvee_{y \mid y \sqsubseteq^+_{n+1} x} \lambda^n_y,
    &&\text{by reflexivity and transitivity of \(\sqsubseteq^+_{n+1}\)};
  \end{align*}
  as desired.
\end{proof}

We are ready to prove multiple limitations of the Solovay functions.
In particular, in the next theorem we will show that
\begin{enumerate}
  \item none of the Solovay functions can pass through two nodes in the tree in different branches,
  \item none of the Solovay functions is allowed to descend, i.e., if the limit is at \(x\) then it cannot pass through any \(y\) above it,
  \item the limit of the Solovay functions is unique, i.e., property (S2).
\end{enumerate}
In the proof, it will be necessary to use that \(\sqsubset\) is the immediate successor relation of a tree on \(W\).

\begin{theorem}
  We have that
  \begin{enumerate}
    \item If \(x \not\sqsubseteq^+ y\) and \(y \not\sqsubseteq^+ x\) then \(T \vdash \neg(\rho^n_x \wedge \rho^n_y)\).
    \item If \(x \sqsubset^+ y\) then \(T \vdash \neg(\lambda^n_x \wedge \rho^n_y)\).
    \item If \(x \neq y\) then \(T \vdash \neg(\lambda^n_x \wedge \lambda^n_y)\).
  \end{enumerate}
\end{theorem}
\begin{proof}
  We proceed by strong induction on \(n\), so assume that the three statements hold for any \(m < n\).

  \emph{Proof of 1.}
  Since \(x \not\sqsubseteq^+ y\) and \(y \not\sqsubseteq^+ x\) there must be nodes \(z,z_0,z_1\) such that \(z \sqsubset z_0 \sqsubseteq^+ x\) and \(z \sqsubset z_1 \sqsubseteq^+ y\) and \(z_0 \neq z_1\).
  Then it is easy to see that, by definition, we have that
  \begin{align*}
    &T \vdash \rho^n_x \to \bigvee_{x' \mid z_0 \sqsubseteq^+ x' \sqsubseteq^+ x}\lambda^{n-1}_{x'}\vee \bigvee_{z \sqsubset_{n} z_0} \Big(\rho^n_{z_0} \wedge \bigwedge_{z \sqsubset_{n} z_1}(\necg_n \neg \lambda_{z_0} < \necg_n \neg \lambda_{z_1})\Big), \\
    &T \vdash \rho^n_y \to \bigvee_{y' \mid z_1 \sqsubseteq^+ y' \sqsubseteq^+ y}\lambda^{n-1}_{y'} \vee \bigvee_{z \sqsubset_{n} z_1} \Big(\rho^n_{z_1} \wedge \bigwedge_{z \sqsubset_{n} z_0}(\necg_n \neg \lambda_{z_1} < \necg_n \neg \lambda_{z_0})\Big),
  \end{align*}
  where \(\lambda^{-1}_x\) is just \(\bot\) for any \(x \in W\).\footnote{Note that, as \(z,z_0\) and \(n\) are fixed, we have that \(\bigvee_{z \sqsubset_n z_0} \phi\) is \(\phi\) if \(z \sqsubset_n z_0\) or \(\bot\) otherwise.
    Similar comments could be made for the big disjunction with \(z \sqsubset_n z_1\) and the big conjunctions.}
  We need to show that all the disjuncts in the first formula are inconsistent with all the disjuncts from the second formula.
  There are four cases.
  \begin{enumerate}
    \item \(\lambda^{n-1}_{x'}\) and \(\lambda^{n-1}_{y'}\) for \(z_0 \sqsubseteq^+ x' \sqsubseteq^+ x\) and \(z_1 \sqsubseteq^+ y' \sqsubseteq^+ y\).
    We would have that \(x' \neq y'\) and then by the induction hypothesis (or by definition of \(\lambda^{-1}_x\) if \(n = 0\)) we would have that \(T \vdash \lambda^{n-1}_{x'} \wedge \lambda^{n-1}_{y'} \to \bot\).
    \item \(\lambda^{n-1}_{x'}\) for \(z_0 \sqsubseteq^+ x' \sqsubseteq^+ x\) and \(\bigvee_{z \sqsubset_{n} z_1} \Big(\rho^n_{z_1} \wedge \bigwedge_{z \sqsubset_{n} z_0}(\necg_n \neg \lambda_{z_1} < \necg_n \neg \lambda_{z_0})\Big)\).
      If \(z \not \sqsubset_n z_1\) then the second formula is \(\bot\) and it is trivial that the conjunction of both formulas implies \(\bot\), so assume that \(z \sqsubset_n z_1\).
      Also we can assume that \(n > 0\), as otherwise we would have that \(\lambda^{n-1}_{x'}\) is already \(\bot\).
      Using that \(n > 0\), by Lemma~\ref{previous-limit} we obtain \(T\vdash \rho^n_{z_1} \to \bigvee_{y' \mid y' \sqsubseteq^+_n z_1}\lambda^{n-1}_{y'}\).
      As \(y' \sqsubseteq^+_n z_1\) and \(z_0 \sqsubseteq^+ x' \sqsubseteq^+ x\) imply \(x' \neq y'\) we could apply the induction hypothesis to obtain \(T \vdash \lambda^{n-1}_{x'} \wedge \lambda^{n-1}_{y'} \to \bot\), from which we can derive the desired formula.
    \item \(\bigvee_{z \sqsubset_{n} z_0} \Big(\rho^n_{z_0} \wedge \bigwedge_{z \sqsubset_{n} z_1}(\necg_n \neg \lambda_{z_0} < \necg_n \neg \lambda_{z_1})\Big)\) and \(\lambda^{n-1}_{y'}\) for \(z_1 \sqsubseteq^+ y' \sqsubseteq^+ y\).
      Analogous to the previous case.
    \item \(\bigvee_{z \sqsubset_{n} z_0} \Big(\rho^n_{z_0} \wedge \bigwedge_{z \sqsubset_{n} z_1}(\necg_n \neg \lambda_{z_0} < \necg_n \neg \lambda_{z_1})\Big)\) and \(\bigvee_{z \sqsubset_{n} z_1} \Big(\rho^n_{z_1} \wedge \bigwedge_{z \sqsubset_{n} z_0}(\necg_n \neg \lambda_{z_1} < \necg_n \neg \lambda_{z_0})\Big)\).
    We can assume that \(z \sqsubset_n z_0\) and \(z \sqsubset_n z_1\) as otherwise one of the disjuncts would be \(\bot\) and deriving the desired formula is trivial.
    In that case we obtain that the disjuncts together imply \(\necg_n \neg \lambda_{z_0} < \necg_n \neg \lambda_{z_1}\) and \(\necg_n \neg \lambda_{z_1} < \necg_n \neg \lambda_{z_0}\).
    This gives a contradiction as \(T \vdash (\necg_n \neg \lambda_{z_0} < \necg_n \neg \lambda_{z_1}) \to \big(\exists p. \prf[n](p, \Gdl{\neg \lambda_{z_0}}) \wedge \forall p' \precsim p.\ \neg\prf[n](p', \Gdl{\neg \lambda_{z_1}})\big)\), \(T \vdash (\necg_n \neg \lambda_{z_1} < \necg_n \neg \lambda_{z_0}) \to \big(\exists q. \prf[n](q, \Gdl{\neg \lambda_{z_1}}) \wedge  \forall q' \precsim q.\ \neg\prf[n](q', \Gdl{\neg \lambda_{z_0}})\big)\) and \(T \vdash \forall p,q.\ p \precsim q \vee q \precsim p\).
  \end{enumerate}

  \emph{Proof of 2.}
  As \(x \sqsubset^+ y\) there is a \(z\) with \(x \sqsubset z \sqsubseteq^+ y\), so
  \(T \vdash \rho^n_y \to \left(\bigvee_{x \sqsubset_n z}\necg_n \neg \lambda_z\right) \vee \bigvee_{y' \mid z \sqsubseteq^+ y' \sqsubseteq^+ y}\lambda^{n-1}_{y'}\).\footnote{The same remark we made about big conjunctions/disjunction on the proof of the first statement can be applied here.}
  It suffices to show that each of the disjuncts is inconsistent in \(T\) with \(\lambda^n_x\).
  For \(\bigvee_{x \sqsubset_n z}\necg_n \neg \lambda_z\) we can assume that \(x \sqsubset_n z\) as otherwise this disjunct is \(\bot\) and we trivially obtain the result.
  Since \(x \sqsubset_n z\) we have by definition that \(T \vdash \lambda^n_x \to \posg_n \lambda_z\) and then we clearly can derive a contradiction.
  Now let us show that \(T \vdash \lambda^n_x \wedge \lambda^{n-1}_{y'} \to \bot\) for each \(y'\) such that \(z \sqsubseteq^+ y' \sqsubseteq^+ y\).
  If \(n = 0\) the result is trivial as \(\lambda^{n-1}_{y'} = \bot\), so let us assume that \(n > 0\).
  Then by Lemma~\ref{previous-limit} we have that \(T \vdash \rho^n_x \to \bigvee_{x' \mid x' \sqsubseteq^+_n x}\lambda^{n-1}_{x'}\), and since \(T \vdash \lambda^n_x \to \rho^n_x\) by definition we obtain that  \(T \vdash \lambda^n_x \to \bigvee_{x' \mid x' \sqsubseteq^+_n x}\lambda^{n-1}_{x'}\).
  But if \(x' \sqsubseteq^+_n x\) and \(z \sqsubseteq^+ y' \sqsubseteq^+ y\), since \(x \sqsubset z\) we have that \(x' \neq y'\) and by the induction hypothesis we have that \(T \vdash \lambda^{n-1}_{x'} \wedge \lambda^{n-1}_{y'} \to \bot\).
  Then the desired formula is easy to derive via propositional reasoning.

  \emph{Proof of 3.}
  Let \(x \neq y\), there are three cases.
  \begin{enumerate}
    \item Assume \(x \sqsubseteq^+ y\).
    Then \(x \sqsubset^+ y\) thanks to the assumption that \(x \neq y\).
    Since \(T \vdash \lambda^n_y \to \rho^n_y\) by definition and \(T \vdash \lambda^n_x \wedge \rho^n_y \to \bot\) by the second point of this theorem, we can conclude \(T \vdash \lambda^n_x \wedge \lambda^n_y \to \bot\).
    \item Assume \(y \sqsubseteq^+ x\). Analogous to previous case.
    \item Assume \(x \not\sqsubseteq^+ y\) and \(y \not \sqsubseteq^+ x\).
    Then we have that \(T \vdash \lambda^n_x \wedge \lambda^n_y \to \rho^n_x \wedge \rho^n_y\) by definition and \(T \vdash \rho^n_x \wedge \rho^n_y \to \bot\) by the first point of this theorem, so \(T \vdash \lambda^n_x \wedge \lambda^n_y \to \bot\).
    \qedhere
  \end{enumerate}
\end{proof}

\section{Uniform interpolation of GLP}\label{sec:interpolation-GLP}

The notion of Craig interpolation was introduced by Craig in~\cite{Craig1957Linear} and since then it has played a fundamental role in logic.
During this section, a \emph{vocabulary} is just a set of propositional variables and given a formula \(\phi\) we will write \(\voc(\phi)\) to mean the set of propositional variables occurring in \(\phi\).
Let us recall the definition of Craig interpolation.

\begin{definition}
  Given a modal logic \(L\) and an implication \(\phi \to \psi\) provable in \(L\) we say that a formula \(\iota\) is an \emph{interpolant of \(\phi \to \psi\)} if
  \begin{enumerate}
    \item \(\voc(\iota) \subseteq \voc(\phi) \cap \voc(\psi)\),
    \item \(L \vdash \phi \to \iota\) and \(L \vdash \iota \to \psi\).
  \end{enumerate}
  \(L\) is said to have the \emph{Craig interpolation property} if any implication provable in \(L\) has an interpolant.
\end{definition}

Then, for any implication \(\phi \to \psi\) provable in \(L\) the interpolant offers an explanation of why the implication holds connecting the non-logical vocabulary of the antecedent with the non-logical vocabulary of the consequent.
Craig also showed its connection to implicit definitions, i.e., Beth's definability, in~\cite{Craig1957ThreeUses}.
Pitts~\cite{Pitts1992} generalized the notion to uniform interpolation, which will be our main objective in this section.

\begin{definition}
  Let \(L\) be a modal logic, \(\phi, \iota\) be formulas and \(V\) be a set of variables. A formula \(\iota\) is the\footnote{We talk about \emph{the} uniform interpolant as it is easy to show that two uniform interpolants must be logically equivalent.} \emph{uniform interpolant of \(\phi\) in the vocabulary \(V\)} if
  \begin{enumerate}
    \item \(\voc(\iota) \subseteq V\),
    \item \(L \vdash \phi \to \iota\), and
    \item for any \(\psi\) such that \(\voc(\psi) \subseteq V\) we have that \(L \vdash \phi \to \psi\) implies \(L \vdash \iota \to \psi\).
  \end{enumerate}
  \(L\) is said to have the \emph{uniform interpolation property} if for any formula \(\phi\) and vocabulary \(V\) the uniform interpolant of \(\phi\) in the vocabulary \(V\) exists.
\end{definition}

As we mentioned in the introduction, Shamkanov~\cite{Shamkanov2011} already proved the uniform interpolation property for \(\GLP\) working with a Kripke complete sublogic of \(\GLP\), denoted \(\mathsf{M}\), and interpreting this logic in a version of the \(\mu\)-calculus.
We proceed to give a new direct proof, just using a non-wellfounded version of the Gentzen-style sequent calculus \(\g{\GLP}\) we introduced previously.

\subsection{Fixpoints and modal equations in GLP}

As we will work with a non-wellfounded calculus for \(\GLP\), we will have to be able to solve modal equational systems, also known as uniform fixpoints.
We will proceed through a standard proof following ideas of Lindstr\"om~\cite{Lindstrom2006}.
The first step will be to show the Substitution Lemma.
However, as \(\GLP\) is a multimodal system such that \(\GLP \not\vdash \nec_i \phi \to \nec_j \nec_i \phi\) for \(j < i\), the Substitution Lemma will have a restricted shape which makes us need to be more careful with the construction.
For this reason we will introduce the notion of \emph{modalities over a variable}.

\begin{definition}
  Given a formula \(\phi\) and a variable \(p\) we define the set
  \[
    \modalized{\phi,p} := \set{i \in \mathbb{N} \mid \text{ there is an occurrence of \(p\) in \(\phi\) under the scope of \(\nec_i\) }},
  \]
 and we call it the set of \emph{modalities over \(p\) in \(\phi\)}.
  Additionally, we say that \(p\) is \(\emph{modalized in \(\phi\)}\) if all the occurrences of \(p\) in \(\phi\) are under the scope of a modality.
\end{definition}

\begin{figure}
  \centering
\begin{tikzpicture}[
    scale = .85,
    font=\small,
    tree/.style={draw=black!75, line width=.6pt, line join=round},
    branch/.style={line width=1pt, decorate,
      decoration={snake, amplitude=.8pt, segment length=12pt}},
    box/.style={fill=black!4, inner sep=1.5pt, font=\footnotesize},
    leaf/.style={circle, fill, inner sep=1.3pt},
    declare function={h(\s)=\s*sqrt(3)/2;}
  ]
  \newcommand{\syntaxtree}[3]{%
    \draw[tree, fill=#3] (#1) -- ++(-120:#2) -- ++(0:#2) -- cycle;}
  \def\S{6}     
  \def\s{1.95}   

  \newcommand{\substituted}{%
    \coordinate (root) at (0,0);
    \coordinate (p0) at (-2.05,{-h(\S)});
    \coordinate (pi) at (0,{-h(\S)});
    \coordinate (pk) at (2.05,{-h(\S)});
    \syntaxtree{root}{\S}{black!4}
    \syntaxtree{p0}{\s}{black!16}
    \syntaxtree{pi}{\s}{black!16}
    \syntaxtree{pk}{\s}{black!16}
    \foreach \v/\n in {p0/0, pi/i, pk/k-1}
      \node[leaf, label={[inner sep=2pt]above left:$p_{\n}$}] at (\v) {};
    \node at (-1.15,{-h(\S)+.2}) {$\cdots$};
    \node at (.5,{-h(\S)+.2}) {$\cdots$};
    \node at ($(p0)+(0,-1.1)$) {$\psi_0$};
    \node at ($(pk)+(0,-1.1)$) {$\psi_{k-1}$};
  }

  \begin{scope}
    \substituted
    \node at (-1.1,-3.7) {$\phi$};
    \node at ($(pi)+(0,-1.1)$) {$\psi_i$};
    \coordinate (q) at (1.025,{-h(\S)});
    \draw[branch] (root) -- (q);
    \node[box] at ($(root)!.45!(q)$) {$\nec_{\rlap{$\scriptstyle n$}}$};
    \node[leaf, label={[inner sep=2pt]below:$q$}] at (q) {};
    \node[anchor=west] (l) at (1.35,-1.6) {$n\in\modalized{\phi,q}$};
    \draw[thin, shorten >=1pt] (l.west) -- (.78,-2.2);
    \node[anchor=base] at (0,-8) {(1) The occurrence of $q$ comes from $\phi$.};
  \end{scope}

  \begin{scope}[xshift=7cm]
    \substituted
    \node at (-1.1,-3.7) {$\phi$};
    \node at ($(pi)+(-.4,-1.35)$) {$\psi_i$};
    \coordinate (q) at ($(pi)+(.2,{-h(\s)})$);
    \draw[branch] (root) -- (pi);
    \draw[branch] (pi) -- (q);
    \node[box] at ($(root)!.45!(pi)$) {$\nec_{\rlap{$\scriptstyle n$}}$};
    \node[box, fill=black!16] at ($(pi)!.62!(q)$) {$\nec_{\rlap{$\scriptstyle m$}}$};
    \node[leaf] at (pi) {};
    \node[leaf, label={[inner sep=2pt]below:$q$}] at (q) {};
    \node[anchor=west] (l) at (1.35,-1.6) {$n\in\modalized{\phi,p_i}$};
    \draw[thin, shorten >=1pt] (l.west) -- (.3,-2.2);
    \node[anchor=west] (m) at (.9,-7.3) {$m\in\modalized{\psi_i,q}$};
    \draw[thin] (m.west) -- ($(pi)+(.42,-1.17)$);
    \node[anchor=base] at (0,-8) {(2) The occurrence of $q$ comes from $\psi_i$.};
  \end{scope}
\end{tikzpicture}
\caption{Syntax tree of a formula \(\phi(\psi_0,\ldots,\psi_{k-1})\) with the path from the occurrence of a variable to the root.}
  \label{fig:behaviour-of-modalized}
  \vspace{-.5cm}
  \separator
\end{figure}

The following proposition will be used heavily throughout the section, as it describes the behaviour of \(\modalized{\phi,p}\) on substitutions.
We omit its proof, which could be done via induction on \(\phi\), as it is lengthy and not particularly illuminating.
A pictorical explanation can be found in Figure~\ref{fig:behaviour-of-modalized}.

\begin{proposition}
  For any formulas \(\phi(p_0,\ldots,p_{k-1})\), \(\psi_0\), \ldots, \(\psi_{k-1}\) and variable \(q\) we have that
  \[
    \modalized{\phi(\psi_0,\ldots,\psi_{k-1}), q} \subseteq \modalized{\phi,q} \cup \bigcup_{i < k}\big(\modalized{\psi_i,q} \cup \modalized{\phi,p_i}\big).
  \]
\end{proposition}

With this notion we are ready to show the Substitution Lemma.

\begin{lemma}[Substitution Lemma]
  Assume \(\phi(p)\) is a formula such that \(m \in \modalized{\phi,p}\) implies \(m \geq n\).
  Then for any formulas \(\psi,\chi\) we have that
  \[
    \GLP \vdash \bigwedge \necd_n (\psi \leftrightarrow \chi) \to (\phi(\psi) \leftrightarrow \phi(\chi)).
  \]
\end{lemma}
\begin{proof}
  We proceed by induction on the complexity of \(\phi\), the only interesting case is if \(\phi = \nec_m \phi_0(p)\).
  If \(p\) does not occur in \(\phi_0(p)\) then \(\phi(\psi) = \phi(\chi)\) so \(\GLP \vdash \phi(\psi) \leftrightarrow \phi(\chi)\) trivially.
  If \(p\) occurs in \(\phi_0(p)\) then \(m \in \modalized{\phi,p}\) so \(m \geq n\).
  Also, \(\modalized{\phi_0,p} \subseteq \modalized{\phi,p}\) so by the induction hypothesis we have that \(\GLP \vdash \bigwedge \necd_n (\psi \leftrightarrow \chi) \to (\phi_0(\psi) \leftrightarrow \phi_0(\chi))\).
  Using \((\NEC[m])\) and \((\Kax)\) we obtain that \(\GLP \vdash \bigwedge \nec_m \necd_n (\psi \leftrightarrow \chi) \to (\nec_m \phi_0(\psi) \leftrightarrow \nec_m \phi_0(\chi))\).
  Since \(m \geq n\) we have that \(\GLP \vdash \nec_n(\psi \leftrightarrow \chi) \to \nec_m(\psi \leftrightarrow \chi)\), by \((\Max)\), and we also have \(\GLP \vdash \nec_n(\psi \leftrightarrow \chi) \to \nec_m \nec_n (\psi \leftrightarrow \chi)\), by Lemma~\ref{GLP-internalized-completeness}.
  We conclude that \(\GLP \vdash \bigwedge \necd_n (\psi \leftrightarrow \chi) \to \bigwedge \nec_m \necd_n(\psi \leftrightarrow \chi)\) so we can obtain the desired implication.
\end{proof}

The Substitution Lemma together with L\"ob's axiom gives the simplest shape of fixpoints.

\begin{lemma}\label{basic-fixpoints}
  Assume \(\phi(p)\) is a formula such that \(m \in \modalized{\phi, p}\) implies \(m \geq n\).
  Then we have that
  \[
    \GLP \vdash \nec_n \phi(\top) \leftrightarrow \nec_n \phi(\nec_n \phi(\top)).
  \]
\end{lemma}
\begin{proof}
  For the left-to-right implication we have the following reasoning.
  \begin{align*}
    &\GLP \vdash \nec_n \phi(\top) \to (\top \leftrightarrow \nec_n \phi(\top)),
    &&\text{by propositional logic}; \\
    &\GLP \vdash \nec_n \phi(\top) \to \bigwedge\necd_n (\top \leftrightarrow \nec_n \phi(\top)),
    &&\text{by \((\NEC[n])\), \((\Kax)\) and \((4)\)}; \\
    &\GLP \vdash \nec_n \phi(\top) \to (\nec_n \phi(\top) \leftrightarrow \nec_n \phi(\nec_n \phi(\top))),
    &&\text{by the Substitution Lemma applied to \(\nec_n \phi(p)\)}; \\
    &\GLP \vdash \nec_n \phi(\top) \to \nec_n \phi(\nec_n \phi(\top)),
    &&\text{by propositional logic}.
  \end{align*}
  For the right to left implication we have the following reasoning.
  \begin{align*}
    &\GLP \vdash \nec_n \phi(\top) \to \bigwedge\necd_n (\top \leftrightarrow \nec_n \phi(\top)),
    &&\text{as in the previous reasoning}; \\
    &\GLP \vdash \nec_n \phi(\top) \to (\phi(\nec_n \phi(\top)) \leftrightarrow \phi(\top)),
    &&\text{by the Substitution Lemma applied to \(\phi(p)\)}; \\
    &\GLP \vdash \nec_n \phi(\top) \to (\phi(\nec_n \phi(\top)) \to \phi(\top)),
    &&\text{by propositional reasoning}; \\
    &\GLP \vdash \phi(\nec_n \phi(\top)) \to (\nec_n \phi(\top) \to \phi(\top)),
    &&\text{by propositional reasoning}; \\
    &\GLP \vdash \nec_n \phi(\nec_n \phi(\top)) \to \nec_n (\nec_n \phi(\top) \to \phi(\top)),
    &&\text{by \((\NEC[n])\) and \((\Kax)\)}; \\
    &\GLP \vdash \nec_n \phi(\nec_n \phi(\top)) \to \nec_n \phi(\top),
    &&\text{by \((\Lax)\)}.
  \end{align*}
  So we can conclude the desired equivalence.
\end{proof}

As we mentioned earlier we will be interested not in solving fixpoints but uniform fixpoints, also called modal equational systems.
We introduce the notion in the following definition, and in addition we will formally define the notion of fixpoint as a particular case.

\begin{definition}
  A \emph{modal equational system} is a sequence of equivalences \((p_i \leftrightarrow \phi_i(p_0,\ldots,p_{k-1}))_{i < k}\) such that each \(p_i\) is a variable and each \(\phi_i\) is a formula.
  A \emph{solution in a logic \(L\)} of such a system is a sequence \((\delta_i)_{i < k}\) such that
  \begin{enumerate}
    \item \(\voc(\delta_i) \subseteq \bigcup_{j < k} \voc(\phi_j) \setminus \set{p_0,\ldots,p_{k-1}}\), and
    \item \(L \vdash \delta_i \leftrightarrow \phi_i(\delta_0,\ldots,\delta_{k-1})\).
  \end{enumerate}
  We will also call the substitution \((\cdot)^*\) given by \(p_i^* := \delta_i\) for \(i < k\) and \(q^* = q\) for \(q \not \in \set{p_0,\ldots,p_{k-1}}\) a solution of the system.

  A modal equation system \(\mathcal{E} = (p_i \leftrightarrow \phi_i)_{i < k}\) will be called
  \begin{enumerate}
    \item \emph{\(n\)-simple} if \(\phi_i\) is a \(\nec_n\)-formula for \(i < k\),
    \item \emph{modalized} if \(p_0,\ldots,p_i\) are modalized in \(\phi_i\) for \(i < k\). \qedhere
  \end{enumerate}
  A solution of the equation system whose only equation is \(p \leftrightarrow \phi(p)\) is also called a fixpoint of \(\phi(p)\) with respect to \(p\).
\end{definition}

With the basic fixpoints given by the previous lemma we can already solve \(n\)-simple modal equational systems.

\begin{lemma}\label{simple-systems}
  Let \(\vec{q} = (q_j)_{j < k}\) be a sequence of variables and \((\phi_i(\vec{q}))_{i < k}\) be a sequence of formulas such that \(m \in \modalized{\phi_i, q_j}\) implies \(m \geq n\) for \(i,j < k\).
  The equational system \((q_i \leftrightarrow \nec_n\phi_i(\vec{q}))_{i < k}\) has a solution \((\delta_i)_{i < k}\) such that for any propositional variable \(r\) we have
  \[
    \modalized{\delta_i, r} \subseteq \set{n} \cup \bigcup_{j < k}\left(\modalized{\phi_j, r} \cup \bigcup_{j' < k} \modalized{\phi_j, q_{j'}} \right).
  \]
\end{lemma}
\begin{proof}
  We proceed by induction on \(k\), first consider the equational system \((q_i \leftrightarrow \nec_n\phi_i(\vec{q}))_{1 \leq i < k}\).
  Note that for \(1 \leq i, j < k\) we have that \(m \in \modalized{\phi_i, q_j}\) implies  \(m \geq n\).
  By the induction hypothesis we obtain a solution \((\delta'_i(q_0))_{1 \leq i < k}\) such that
  \[
    \GLP \vdash \delta'_i(q_0) \leftrightarrow \nec_n \phi_i(q_0, \delta'_1(q_0), \ldots, \delta'_{k-1}(q_0)) \qquad \text{for }1 \leq i < k,
  \]
  and for any variable \(r\) we have
  \[
    \modalized{\delta'_i,r} \subseteq \set{n} \cup \bigcup_{1 \leq j < k}\Big(\modalized{\phi_j,r} \cup \bigcup_{1 \leq j' < k} \modalized{\phi_j, q_{j'}}\Big)
    \qquad \text{for }1 \leq i < k.
  \]
  Consider the formula \(\psi(q_0) := \phi_0(q_0, \delta'_1(q_0), \ldots, \delta'_{k-1}(q_0))\).
  We have that
  \begin{align*}
    \modalized{\psi, r}
    &\subseteq
    \modalized{\phi_0,r} \cup \bigcup_{1 \leq j < k}\Big(\modalized{\delta'_j, r} \cup \modalized{\phi_0, q_j}\Big) \\
    &=\modalized{\phi_0,r} \cup \bigcup_{1 \leq j < k}\modalized{\phi_0, q_j} \cup \bigcup_{1 \leq j < k}\modalized{\delta'_j, r} \\
    &\subseteq\modalized{\phi_0,r} \cup \bigcup_{1 \leq j' < k}\modalized{\phi_0, q_{j'}} \cup \set{n} \cup \bigcup_{1 \leq j < k}\Big(\modalized{\phi_j, r} \cup \bigcup_{1 \leq j' < k} \modalized{\phi_j, q_{j'}}\Big) \\
    &= \set{n} \cup \bigcup_{j < k}\Big(\modalized{\phi_j,r} \cup \bigcup_{1 \leq j' < k} \modalized{\phi_j, q_{j'}}\Big).
  \end{align*}
  In particular, if \(r = q_0\) we have that \(\modalized{\psi,q_0} \subseteq \set{n} \cup \bigcup_{j < k} \bigcup_{j' < k} \modalized{\phi_j, q_{j'}}\) and then \(m \in \modalized{\psi, q_0}\) implies \(m \geq n\).
  Using Lemma~\ref{basic-fixpoints} we have
  \[
    \GLP \vdash \nec_n \psi(\top) \leftrightarrow \nec_n \psi(\nec_n \psi(\top)).
  \]
  Then define \(\delta_0 := \nec_n \psi(\top)\) and \(\delta_i := \delta'_i(\nec_n \psi(\top))\) for \(1 \leq i < k\).
  Note that by the previous equivalence we have
  \begin{align*}
    \GLP \vdash \delta_0 &\leftrightarrow \nec_n \psi(\delta_0) \\
    &= \nec_n \phi_0(\delta_0, \delta'_1(\delta_0), \ldots \delta'_{k-1}(\delta_0)) \\
    &= \nec_n \phi_0(\delta_0, \delta_1, \ldots \delta_{k-1}).
  \end{align*}
  Also, as \((\delta'_i)_{1 \leq i < k}\) is a solution of the equational system \((q_i \leftrightarrow \nec_n \phi_i(\vec{q}))_{1 \leq i < k}\) then
  \[
    \GLP \vdash \delta'_i(q_0) \leftrightarrow \nec_n \phi_i(q_0, \delta'_1(q_0), \ldots, \delta'_{k-1}(q_0)).
  \]
  As \(\GLP\) is closed under substitution we obtain
  \[
    \GLP \vdash \delta'_i(\delta_0) \leftrightarrow \nec_n \phi_i(\delta_0, \delta'_1(\delta_0), \ldots, \delta'_{k-1}(\delta_0)),
  \]
  i.e., the desired \(\GLP \vdash \delta_i \leftrightarrow \nec_n \phi_i(\delta_0,\ldots,\delta_{k-1})\).

  Finally, let us check the condition on the modalized variables in the solution.
  For \(\delta_0\) we have
  \begin{align*}
    \modalized{\delta_0, r} = \modalized{ \nec_n \psi(\top), r}
    &\subseteq \set{n} \cup \modalized{\psi(\top), r}
    \subseteq \set{n} \cup \modalized{\psi,r} \cup \modalized{\psi,q_0} \cup \modalized{\top, r} \\
    &= \set{n} \cup \modalized{\psi,r} \cup \modalized{\psi,q_0} \cup \varnothing \\
    &\subseteq \set{n} \cup \bigcup_{j < k}\Big(\modalized{\phi_j,r} \cup \bigcup_{1 \leq j' < k} \modalized{\phi_j, q_{j'}}\Big) \cup \modalized{\psi,q_0}\\
    &\subseteq \set{n} \cup \bigcup_{j < k}\Big(\modalized{\phi_j,r} \cup \bigcup_{j' < k} \modalized{\phi_j, q_{j'}}\Big).
  \end{align*}
  Let \(1 \leq i < k\), for \(\delta_i\) we have
  \begin{align*}
    \modalized{\delta_i, r} &= \modalized{\delta'_i(\nec_n \psi(\top)), r} \subseteq
    \modalized{\delta'_i, r} \cup \modalized{\delta'_i, q_0} \cup \modalized{\nec_n \psi(\top), r} \\
    &\subseteq \set{n} \cup \bigcup_{1 \leq j < k}\Big(\modalized{\phi_j,r} \cup \bigcup_{1 \leq j' < k} \modalized{\phi_j, q_{j'}}\Big) \cup \modalized{\delta'_i, q_0} \cup \modalized{\nec_n \psi(\top), r}\\
    &\subseteq \set{n} \cup \bigcup_{1 \leq j < k}\Big(\modalized{\phi_j,r} \cup \bigcup_{j' < k} \modalized{\phi_j, q_{j'}}\Big) \cup \modalized{\nec_n \psi(\top), r}\\
    &\subseteq\set{n} \cup \bigcup_{j < k}\Big(\modalized{\phi_j,r} \cup \bigcup_{j' < k} \modalized{\phi_j, q_{j'}}\Big).
  \end{align*}
  So we obtain the desired result.
\end{proof}

\begin{theorem}
  For any formula \(\phi(p)\) such that \(p\) is modalized in \(\phi\) there is a formula \(\delta\) such that
  \begin{enumerate}
    \item \(\voc(\delta) \subseteq \voc(\phi) \setminus \set{p}\);
    \item for any variable \(r\), \(\modalized{\delta, r} \subseteq \modalized{\phi,r} \cup \modalized{\phi, p}\); and
    \item \(\GLP \vdash \delta \leftrightarrow \phi(\delta)\).
  \end{enumerate}
\end{theorem}
\begin{proof}
  Let \(m_0 < \cdots < m_{n-1}\) be the indexes of the modalities under which there is an occurrence of \(p\) in \(\phi\), we proceed by induction on \(n\).
  We know that \(\phi(p) = \chi(\nec_{m_0} \psi_0(p), \ldots, \nec_{m_0} \psi_{k-1}(p), p)\) for some formula \(\chi(q_0,\ldots,q_{k-1}, p)\) without occurrences of \(p\) under \(\nec_{m_0}\) (so the \(\nec_{m_0} \psi_0(p), \ldots, \nec_{m_0} \psi_{k-1}(p)\) are the outermost \(\nec_{m_0}\)-formulas under which \(p\) occurs) where \(q_0,\ldots,q_{k-1}\) do not occur in \(\phi\).
  Notice that in \(\chi(q_0,\ldots,q_{k-1},p)\) we have that \(p\) is modalized and the indexes occurring in it are \(m_1 < \cdots < m_{n-1}\), so we can apply the induction hypothesis to it obtaining a formula \(\delta'(q_0,\ldots,q_{k-1})\) such that
  \begin{enumerate}
    \item \(\voc(\delta') \subseteq \voc(\phi) \setminus \set{p} \cup \set{q_0,\ldots,q_{k-1}}\);
    \item for any variable \(r\), \(\modalized{\delta',r} \subseteq \modalized{\chi,r} \cup \modalized{\chi,p}\); and
    \item \(\GLP \vdash \delta'(q_0,\ldots,q_{k-1}) \leftrightarrow \chi(q_0,\ldots,q_{k-1}, \delta'(q_0,\ldots,q_{k-1}))\).
  \end{enumerate}
  Define the formula \(\chi'(q_0,\ldots,q_{k-1}) := \chi(q_0,\ldots,q_{k-1}, \delta'(q_0,\ldots,q_{k-1}))\), then we have for any variable \(r\)
  \begin{align*}
    \modalized{\chi',r} &\subseteq \modalized{\chi,r} \cup \modalized{\chi,p} \cup \modalized{\delta',r}\\
    &\subseteq \modalized{\chi,r} \cup \modalized{\chi,p}.
  \end{align*}
  Consider the equation system \((q_i \leftrightarrow \nec_{m_0} \psi_i(\chi'))_{i < k}\), we have that for \(i < k\) and variable \(r\) we have
  \begin{align*}
    \modalized{\psi_i(\chi'), r}
    &\subseteq \modalized{\psi_i, r} \cup \modalized{\chi', r} \cup \modalized{\psi_i,p} \\
    &\subseteq \modalized{\psi_i, r} \cup \modalized{\psi_i,p} \cup \modalized{\chi, r} \cup \modalized{\chi,p}.
  \end{align*}
  Particularly, for any \(j < k\) we have that \(\modalized{\psi_i(\chi'), q_j} \subseteq \modalized{\psi_i, q_j} \cup \modalized{\psi_i,p} \cup \modalized{\chi, q_j} \cup \modalized{\chi,p}\).
  By definition we know that the modalities occurring in the \((\psi_i)_{i < k}\) and in \(\chi\)  over one of \(p, q_0,\ldots,q_{k-1}\) are among \(\set{m_0,\ldots,m_{n-1}}\), so \(\modalized{\psi_i(\chi'), q_j} \subseteq \set{m_0,\ldots,m_{n-1}}\) and since \(m_0\) is the smallest number in the set we can apply Lemma~\ref{simple-systems} solving \((q_i \leftrightarrow \nec_{m_0}(\psi_i(\chi')))_{i < k}\) obtaining formulas \(\gamma_0, \ldots, \gamma_{k-1}\) such that for \(i < k\)
  \begin{enumerate}
    \item \(\voc(\gamma_i) \subseteq (\voc(\phi) \setminus \set{p} \cup \set{q_0,\ldots,q_{k-1}}) \setminus \set{q_0,\ldots,q_{k-1}} \subseteq\voc(\phi) \setminus \set{p}\),
    \item for any variable \(r\) we have \(\modalized{\gamma_i,r} \subseteq \set{m_0} \cup \bigcup_{j < k} \Big(\modalized{\psi_j(\chi'),r} \cup \bigcup_{j' < k} \modalized{\psi_j(\chi'),q_{j'}}\Big)\).
    \item \(\GLP \vdash \gamma_i \leftrightarrow \nec_{m_0} \psi_i(\chi'(\gamma_0,\ldots,\gamma_{k-1}))\).
  \end{enumerate}
  To be more precise, for any variable \(r\) we have
  \begin{align*}
    \modalized{\gamma_i,r}
    &\subseteq \set{m_0} \cup \bigcup_{j < k} \Big(\modalized{\psi_j(\chi'),r} \cup \bigcup_{j' < k} \modalized{\psi_j(\chi'),q_{j'}}\Big) \\
    &= \set{m_0} \cup \bigcup_{j < k} \modalized{\psi_j(\chi'),r} \cup \bigcup_{j < k}\bigcup_{j' < k} \modalized{\psi_j(\chi'),q_{j'}} \\
    &\subseteq \set{m_0} \cup \modalized{\chi,r} \cup \modalized{\chi,p} \cup \bigcup_{j' < k} \modalized{\chi,q_{j'}}\;\cup\\
    &\hspace{.8cm} \bigcup_{j < k} \Big(\modalized{\psi_j,r} \cup \modalized{\psi_j,p} \cup \bigcup_{j' < k}\modalized{\psi_j,q_{j'}}\Big).
  \end{align*}
  
  Define \(\delta := \chi'(\gamma_0,\ldots,\gamma_{k-1})\), then in \(\GLP\) we have
  \begin{align*}
    \phi(\delta)
    &= \chi(\nec_{m_0} \psi_0(\delta), \ldots, \nec_{m_0}\psi_{k-1}(\delta), \delta) \\
    &= \chi(\nec_{m_0} \psi_0(\chi'(\gamma_0, \ldots, \gamma_{k-1})), \ldots, \nec_{m_0}\psi_{k-1}(\chi'(\gamma_0, \ldots, \gamma_{k-1})), \chi'(\gamma_0, \ldots, \gamma_{k-1})) \\
    &\leftrightarrow \chi(\gamma_0,\ldots,\gamma_{k-1}, \chi'(\gamma_0, \ldots, \gamma_{k-1}))\\
    &= \chi(\gamma_0,\ldots,\gamma_{k-1}, \chi(\gamma_0, \ldots, \gamma_{k-1}, \delta'(\gamma_0,\ldots,\gamma_{k-1})))\\
    &\leftrightarrow \chi(\gamma_0,\ldots,\gamma_{k-1}, \delta'(\gamma_0,\ldots,\gamma_{k-1})) = \chi'(\gamma_0,\ldots,\gamma_{k-1}) = \delta.
  \end{align*}
  Finally, let us check that for any variable \(r\), \(\modalized{\delta,r} \subseteq \modalized{\phi, r} \cup \modalized{\phi, p}\).
  We have the following
  \begin{align*}
    \modalized{\delta,r}
    &= \modalized{\chi'(\gamma_0,\ldots,\gamma_{k-1}),r}\\
    &\subseteq \modalized{\chi',r} \cup \bigcup_{j < k} \Big(\modalized{\gamma_j,r} \cup \modalized{\chi',q_j}\Big) \\
    &= \modalized{\chi',r} \cup \bigcup_{j < k} \modalized{\chi',q_j} \cup \bigcup_{j < k} \modalized{\gamma_j, r} \\
    &\subseteq \modalized{\chi, r} \cup \modalized{\chi,p} \cup \bigcup_{j < k} \modalized{\chi,q_j} \cup \bigcup_{j < k}\modalized{\gamma_j,r} \\
    &\subseteq \set{m_0} \cup \modalized{\chi, r} \cup \modalized{\chi,p} \cup \bigcup_{j < k} \modalized{\chi,q_j} \; \cup \\
    &\hspace{.8cm} \bigcup_{j < k}\Big(\modalized{\psi_j,r} \cup \modalized{\psi_j,p} \cup \bigcup_{j' < k} \modalized{\psi_j, q_{j'}}\Big).
  \end{align*}
  Additionally, we have the following.
  \begin{enumerate}
    \item \(m_0 \in \modalized{\phi,p}\) since \(p\) occurs under the scope of \(\nec_{m_0}\) in \(\phi\),
    \item \(\modalized{\chi,r} \subseteq \modalized{\phi,r}\) and \(\modalized{\psi_j,r} \subseteq \modalized{\phi,r}\) for \(j < k\) as \(\phi = \chi(\nec_{m_0} \psi_0, \ldots, \nec_{m_0} \psi_{k-1},p)\),
    \item \(\modalized{\chi,p} \subseteq \modalized{\phi,p}\) and \(\modalized{\psi_j,p} \subseteq \modalized{\phi,p}\) for \(j < k\) as \(\phi = \chi(\nec_{m_0} \psi_0, \ldots, \nec_{m_0} \psi_{k-1},p)\),
    \item \(\modalized{\chi,q_j} \subseteq \modalized{\phi,p}\) for \(j < k\) since we know that \(p\) occurs in each of the formulas \(\psi_0,\ldots,\psi_{k-1}\) and \(\phi = \chi(\nec_{m_0} \psi_0, \ldots, \nec_{m_0} \psi_{k-1},p)\), and
    \item \(\modalized{\psi_j,q_{j'}} = \varnothing\) for \(j, j' < k\) as \(q_{j'}\) does not occur in \(\phi\) so it does not occur in any of the \(\psi_j\)'s.
  \end{enumerate}
  Then we can conclude that \(\modalized{\delta,r} \subseteq \modalized{\phi,r} \cup \modalized{\phi,p}\), as desired.
\end{proof}

Note that in fact we have proven that any normal polymodal logic containing \((\Max)\), \((\Lax)\) and the formulas of Lemma~\ref{GLP-internalized-completeness} will have modalized fixpoints, this includes the sublogic \(\mathsf{M}\) of \(\GLP\)~\cite{Shamkanov2011}.

Once we have that the logic has fixpoints with respect to modalized variables, it is easy to extend the result to show that any modalized equation system has a solution (see~\cite{gls2026}).
We can conclude the desired result of the subsection.

\begin{corollary}
  In \(\GLP\) every modalized equation system has a solution.
\end{corollary}

\subsection{Non-wellfounded calculus}

Let us introduce a non-wellfounded calculus for \(\GLP\) that we will use to define the uniform interpolant. In Figure~\ref{fig:nw-GLP-rule} we can find the rule that we will need for the non-wellfounded sequent calculus of \(\GLP\).
We will follow the same conventions we used for the modal rule of \(\g{\GLP}\) to denote the weakening formulas, auxiliary formulas and principal formula.
Note that the essence of the non-wellfounded system is that the diagonal formula disappears, in the style of Shamkanov~\cite{Shamkanov2014}.\footnote{It is interesting to observe the following.
  For \(\GL\) the existence of a non-wellfounded calculus can be explained through the conversely well-founded condition of its Kripke frames (particularly in the proof of soundness).
  However, it is unnecessary to have a nice conversely well-founded Kripke semantics for this soundness to work as in \(\GLP\) the non-wellfounded proofs phenomenon works perfectly well. }

\begin{figure}
  \[
    \AxiomC{\(\set{\necd_i \Sigma_i}_{i \leq n} \Rightarrow \phi, \set{\nec_i \Theta_i}_{i < n}\)}
    \RightLabel{\(\modal[n]{\KTP}\)}
    \UnaryInfC{\(\set{\nec_i \Sigma_i}_{i \leq n}, \Gamma \Rightarrow \nec_n \phi, \set{\nec_i \Theta_i}_{i < n}, \Delta\)}
    \DisplayProof
  \]

  \caption{Modal rule for \(\n{\GLP}\)}
  \label{fig:nw-GLP-rule}
\end{figure}

\begin{definition}
  We define the local progress sequent calculus \(\n{\GLP}\) as the one given by the rules \((\ax)\), \((\botL)\), \((\botR)\), \((\toL)\), \((\toR)\) from Figure~\ref{fig:rules-gGLP} and the rules \((\modal[n]{\KTP})\) for \(n < \omega\) from Figure~\ref{fig:nw-GLP-rule}.
  Progress is only made at the premise of the \((\modal[n]{\KTP})\) rules.
\end{definition}
It still makes sense to talk about boolean proofs in the system \(\n{\GLP} + \cut\).
What is more, in \(\n{\GLP} + \cut\) the boolean fragments correspond to the fragments of the local progress structure, so the two possible meanings of locally cut free (i.e., with respect to the boolean structure or with respect to the local-progress structure) fully agree.

We will see that, as long as we limit the set of cut formulas to be finite, all the calculi \(\g{\GLP} + \cut\), \(\g{\GLP} + \icut\), \(\n{\GLP} + \cut\) and \(\n{\GLP} + \icut\) agree on provable sequents.
For that purpose we are going to define two translations, from wellfounded proofs to non-wellfounded proofs and back.
We start with a lemma that will be useful for the first translation.

\begin{lemma}
  L\"ob's rule
  \[
    \AxiomC{\(\set{\necd_i \Sigma_i}_{i \leq n}, \nec_n \phi \Rightarrow \phi, \set{\nec_i \Theta_i}_{i < n}\)}
    \RightLabel{\(\lob[n]{}\)}
    \UnaryInfC{\(\set{\necd_i \Sigma_i}_{i \leq n} \Rightarrow \phi, \set{\nec_i \Theta_i}_{i < n}\)}
    \DisplayProof
  \]
  is admissible in \(\g{\GLP} + \icut\).
  In addition, we can make \(\lob[n]{}\) preserve booleanity.
\end{lemma}
\begin{proof}
  Assume \(\pi \vdash \set{\necd_i \Sigma_i}_{i \leq n}, \nec_n \phi \Rightarrow \phi, \set{\nec_i \Theta_i}_{i < n}\), then we have the following proof in \(\g{\GLP} + \cut\).
  \[
    \AxiomC{\(\pi\)}
    \noLine
    \UnaryInfC{\(\set{\necd_i \Sigma_i}_{i \leq n}, \nec_n \phi \Rightarrow \phi, \set{\nec_i \Theta_i}_{i < n}\)}
    \RightLabel{\(\modal[n]{\GLP}\)}
    \UnaryInfC{\(\set{\necd_i \Sigma_i}_{i \leq n}\Rightarrow \necd_n \phi, \set{\nec_i \Theta_i}_{i < n}\)}
    \AxiomC{\(\pi\)}
    \noLine
    \UnaryInfC{\(\set{\necd_i \Sigma_i}_{i \leq n}, \nec_n \phi \Rightarrow \phi, \set{\nec_i \Theta_i}_{i < n}\)}
    \RightLabel{\(\cut\)}
    \BinaryInfC{\(\set{\necd_i \Sigma_i}_{i \leq n}\Rightarrow \phi, \set{\nec_i \Theta_i}_{i < n}\)}
    \DisplayProof
  \]
  The desired proof is obtained since any provable sequent in \(\g{\GLP} + \cut\) has an irreducible proof by Corollary~\ref{irreducibility-gGLP}, and the preservation of booleanity holds because any irreducible proof can be transformed into a boolean irreducible proof by Theorem~\ref{proof-to-boolean}.
\end{proof}

With L\"ob's rule at hand we are ready to define the translation from wellfounded proofs to non-wellfounded.

\begin{lemma}
  For any sequent \(S\) we have that \(\g{\GLP} + \icut \vdash S\) implies \(\n{\GLP} + \icut \vdash S\).
  Additionally, this transformation preserves booleanity.
\end{lemma}
\begin{proof}
  We define a function \(\alpha\) from proofs in \(\g{\GLP} + \icut\) into preproofs in \(\n{\GLP} + \icut\) corecursively as follows.
  We proceed by cases on the last rule \(R\) of the proof in \(\g{\GLP} + \icut\), if \(R\) is one of \((\ax)\), \((\botL)\), \((\botR)\), \((\toL)\), \((\toR)\) or \((\icut)\) it just commutes with the rule.
  If \(R = (\modal[n]{\GLP})\) then \(\pi\) is of shape
  \[
    \AxiomC{\(\pi_0\)}
    \noLine
    \UnaryInfC{\(\set{\necd_i \Sigma_i}_{i \leq n}, \nec_n \phi \Rightarrow \phi, \set{\nec_i \Theta_i}_{i < n}\)}
    \RightLabel{\(\modal[n]{\GLP}\)}
    \UnaryInfC{\(\set{\nec_i \Sigma_i}_{i \leq n}, \Gamma \Rightarrow \nec_n \phi, \set{\nec_i \Theta_i}_{i < n}, \Delta\)}
    \DisplayProof
  \]
  we define \(\alpha(\pi)\) as
  \[
    \AxiomC{\(\alpha(\lob[n]{}(\pi_0))\)}
    \noLine
    \UnaryInfC{\(\set{\necd_i \Sigma_i}_{i \leq n} \Rightarrow \phi, \set{\nec_i \Theta_i}_{i < n}\)}
    \RightLabel{\(\modal[n]{\KTP}\)}
    \UnaryInfC{\(\set{\nec_i \Sigma_i}_{i \leq n}, \Gamma \Rightarrow \nec_n \phi, \set{\nec_i \Theta_i}_{i < n}, \Delta\)}
    \DisplayProof
  \]
  To note that \(\alpha(\pi)\) is always a proof and not only a preproof it suffices to note that in the cases where \(R\) is one of \((\ax)\), \((\botL)\), \((\botR)\), \((\toL)\), \((\toR)\) or \((\icut)\) the input decreases the height of its main boolean fragment and if \(R\) is \((\modal[n]{\GLP})\) then \(\alpha(\pi)\) makes progress.
  The preservation of booleanity follows straightforwardly from the definition of \(\alpha\), as applying L\"ob's rule preserves booleanity.
\end{proof}

The opposite translation is defined via recursion, exploiting a subformula property if we can control the possible cut formulas.

\begin{lemma}\label{GLP-nwf-to-wf}
  Assume \(\pi \vdash \Gamma \Rightarrow \Delta\) in \(\n{\GLP} + \cut\) such that all the cut formulas of \(\pi\) belong to a finite set \(\Xi\).
  Let all the formulas in \(\Gamma,\Delta,\Xi\) belong to \(\mathcal{L}_{< l}\), then for any sequence of finite sets \((\Lambda_i)_{i < l}\) we have that \(\g{\GLP} + \cut \vdash \set{\nec_i\Lambda_i}_{i < l}, \Gamma \Rightarrow \Delta\).
\end{lemma}
\begin{proof}
  We prove that for any proof \(\pi \vdash \Gamma \Rightarrow \Delta\) in \(\n{\GLP} + \cut\) with cut formulas in the finite set \(\Xi\) and any sequence \((\Lambda_i)_{i < l}\) of sets of formulas, \(\g{\GLP} + \cut \vdash \set{\nec_i \Lambda_i}_{i < l},\Gamma \Rightarrow \Delta\).
  We proceed by induction on the measure
  \[
    \sum_{i < l}\left( \omega^{l - i}|\sub(\Gamma,\Delta,\Xi) \setminus \Lambda_i|\right) + \lhg(\pi)
  \]
  and cases on the last rule \(R\) of \(\pi\).
  The cases when \(R\) is one of \((\ax)\), \((\botL)\), \((\botR)\), \((\toL)\), \((\toR)\) follow by applying the induction hypothesis (the \(\omega^{l}, \ldots, \omega\)-coefficients do not increase and the \(\omega^0\)-coefficient strictly decreases) to the immediate subproofs of \(\pi\) and reapplying the rule \(R\).
  If \(R = (\cut)\) we have that \(\pi\) is of shape
  \[
    \AxiomC{\(\pi_0\)}
    \noLine
    \UnaryInfC{\(\Gamma \Rightarrow \Delta, \chi\)}
    \AxiomC{\(\pi_1\)}
    \noLine
    \UnaryInfC{\(\chi, \Gamma \Rightarrow \Delta\)}
    \RightLabel{\(\cut\)}
    \BinaryInfC{\(\Gamma \Rightarrow \Delta\)}
    \DisplayProof
  \]
  where \(\chi \in \Xi\).
  Since \(\chi \in \Xi\) we have that \(\sub(\Gamma,\Delta,\chi,\Xi) = \sub(\Gamma,\Delta,\Xi)\) and then we can apply the inductive hypothesis to \(\pi_0,\pi_1\) with the sequence \((\Lambda_i)_{i < l}\) (the \(\omega^{l}, \ldots, \omega\)-coefficients do not increase and the \(\omega^0\)-coefficient strictly decreases) to obtain proofs \(\tau_0 \vdash \set{\nec_i \Lambda_i}_{i < l}, \Gamma \Rightarrow \Delta, \chi\) and \(\tau_1 \vdash \set{\nec_i \Lambda_i}_{i < l}, \chi, \Gamma \Rightarrow \Delta\) in \(\g{\GLP} + \cut\).
  The desired proof is
  \[
    \AxiomC{\(\tau_0\)}
    \noLine
    \UnaryInfC{\(\set{\nec_i \Lambda_i}_{i < l}, \Gamma \Rightarrow \Delta, \chi\)}
    \AxiomC{\(\tau_1\)}
    \noLine
    \UnaryInfC{\(\set{\nec_i \Lambda_i}_{i < l}, \chi, \Gamma \Rightarrow \Delta\)}
    \RightLabel{\(\cut\)}
    \BinaryInfC{\(\set{\nec_i \Lambda_i}_{i < l}, \Gamma \Rightarrow \Delta\)}
    \DisplayProof
  \]

  Finally, assume that \(R\) is \((\modal[n]{\KTP})\) for some \(n < l\).
  We have that \(\pi\) is of shape
  \[
    \AxiomC{\(\pi_0\)}
    \noLine
    \UnaryInfC{\(\set{\necd_i \Sigma_i}_{i \leq n} \Rightarrow \phi, \set{\nec_i \Theta_i}_{i < n}\)}
    \RightLabel{\(\modal[n]{\KTP}\)}
    \UnaryInfC{\(\set{\nec_i \Sigma_i}_{i \leq n}, \Gamma' \Rightarrow \nec_n \phi, \set{\nec_i \Theta_i}_{i < n}, \Delta'\)}
    \DisplayProof
  \]
  There are two cases, if \(\phi \in \Lambda_n\) then the desired proof is obtained simply by \((\Ax)\).
  Otherwise, assume that \(\phi \not \in \Lambda_n\), we want to apply the induction hypothesis to \(\pi_0\) with the sequence \((\Lambda_0,\ldots, \Lambda_{n-1}, \Lambda_n \cup \set{\phi}, \varnothing, \ldots, \varnothing)\).
  First, note that thanks to the subformula property of the modal rule we have that the \(\omega^l, \ldots, \omega^{l - n + 1}\)-coefficients of the measure do not increase, all we need to show is that the \(\omega^{l-n}\)-coefficient strictly decreases.
  This follows from the fact that \(\phi\) is a subformula of the sequent at the premise and \(\phi \not \in \Lambda_n\), so we obtain a proof \(\tau_0 \vdash \set{\nec_i \Lambda_i}_{i \leq n}, \nec_n \phi, \set{\necd_i \Sigma_i}_{i \leq n} \Rightarrow \phi, \set{\nec_i \Theta_i}_{i < n}\).
  The desired proof is then
  \[
    \AxiomC{\(\wk(\tau_0)\)}
    \noLine
    \UnaryInfC{\(\set{\necd_i \Lambda_i}_{i \leq n}, \set{\necd_i \Sigma_i}_{i \leq n}, \nec_n \phi \Rightarrow \phi, \set{\nec_i \Theta_i}_{i < n}\)}
    \RightLabel{\(\modal[n]{\GLP}\)}
    \UnaryInfC{\(\set{\nec_i \Lambda_i}_{i < l}, \set{\nec_i \Sigma_i}_{i \leq n}, \Gamma' \Rightarrow \nec_n \phi, \set{\nec_i \Theta_i}_{i < n}, \Delta'\)}
    \DisplayProof
  \]
\end{proof}

\begin{corollary}
  For any sequent \(S\) we have
  \[
    \g{\GLP} + \cut \vdash S \;\; \text{iff}\;\;
    \g{\GLP} + \icut \vdash S \;\; \text{iff}\;\; 
    \n{\GLP} + \icut \vdash S \;\; \text{iff}\;\;
    \n{\GLP} + \cut \vdash S \text{ (with fin.\ many cut formulas)}.
  \]
  And all of them are equivalent to \(\GLP \vdash S^\flat\).
\end{corollary}

\subsection{Definition of interpolant}
As promised the definition of the interpolant will be based on a kind of proof search.
This kind of proof search will be called interpolation templates, and the idea is that an interpolation template for \(S\) encodes all possible ways \(S\) can be transformed during a proof of an extension of \(S\) in \(\n{\GLP} + \icut\).
We want to emphasize this last point, the proof search is not for the sequent \(S\), but for how the sequent \(S\) will evolve in a proof of any of its extensions.
This makes repetitions impossible to avoid, particularly due to axiom (4).
The main reason we introduce the non-wellfounded calculus \(\n{\GLP} + \icut\) is to be able to end the proof search when there is a repetition, an alternative introducing a different behaviour once a repetition arises can be seen in~\cite{Bilkova2016, iSL-uip}.
The authors believe that factoring the construction into doing the proof search and then solving an equational system is conceptually simpler to understand, so we proceed with this approach.

\begin{definition}
  Consider the local progress sequent calculus given by the rules
  \[
    \AxiomC{\(\)}
    \RightLabel{\(\mathrm{Emp}\)}
    \UnaryInfC{\( {\Rightarrow}\)}
    \DisplayProof
    \qquad
    \AxiomC{\(\)}
    \RightLabel{\(\ax\)}
    \UnaryInfC{\(p, \Gamma \Rightarrow p, \Delta\)}
    \DisplayProof
    \qquad
    \AxiomC{\(\)}
    \RightLabel{\(\botL\)}
    \UnaryInfC{\(\bot, \Gamma \Rightarrow \Delta\)}
    \DisplayProof
  \]

  \[
    \AxiomC{\((\Gamma_i \Rightarrow \Delta_i)_{i < k}\)}
    \RightLabel{\(\sat\)}
    \UnaryInfC{\(\Gamma \Rightarrow \Delta\)}
    \DisplayProof
  \]
  where \(\sat(\Gamma^s \Rightarrow \Delta^s) = \set{\Gamma_i \Rightarrow \Delta_i}_{i < k}\) and the conclusion is not a saturated set-sequent, and
  \[
    \AxiomC{\(\left(\set{\necd_i \Sigma_i}_{i \leq n} \Rightarrow \set{\nec_i \Theta_i}_{i < n}\right)_{n \leq l}\)}
    \AxiomC{\(\left(\set{\necd_i \Sigma_i}_{i \leq n} \Rightarrow \phi, \set{\nec_i \Theta_i}_{i < n}\right)_{n < l, \phi \in \Theta_n}\)}
    \RightLabel{\(\modal[+]{\KTP}\)}
    \BinaryInfC{\(\set{\nec_i \Sigma_i}_{i < l}, \Gamma \Rightarrow \set{\nec_i \Theta_i}_{i < l}, \Delta\)}
    \DisplayProof
  \]
  where the sequent at the conclusion is a non-axiomatic saturated set-sequent, \(\Sigma_l = \varnothing\) and \(\Gamma,\Delta\) do not contain \(\nec\)-formulas.

  Progress only occurs at the premises of \((\modal[+]{\KTP})\).\footnote{Note that in this sequent calculus the rule \(\sat\) needs to be used at the whole sequent.}
  If \(S\) is a sequent, an \emph{interpolation template for \(S\)} is a cyclic proof in this calculus of \(S\).
\end{definition}

\begin{lemma}
  Every sequent has an interpolation template.
\end{lemma}
\begin{proof}
  Given a sequent \(S\) we follow the following procedure to construct an interpolation template for \(S\):
  \begin{enumerate}
    \item If \(S\) is the empty sequent or an axiomatic sequent, just use the rule \((\emp)\), or the rules \((\ax)\), \((\botL)\) respectively.
    \item Otherwise, if \(S\) is a premise of \((\modal[+]{\KTP})\) and it already appears in the branch from the root of the tree, then close it with \((\rep)\) pointing to the repetition below.
    \item Otherwise, if \(S\) is not a saturated set-sequent apply \((\mathrm{Sat})\) and continue the construction with each of the premises.
    \item Otherwise, apply \((\modal[+]{\KTP})\) and continue the construction with each of the premises.
  \end{enumerate}
  Note that one step is always applicable, as if we arrive at the last step we will have that the sequent \(S\) is a non-axiomatic saturated set-sequent.
  Also, any repetition we find will fulfill the soundness condition, as we only apply the \((\rep)\) in case we are in a premise of the progressing rule.
  It remains to show that the tree with backedges that we generate is finite, but this follows from the observation that the set of possible sequents occurring in the construction is finite as then \((\rep)\) will close any potentially infinite branch before it is produced.
  
  The finiteness of the set of sequents occurring in the construction is obtained from the subformula property and because every application of \(\sat\) yields set-sequents, so the set of possible premises of \(\sat\) is finite, let us denote \(\Lambda\).
  Then, all possible sequents are those of \(\Lambda\) plus the premises of maximal instances of the modal rule whose conclusion belongs to \(\Lambda\), which is again a finite set since for any sequent there are only finitely many instances of the modal rule which can have it as conclusion.
\end{proof}

For the rest of this section (so for the current subsection and the next one) fix an arbitrary vocabulary \(V\), our objective will be to show that any formula \(\phi\) has a uniform interpolant in \(V\).

\begin{convention*}
  We fix an arbitrary vocabulary \(V\).
\end{convention*}

We use the tree structure of the interpolation templates to provide a preinterpolant for each node of the interpolation template.
The preinterpolant is just one solution of a modal equational system away from the interpolant.

\begin{definition}[Preinterpolant]
  Let \(T\) be an interpolation template and \(w\) a node of \(T\), let us denote the sequent at \(w\) as \(\Gamma_w \Rightarrow \Delta_w\).
  For each node \(w\), we will annotate each of the sequents of \(T\) with a formula \(\kappa_w\) called \emph{the preinterpolant at \(w\)}, denoted as \(\kappa_w : \Gamma_w \Rightarrow \Delta_w\).
  We proceed by induction on the tree structure of \(T\).
  If \(w\) is a repeat node of shape
  \[
    \AxiomC{\(\)}
    \RightLabel{\(\mathrm{Rep}\)}
    \UnaryInfC{\(\Gamma \Rightarrow \Delta\)}
    \DisplayProof
  \]
  then \(\kappa_w\) will be a fresh propositional variable \(x_w\).
  This variable shall not appear in any formula of \(T\) and for repeat nodes \(w,v\) such that \(w \neq v\) we must have that \(x_w \neq x_v\).
  In case \(w\) is not a repeat node, we proceed by cases on the rule at \(w\).
  We give the construction as follows\footnote{Note that the preinterpolant at the conclusion is defined from the preinterpolant at the premises.},
  \[
    \AxiomC{\(\)}
    \RightLabel{\(\mathrm{Emp}\)}
    \UnaryInfC{\(\top : {\Rightarrow}\)}
    \DisplayProof
    \qquad
    \AxiomC{\(\)}
    \RightLabel{\(\ax\)}
    \UnaryInfC{\(\bot : p, \Gamma \Rightarrow p, \Delta\)}
    \DisplayProof
    \qquad
    \AxiomC{\(\)}
    \RightLabel{\(\botL\)}
    \UnaryInfC{\(\bot : \bot, \Gamma \Rightarrow \Delta\)}
    \DisplayProof
  \]

  \[
    \AxiomC{\((\kappa_i : \Gamma_i \Rightarrow \Delta_i)\)}
    \RightLabel{\(\sat\)}
    \UnaryInfC{\(\bigvee_{i < k} \kappa_i : \Gamma \Rightarrow \Delta\)}
    \DisplayProof
  \]
  where \(\sat(\Gamma^s \Rightarrow \Delta^s) = \set{\Gamma_i \Rightarrow \Delta_i}_{i < k}\), and
  \[
    \AxiomC{\(\big(\kappa_{n} : \set{\necd_i \Sigma_i}_{i \leq n} \Rightarrow \set{\nec_i \Theta_i}_{i < n}\big)_{n \leq l}\)}
    \AxiomC{\(\big(\kappa_{n, \phi} : \set{\necd_i \Sigma_i}_{i \leq n} \Rightarrow \phi, \set{\nec_i \Theta_i}_{i < n}\big)_{n < l, \phi \in \Theta_n}\)}
    \RightLabel{\(\modal[+]{\KTP}\)}
    \BinaryInfC{\(\kappa : \set{\nec_i \Sigma_i}_{i < l}, \Gamma \Rightarrow \set{\nec_i \Theta_i}_{i < l}, \Delta\)}
    \DisplayProof
  \]
  where
  \[
    \kappa := \nec_l \kappa_{l} \wedge \bigwedge_{n < l}\left(\nec_n \kappa_{n} \wedge \bigwedge_{\phi \in\Theta_n}\pos_n \kappa_{n, \phi}\right)
    \wedge \bigwedge \left(\Gamma \cap V\right) \wedge \bigwedge \neg \left(\Delta \cap V\right),
  \]
\end{definition}

Let \(T\) be an interpolation template, we define the equational system attached to \(T\).
For each \(i \in \mathbb{N}\) let \(\set{w_0,\ldots,w_{k-1}}\) be an arbitrary enumeration of the set \(\rep(T)\).
Then the \emph{equational system of \(T\)}, denoted \(\mathcal{E}_T\), as \((x_{w_i} \leftrightarrow \kappa_{w_i^\circ})_{i < k}\).

\begin{lemma}
  Let \(T\) be an interpolation template, then \(\mathcal{E}_T\) is a modalized equational system.
  As a corollary, \(\mathcal{E}_T\) always has a solution in \(\GLP\).
\end{lemma}
\begin{proof}
  The following will be enough: for any node \(w\) and leaf \(v\) if \(w \neq v\) then \(x_v\) is modalized in \(\kappa_w\).
  This is true thanks to two observations:
  \begin{enumerate}
    \item If \(w \not\leq v\), i.e., if \(w\) is not below \(v\) it is easy to see that \(x_v\) does not occur in \(\kappa_w\), and then \(x_v\) is trivially modalized in \(\kappa_w\).
    \item If \(w \leq v\) since \(w \neq v\) we have that \(w < v\).
    But, as \(v\) is a premise of \((\modal[+]{\KTP})\) it is easy to see that \(x_v\) is modalized in the preinterpolant of the node immediately below \(v\), by definition.
    Then it is easy to prove that \(x_v\) is modalized in the preinterpolants of all the nodes below it, particularly in \(\kappa_w\).
   \end{enumerate}
   So we conclude the desired result.
\end{proof}

We have all the necessary tools to define the interpolant.

\begin{definition}
  Given an interpolation template \(T\) we define the \emph{interpolant of \(T\)}, denoted \(\iota_T\), is the formula obtained by applying the substitution solving \(\mathcal{E}_T\) to the preinterpolant at the root of \(T\).
\end{definition}

We call it \emph{the} interpolant of \(T\) since it will be unique up to logical equivalence, but note that the exact formula depends on the solution to \(\mathcal{E}_T\) we use.
Note that from the definition it is clear that \(\voc(\iota_T) \subseteq V\) as for each preinterpolant \(\kappa\) we have that \(\voc(\kappa) \subseteq V \cup \set{x_w \mid w \in \rep(T)}\).

\subsection{Verification of interpolant}

For the verification of the interpolant we need some good structural properties of \(\n{\GLP} + \cut\).

\begin{lemma}\label{structural-properties-nwf}
  The following hold.
  \begin{enumerate}
  \item \((\wk)\) is admissible in \(\n{\GLP} + \cut\) preserving local height, irreducibility, local cut-freeness and booleanity.
  \item \((\botR)\) and \((\toR)\) are invertible in \(\n{\GLP} + \cut\) preserving local height, irreducibility, local cut-freeness and booleanity.
  \item \((\toL)\) is invertible in \(\n{\GLP} + \cut\) preserving local height, local cut-freeness and booleanity.
  Additionally, it preserves irreducibility in the class of locally cut free proofs.
  \item \((\ctr)\) is admissible in \(\n{\GLP} + \cut\) preserving local height, local cut-freeness and booleanity.
  Additionally, it preserves irreducibility in the class of boolean proofs.
  \item \((\wk)\) is eliminable in \(\n{\GLP} + \cut\) preserving the set of cut formulas.
  \item \((\ctr)\) is derivable in \(\n{\GLP} + \cut\).
  Additionally, the only cut formula is the contracted formula.
  \end{enumerate}
\end{lemma}
\begin{proof}
  The proof of these facts can be found in Appendix~\ref{sec:definition-of-auxilary-functions-nwf}.
\end{proof}

We will need to use the calculus \(\n{\GLP} + \cut + \wk + \ctr\) with finitely many cut formulas, so let us show that it is in fact equivalent to all the previous calculi for \(\GLP\) introduced in the paper.

\begin{lemma}
  \label{getting-rid-of-wk-and-ctr}
  If \(\Gamma \Rightarrow \Delta\) is provable in \(\n{\GLP} + \cut + \wk + \ctr\) with finitely many cut formulas, then it is provable in \(\g{\GLP} + \cut\).
\end{lemma}
\begin{proof}
  Let \(\pi \vdash \Gamma \Rightarrow \Delta\) in \(\n{\GLP} + \cut + \wk + \ctr\) and \(\Xi\) be the finite set of cut formulas in \(\pi\).
  It is easy to show that all the formulas occurring in \(\pi\) belong to the finite set \(\sub(\Gamma,\Delta,\Xi)\).
  \((\ctr)\) is derivable using \((\cut)\) replacing the contracting formulas by cut formulas, so we can easily obtain a proof in \(\n{\GLP} + \cut + \wk\) with cut formulas in the finite set \(\sub(\Gamma,\Delta,\Xi)\).
  Since \(\wk\) is eliminable in \(\n{\GLP} + \cut\) preserving the set of cut formulas by Lemma~\ref{structural-properties-nwf}, we can eliminate \(\wk\) from the proof and use Lemma~\ref{GLP-nwf-to-wf} to obtain the desired proof.
\end{proof}

In order to show that \(\iota_T\) is the interpolant we will need the following two lemmas.
Note that while being quite lengthy and technical they only use that the interpolation template carries all the possible ways the sequent can be used inside a proof to generate the desired proofs.

\begin{lemma}
  Let \(T\) be an interpolation template of \(\Gamma \Rightarrow \Delta\).
  Then \(\g{\GLP} + \cut \vdash \Gamma \Rightarrow \Delta, \iota_T\).
\end{lemma}
\begin{proof}
  Given a node \(w\) of \(T\) we denote the sequent at \(w\) as \(\Gamma_w \Rightarrow \Delta_w\), the preinterpolant of \(T\) at \(w\) as \(\kappa_w\) and assume \((\cdot)^*\) is the solution of \(\mathcal{E}_T\).
  We define a function \(\alpha\) such that if \(w\) is a node of \(T\) then \(\alpha(w)\) is a preproof in \(\n{\GLP} + \cut + \wk + \ctr\) of \(\Gamma_w \Rightarrow \Delta_w, \kappa^*_w\) with cut formulas in the finite set \(\sub(\Gamma,\Delta,\set{\kappa^*_{w} \mid w \text{ node of } T})\).
  Then we will show that \(\alpha(w)\) is in fact a proof in \(\n{\GLP} + \cut + \wk + \ctr\) and by Lemma~\ref{getting-rid-of-wk-and-ctr} we obtain the desired proof.

  We proceed to define \(\alpha\) by corecursion and cases.
  First, assume \(w \in \rep(T)\) then \(w^\circ\) has the same sequent as \(w\) and \(\kappa_w = x_w\).
  Also, since \((\cdot)^*\) is the solution of \(\mathcal{E}_T\) we have that \(\GLP \vdash x^*_w \leftrightarrow \kappa^*_{w^\circ}\).
  Then we define \(\alpha\) as
  \[
    \AxiomC{\(\)}
    \RightLabel{\(\rep\)}
    \UnaryInfC{\(\Gamma_w \Rightarrow \Delta_w\)}
    \DisplayProof
    \quad
    \overset{\alpha}{\longmapsto}
    \quad
    \AxiomC{\(\alpha(w^\circ)\)}
    \noLine
    \UnaryInfC{\(\Gamma_w \Rightarrow \Delta_w, \kappa^*_{w^\circ}\)}
    \RightLabel{\(\wk\)}
    \UnaryInfC{\(\Gamma_w \Rightarrow \Delta_w, x^*_w, \kappa^*_{w^\circ}\)}
    \AxiomC{\(\tau\)}
    \noLine
    \UnaryInfC{\(\kappa^*_{w^\circ}, \Gamma_w \Rightarrow \Delta_w, x^*_w\)}
    \RightLabel{\(\cut\)}
    \BinaryInfC{\(\Gamma_w \Rightarrow \Delta_w, x^*_w\)}
    \DisplayProof
  \]
  where the proof \(\tau\) exists in \(\n{\GLP} + \icut\) since \(\GLP \vdash x^*_w \leftrightarrow \kappa^*_{w^\circ}\).

  Now assume \(w\) is not a repetition node and let \(R\) be the rule at \(w\).
  Below there are the definitions when \(R\) is \((\emp)\), \((\ax)\), \((\botL)\) or \((\sat)\).
  \[
    \AxiomC{}
    \RightLabel{\(\emp\)}
    \UnaryInfC{\(\top : {\Rightarrow}\)}
    \DisplayProof
    \quad
    \overset{\alpha}{\longmapsto}
    \quad
    \AxiomC{}
    \RightLabel{\(\botL\)}
    \UnaryInfC{\(\bot\Rightarrow \bot\)}
    \RightLabel{\(\toR\)}
    \UnaryInfC{\(\Rightarrow \top\)}
    \DisplayProof
  \]

  \[
    \AxiomC{}
    \RightLabel{\(\ax\)}
    \UnaryInfC{\(\bot : p, \Gamma'_w \Rightarrow p, \Delta'_w\)}
    \DisplayProof
    \quad
    \overset{\alpha}{\longmapsto}
    \quad
    \AxiomC{}
    \RightLabel{\(\ax\)}
    \UnaryInfC{\(p, \Gamma'_w \Rightarrow p, \Delta'_w, \bot\)}
    \DisplayProof
  \]

  \[
    \AxiomC{}
    \RightLabel{\(\botL\)}
    \UnaryInfC{\(\bot : \bot, \Gamma'_w \Rightarrow \Delta_w\)}
    \DisplayProof
    \quad
    \overset{\alpha}{\longmapsto}
    \quad
    \AxiomC{}
    \RightLabel{\(\botL\)}
    \UnaryInfC{\(\bot, \Gamma'_w \Rightarrow \Delta_w, \bot\)}
    \DisplayProof
  \]

  \[
    \AxiomC{\(\ldots\)}
    \AxiomC{\(w_i\)}
    \noLine
    \UnaryInfC{\(\kappa_{w_i} : \Gamma_{w_i} \Rightarrow \Delta_{w_i}\)}
    \AxiomC{\(\ldots\)}
    \RightLabel{\(\sat\)}
    \TrinaryInfC{\(\bigvee_{i < k} \kappa_{w_i} : \Gamma_w \Rightarrow \Delta_w\)}
    \DisplayProof
    \quad
    \overset{\alpha}{\longmapsto}
    \quad
    \AxiomC{\(\ldots\)}
    \AxiomC{\(\alpha(w_i)\)}
    \noLine
    \UnaryInfC{\(\Gamma_{w_i} \Rightarrow \Delta_{w_i}, \kappa^*_{w_i}\)}
    \doubleLine
    \RightLabel{\(\wk + \veeR\)}
    \UnaryInfC{\(\Gamma_{w_i} \Rightarrow \Delta_{w_i}, \bigvee_{i < k}\kappa^*_{w_i}\)}
    \AxiomC{\(\ldots\)}
    \RightLabel{\(\sat\)}
    \TrinaryInfC{\(\Gamma_w \Rightarrow \Delta_w, \bigvee_{i < k} \kappa^*_{w_i}\)}
    \DisplayProof
  \]
  where \(w_0,\ldots,w_{k-1}\) are the children of \(w\) so \(\sat(\Gamma^s_w \Rightarrow \Delta^s_w) = \set{\Gamma_{w_i} \Rightarrow \Delta_{w_i}}_{i < k}\).

  Finally, let us define \(\alpha(w)\) when \(R = (\modal[+]{\KTP})\).
  Then \(w\) is of shape
  \[
    \AxiomC{\(\left(\begin{matrix} w_n \\ \kappa_n : \set{\necd_i \Sigma_i}_{i \leq n} \Rightarrow \set{\nec_i \Theta_i}_{i < n} \end{matrix}\right)_{n \leq l}\)}
    \AxiomC{\(\left(\begin{matrix} w_{n, \phi} \\ \kappa_{n, \phi} : \set{\necd_i \Sigma_i}_{i \leq n} \Rightarrow \phi, \set{\nec_i \Theta_i}_{i < n} \end{matrix}\right)_{n < l, \phi \in \Theta_n}\)}
    \RightLabel{\(\modal[+]{\KTP}\)}
    \BinaryInfC{\(\kappa : \set{\nec_i \Sigma_i}_{i < l}, \Gamma'_w \Rightarrow \set{\nec_i \Theta_i}_{i < l}, \Delta'_w\)}
    \DisplayProof
  \]
  where the conclusion is saturated, \(\Gamma'_w, \Delta'_w\) do not have any \(\nec\)-formula and
  \[
    \kappa := \nec_l \kappa_l \wedge \bigwedge_{n < l}\left(\nec_n \kappa_n \wedge \bigwedge_{\phi \in \Theta_n} \pos_n \kappa_{n, \phi}\right) \wedge \bigwedge (\Gamma \cap V) \wedge \bigwedge \neg(\Delta \cap V).
  \]
  Since \(\kappa^*_w\) is a conjunction of formulas it suffices to construct a preproof for each conjunct and join them with \((\wedgeR)\).
  \begin{itemize}
    \item Preproof for \(\nec_n \kappa_n\) for \(n \leq l\).
    The desired proof is
    \[
      \AxiomC{\(\alpha(w_n)\)}
      \noLine
      \UnaryInfC{\(\set{\necd_i \Sigma_i}_{i \leq n} \Rightarrow \kappa^*_n, \set{\nec_i \Theta_i}_{i < n}\)}
      \RightLabel{\(\modal[n]{\KTP}\)}
      \UnaryInfC{\(\set{\nec_i \Sigma_i}_{i < l}, \Gamma'_w \Rightarrow \nec_n \kappa^*_n, \set{\nec_i \Theta_i}_{i < l}, \Delta'_w\)}
      \DisplayProof
    \]
    \item Preproof for \(\pos_n \kappa_{n, \phi}\) for \(n < l\) and \(\phi \in \Theta_n\).
    The desired proof is
    \[
      \AxiomC{\(\alpha(w_{n, \phi})\)}
      \noLine
      \UnaryInfC{\(\set{\necd_i \Sigma_i}_{i \leq n} \Rightarrow \kappa^*_{n, \phi}, \phi, \set{\nec_i \Theta_i}_{i < n}\)}
      \UnaryInfC{\(\neg \kappa^*_{n, \phi},\set{\necd_i \Sigma_i}_{i \leq n} \Rightarrow  \phi, \set{\nec_i \Theta_i}_{i < n}\)}
      \RightLabel{\(\wk\)}
      \UnaryInfC{\(\necd_n \neg \kappa^*_{n, \phi},\set{\necd_i \Sigma_i}_{i \leq n} \Rightarrow  \phi, \set{\nec_i \Theta_i}_{i < n}\)}
      \RightLabel{\(\modal[n]{\KTP}\)}
      \UnaryInfC{\(\nec_n \neg \kappa^*_{n, \phi}, \set{\nec_i \Sigma_i}_{i < l}, \Gamma'_w \Rightarrow \set{\nec_i \Theta_i}_{i < l}, \Delta'_w\)}
      \RightLabel{\(\negR\)}
      \UnaryInfC{\(\set{\nec_i \Sigma_i}_{i < l}, \Gamma'_w \Rightarrow \set{\nec_i \Theta_i}_{i < l}, \Delta'_w, \pos_n \kappa^*_{n, \phi}\)}
      \DisplayProof
    \]
    \item Preproof for \(p \in \Gamma'_w \cap V\) and for \(\neg q\) where \(q \in \Delta'_w \cap V\).
    The desired preproofs, respectively, are
    \[
      \AxiomC{}
      \RightLabel{\(\ax\)}
      \UnaryInfC{\(\set{\nec_i \Sigma_i}_{i < l}, \Gamma'_w \Rightarrow \set{\nec_i \Theta_i}_{i < l}, \Delta'_w, p\)}
      \DisplayProof
      \qquad
      \AxiomC{}
      \RightLabel{\(\ax\)}
      \UnaryInfC{\(q, \set{\nec_i \Sigma_i}_{i < l}, \Gamma'_w \Rightarrow \set{\nec_i \Theta_i}_{i < l}, \Delta'_w\)}
      \RightLabel{\(\negR\)}
      \UnaryInfC{\(\set{\nec_i \Sigma_i}_{i < l}, \Gamma'_w \Rightarrow \set{\nec_i \Theta_i}_{i < l}, \Delta'_w, \neg q\)}
      \DisplayProof
    \]
    where we used that \(p^* = p\) and \((\neg q)^* = \neg q^* = \neg q\).
  \end{itemize}
  We argue that \(\alpha(w)\) is always a proof.
  Given a node \(w\) assign it the measure \(\omega + \ell(w)\) if \(\Gamma_w \Rightarrow \Delta_w\) is not a saturated set-sequent and \(\ell(w)\) otherwise, where \(\ell(w)\) is the length of \(w\) as a sequence of natural numbers (so for any \(w \in \rep(T)\) we have that \(\ell(w^\circ) < \ell(w)\)).
  This measure always decreases in the conclusion of \(\alpha\) to its corecursive calls, except when the rule of \(w\) is \((\modal[+]{\KTP})\), but in this case there is an application of \((\modal[n]{\KTP})\) for some \(n\) in the path from the conclusion to each of the corecursive calls.
  This implies that any infinite branch of \(\alpha(w)\) has infinitely many applications of \((\modal[n]{\KTP})\) (possibly with different values of \(n\)), as otherwise the measure would decrease infinitely often on corecursive calls.
\end{proof}

\begin{lemma}
  Let \(T\) be an interpolation template of \(\Gamma \Rightarrow \Delta\).
  For any sequent \(\Gamma' \Rightarrow \Delta'\) such that \(\voc(\Gamma',\Delta') \subseteq V\), \(\n{\GLP} + \icut \vdash \Gamma, \Gamma' \Rightarrow \Delta,\Delta'\) with a boolean proof implies \(\g{\GLP} + \cut \vdash \iota_T, \Gamma' \Rightarrow \Delta'\).
\end{lemma}
\begin{proof}
  Given a node \(w\) of \(T\) we denote the sequent at \(w\) as \(\Gamma_w \Rightarrow \Delta_w\), the preinterpolant of \(T\) at \(w\) as \(\kappa_w\) and assume \((\cdot)^*\) is the solution of \(\mathcal{E}_T\).
  We define a function \(\beta\) such that if \(w\) is a node of \(T\) and \(\pi \vdash \Gamma_w, \Gamma' \Rightarrow \Delta_w, \Delta'\) is a boolean irreducible proof\footnote{During the proof we will use, without mention, that the class of irreducible boolean proofs is closed under taking subproofs, weakening and contraction. Additionally, we will implicitly use that the height is preserved when applying weakening and contraction.} then \(\beta(w, \pi)\) is a preproof in \(\n{\GLP} + \cut + \wk + \ctr\) of \(\kappa^*_w, \Gamma' \Rightarrow \Delta'\) with cut formulas in the finite set \(\sub(\Gamma,\Delta,\Gamma', \Delta',\set{\kappa^*_{w} \mid w \text{ node of } T})\).
  Then we will show that \(\beta(w,\pi)\) is in fact a proof in \(\n{\GLP} + \cut + \wk + \ctr\) and by Lemma~\ref{getting-rid-of-wk-and-ctr} we obtain the desired proof.

  We proceed to define \(\beta\) by corecursion and cases.
  First, assume that \(w \in \rep(T)\), then \(w^\circ\) has the same sequent as \(w\) and \(\kappa_w = x_w\).
  Also, since \((\cdot)^*\) is the solution of \(\mathcal{E}_T\) we have that \(\GLP \vdash x^*_w \leftrightarrow \kappa^*_{w^\circ}\).
  Then we define \(\beta\) as
  \[
    \AxiomC{\(\tau\)}
    \noLine
    \UnaryInfC{\(\kappa^*_{w}, \Gamma' \Rightarrow \Delta',\kappa^*_{w^\circ}\)}
    \AxiomC{\(\beta(w^\circ, \pi)\)}
    \noLine
    \UnaryInfC{\(\kappa^*_{w^\circ}, \Gamma' \Rightarrow \Delta'\)}
    \RightLabel{\(\wk\)}
    \UnaryInfC{\(\kappa^*_{w^\circ}, \kappa^*_w, \Gamma' \Rightarrow \Delta'\)}
    \RightLabel{\(\cut\)}
    \BinaryInfC{\(\kappa^*_w, \Gamma' \Rightarrow \Delta'\)}
    \DisplayProof
  \]
  where the proof \(\tau\) exists in \(\n{\GLP} + \icut\) since \(\GLP \vdash x^*_w \leftrightarrow \kappa^*_{w^\circ}\).

  Now assume \(w\) is not a repetition node and let \(R\) be the rule at \(w\).
  Below there are the definitions when \(R\) is \((\emp)\), \((\ax)\), \((\botL)\) or \((\sat)\).
  \[
    \left(\AxiomC{}
    \RightLabel{\(\emp\)}
    \UnaryInfC{\(\top : {\Rightarrow}\)}
    \DisplayProof,
    \;\;
    \AxiomC{\(\pi\)}
    \noLine
    \UnaryInfC{\(\Gamma' \Rightarrow \Delta'\)}
    \DisplayProof
    \right)
    \quad
    \overset{\beta}{\longmapsto}
    \quad
    \AxiomC{\(\pi\)}
    \noLine
    \UnaryInfC{\(\Gamma' \Rightarrow \Delta'\)}
    \RightLabel{\(\wk\)}
    \UnaryInfC{\(\top, \Gamma' \Rightarrow \Delta'\)}
    \DisplayProof
  \]

  \[
    \left(
    \AxiomC{}
    \RightLabel{\(\ax\)}
    \UnaryInfC{\(\bot : p, \Gamma'_w \Rightarrow p, \Delta'_w\)}
    \DisplayProof,
    \;\;
    \AxiomC{\(\pi\)}
    \noLine
    \UnaryInfC{\(p, \Gamma'_w, \Gamma' \Rightarrow p, \Delta'_w, \Delta'\)}
    \DisplayProof
    \right)
    \quad
    \overset{\beta}{\longmapsto}
    \quad
    \AxiomC{}
    \RightLabel{\(\botL\)}
    \UnaryInfC{\(\bot, \Gamma' \Rightarrow \Delta'\)}
    \DisplayProof
  \]

  \[
    \left(
    \AxiomC{}
    \RightLabel{\(\botL\)}
    \UnaryInfC{\(\bot : \bot, \Gamma'_w \Rightarrow \Delta_w\)}
    \DisplayProof,
    \;\;
    \AxiomC{\(\pi\)}
    \noLine
    \UnaryInfC{\(\bot, \Gamma'_w, \Gamma' \Rightarrow \Delta_w, \Delta'\)}
    \DisplayProof
    \right)
    \quad
    \overset{\beta}{\longmapsto}
    \quad
    \AxiomC{}
    \RightLabel{\(\botL\)}
    \UnaryInfC{\(\bot, \Gamma' \Rightarrow \Delta'\)}
    \DisplayProof
  \]

  \[
    \left(
    \AxiomC{\(\ldots\)}
    \AxiomC{\(w_i\)}
    \noLine
    \UnaryInfC{\(\kappa_{w_i} : \Gamma_{w_i} \Rightarrow \Delta_{w_i}\)}
    \AxiomC{\(\ldots\)}
    \RightLabel{\(\sat\)}
    \TrinaryInfC{\(\bigvee_{i < k} \kappa_{w_i} : \Gamma_w \Rightarrow \Delta_w\)}
    \DisplayProof,
    \;\;
    \AxiomC{\(\pi\)}
    \noLine
    \UnaryInfC{\(\Gamma_w, \Gamma' \Rightarrow \Delta_w, \Delta'\)}
    \DisplayProof
    \right)
    \quad
    \overset{\beta}{\longmapsto}
    \quad
    \AxiomC{\(\ldots\)}
    \AxiomC{\(\beta(w_i, \pi_i)\)}
    \noLine
    \UnaryInfC{\(\kappa^*_{w_i}, \Gamma' \Rightarrow \Delta'\)}
    \AxiomC{\(\ldots\)}
    \doubleLine
    \RightLabel{\(\veeL\)}
    \TrinaryInfC{\(\kappa^*_w, \Gamma' \Rightarrow \Delta'\)}
    \DisplayProof
  \]
  where \(w_0,\ldots,w_{k-1}\) are the children of \(w\) so \(\sat(\Gamma^s_w \Rightarrow \Delta^s_w) = \set{\Gamma_{w_i} \Rightarrow \Delta_{w_i}}_{i < k}\) and we define \(\pi_i\) such that \(\pi_i \vdash \Gamma_{w_i}, \Gamma' \Rightarrow \Delta_{w_i}, \Delta'\) in \(\n{\GLP} + \icut\) using admissibility of \(\wk\) and \(\ctr\) in \(\n{\GLP} + \icut\).

  Finally assume that \(R = (\modal[+]{\KTP})\), then \(w\) is of shape
  \[
    \AxiomC{\(\left(\begin{matrix} w_n \\ \kappa_n : \set{\necd_i \Sigma_i}_{i \leq n} \Rightarrow \set{\nec_i \Theta_i}_{i < n} \end{matrix}\right)_{n \leq l}\)}
    \AxiomC{\(\left(\begin{matrix} w_{n, \phi} \\ \kappa_{n, \phi} : \set{\necd_i \Sigma_i}_{i \leq n} \Rightarrow \phi, \set{\nec_i \Theta_i}_{i < n} \end{matrix}\right)_{n < l, \phi \in \Theta_n}\)}
    \RightLabel{\(\modal[+]{\KTP}\)}
    \BinaryInfC{\(\kappa : \set{\nec_i \Sigma_i}_{i < l}, \Gamma'_w \Rightarrow \set{\nec_i \Theta_i}_{i < l}, \Delta'_w\)}
    \DisplayProof
  \]
  where the conclusion is saturated, \(\Gamma'_w, \Delta'_w\) do not have any \(\nec\)-formula and
  \[
    \kappa := \nec_l \kappa_l \wedge \bigwedge_{n < l}\left(\nec_n \kappa_n \wedge \bigwedge_{\phi \in \Theta_n} \pos_n \kappa_{n, \phi}\right) \wedge \bigwedge (\Gamma \cap V) \wedge \bigwedge \neg(\Delta \cap V).
  \]
  We define \(\beta(w, \pi)\) by case analysis in the last rule of \(\pi\).
  \begin{itemize}
    \item Last rule of \(\pi\) is \((\ax)\).
    Since \(\Gamma_w \Rightarrow \Delta_w\) is not axiomatic it must be the case that there is a propositional variable \(p\) such that \(p \in \Gamma_w \cap \Delta'\), \(p \in \Gamma' \cap \Delta_w\) or \(p \in \Gamma' \cap \Delta'\).
    In the first case we have that \(p \in V\) so \(p \in \Gamma_w \cap V\) and the desired proof is obtained using that \(p\) is a conjunct of \(\kappa^*\).
    In the second case we have that \(p \in V\) so \(p \in \Delta_w \cap V\) and the desired proof is obtained using that \(\neg p\) is a conjunct of \(\kappa^*\).
    Finally, in the last case the proof is directly obtained by applying \((\ax)\).

    \item Last rule of \(\pi\) is \((\botL)\).
    Since \(\Gamma_w \Rightarrow \Delta_w\) is not axiomatic it must be the case that \(\bot \in \Gamma'\).
    The desired proof is by applying the \((\botL)\) rule.

    \item Last rule of \(\pi\) is \((\botR)\).
    If \(\bot \in \Delta'_w\) let us write \(\Delta'_w = \bot, \Delta''_{w}\), then we define \(\beta\) as
    \[
      \left(w,
      \AxiomC{\(\pi_0\)}
      \noLine
      \UnaryInfC{\(\set{\nec_i \Sigma_i}_{i < l}, \Gamma'_w, \Gamma' \Rightarrow \set{\nec_i \Theta_i}_{i < l}, \Delta''_w, \Delta'\)}
      \RightLabel{\(\botR\)}
      \UnaryInfC{\(\set{\nec_i \Sigma_i}_{i < l}, \Gamma'_w, \Gamma' \Rightarrow \set{\nec_i \Theta_i}_{i < l}, \bot, \Delta''_w, \Delta'\)}
      \DisplayProof
      \right)
      \;\; \overset{\beta}{\longmapsto} \;\;
      \AxiomC{\(\beta(w, \wk(\pi_0))\)}
      \noLine
      \UnaryInfC{\(\kappa^*, \Gamma' \Rightarrow \Delta'\)}
      \DisplayProof
    \]
    where we added \(\bot\) to the right side with weakening.

    If \(\bot \in \Delta'\) let us write \(\Delta' = \bot, \Delta'_{0}\), then we define \(\beta\) as
    \[
      \left(w,
      \AxiomC{\(\pi_0\)}
      \noLine
      \UnaryInfC{\(\set{\nec_i \Sigma_i}_{i < l}, \Gamma'_w, \Gamma' \Rightarrow \set{\nec_i \Theta_i}_{i < l}, \Delta'_w, \Delta'_0\)}
      \RightLabel{\(\botR\)}
      \UnaryInfC{\(\set{\nec_i \Sigma_i}_{i < l}, \Gamma'_w, \Gamma' \Rightarrow \set{\nec_i \Theta_i}_{i < l}, \Delta'_w, \bot, \Delta'_0\)}
      \DisplayProof
      \right)
      \;\; \overset{\beta}{\longmapsto} \;\;
      \AxiomC{\(\beta(w, \pi_0)\)}
      \noLine
      \UnaryInfC{\(\kappa^*, \Gamma' \Rightarrow \Delta'_0\)}
      \RightLabel{\(\botR\)}
      \UnaryInfC{\(\kappa^*, \Gamma' \Rightarrow \bot, \Delta'_0\)}
      \DisplayProof
    \]

    \item Last rule of \(\pi\) is \((\toL)\).
    If the principal formula \(\phi \to \psi\) is in \(\Gamma_w\) let us write \(\Gamma_w = \phi \to \psi, \Gamma'_w\).
    We know by saturation that \(\psi \in \Gamma_w\) or \(\phi \in \Delta_w\).
    In the first case we define \(\beta\) as
    \[
      \left(w,
      \AxiomC{\(\pi_0\)}
      \noLine
      \UnaryInfC{\(\psi, \Gamma'_w, \Gamma' \Rightarrow \Delta_w, \Delta'\)}
      \AxiomC{\(\pi_1\)}
      \noLine
      \UnaryInfC{\(\Gamma'_w, \Gamma' \Rightarrow \phi, \Delta_w, \Delta'\)}
      \RightLabel{\(\toL\)}
      \BinaryInfC{\(\phi \to \psi, \Gamma'_w, \Gamma' \Rightarrow \Delta_w, \Delta'\)}
      \DisplayProof
      \right)
      \;\;\overset{\beta}{\longmapsto}\;\;
      \AxiomC{\(\beta(w,\wk(\ctr(\pi_0)))\)}
      \noLine
      \UnaryInfC{\(\kappa^*, \Gamma' \Rightarrow \Delta'\)}
      \DisplayProof
    \]
    where first we contract \(\psi\) in the left and then we add \(\phi \to \psi\) to the left side via weakening.
    In case \(\phi \in \Delta_w\) we define \(\beta\) analogously using \(\pi_1\), contracting \(\phi\) in the right and adding \(\phi \to \psi\) to the left side via weakening.
    
    If the principal formula \(\phi' \to \psi'\) is in \(\Gamma'\) let us write \(\Gamma' = \phi' \to \psi', \Gamma'_0\).
    We define \(\beta\) as
    \[
      \left(w,
      \AxiomC{\(\pi_0\)}
      \noLine
      \UnaryInfC{\(\Gamma_w, \psi',\Gamma'_0 \Rightarrow  \Delta_w, \Delta'\)}
      \AxiomC{\(\pi_1\)}
      \noLine
      \UnaryInfC{\(\Gamma_w, \Gamma'_0 \Rightarrow  \Delta_w, \phi',\Delta'\)}
      \RightLabel{\(\toL\)}
      \BinaryInfC{\(\Gamma_w, \phi' \to \psi', \Gamma'_0 \Rightarrow \Delta_w, \Delta'\)}
      \DisplayProof
      \right)
      \;\;\overset{\beta}{\longmapsto}\;\;
      \AxiomC{\(\beta(w,\pi_0)\)}
      \noLine
      \UnaryInfC{\(\kappa^*, \psi',\Gamma'_0 \Rightarrow \Delta'\)}
      \AxiomC{\(\beta(w,\pi_1)\)}
      \noLine
      \UnaryInfC{\(\kappa^*, \Gamma'_0 \Rightarrow  \phi',\Delta'\)}
      \RightLabel{\(\toL\)}
      \BinaryInfC{\(\kappa^*, \phi' \to \psi', \Gamma'_0 \Rightarrow \Delta'\)}
      \DisplayProof
    \]

    \item Last rule of \(\pi\) is \((\toR)\).
    If the principal formula \(\phi \to \psi\) is in \(\Delta_w\) let us write \(\Delta_w = \phi \to \psi, \Delta'_w\).
    We know by saturation that \(\phi \in \Gamma_w\) and \(\psi \in \Delta_w\), then we define \(\beta\) as
    \[
      \left(w,
      \AxiomC{\(\pi_0\)}
      \noLine
      \UnaryInfC{\(\phi, \Gamma_w, \Gamma' \Rightarrow \psi, \Delta'_w, \Delta'\)}
      \RightLabel{\(\toR\)}
      \UnaryInfC{\(\Gamma_w, \Gamma' \Rightarrow \phi \to \psi, \Delta'_w, \Delta'\)}
      \DisplayProof
      \right)
      \;\;\overset{\beta}{\longmapsto}\;\;
      \AxiomC{\(\beta(w,\wk(\ctr(\ctr(\pi_0))))\)}
      \noLine
      \UnaryInfC{\(\kappa^*, \Gamma' \Rightarrow \Delta'\)}
      \DisplayProof
    \]
    where first we contract \(\phi\) in the left and \(\psi\) in the right and then we add \(\phi \to \psi\) to the right side via weakening.
    
    If the principal formula \(\phi' \to \psi'\) is in \(\Delta'\) let us write \(\Delta' = \phi' \to \psi', \Delta'_0\).
    We define \(\beta\) as
    \[
      \left(w,
      \AxiomC{\(\pi_0\)}
      \noLine
      \UnaryInfC{\(\Gamma_w, \phi',\Gamma' \Rightarrow  \Delta_w, \psi',\Delta'_0\)}
      \RightLabel{\(\toR\)}
      \UnaryInfC{\(\Gamma_w, \Gamma' \Rightarrow \Delta_w, \phi' \to \psi',\Delta'_0\)}
      \DisplayProof
      \right)
      \;\;\overset{\beta}{\longmapsto}\;\;
      \AxiomC{\(\beta(w,\pi_0)\)}
      \noLine
      \UnaryInfC{\(\kappa^*, \phi', \Gamma' \Rightarrow \psi', \Delta'_0\)}
      \RightLabel{\(\toR\)}
      \UnaryInfC{\(\kappa^*, \Gamma' \Rightarrow \phi' \to \psi', \Delta'_0\)}
      \DisplayProof
    \]

    \item Last rule of \(\pi\) is \((\icut)\).
    Since the cut is irreducible, its cut formula is of shape \(\nec_n \chi\) and \(\nec_n \chi \in \sub(\Gamma_w,\Gamma',\Delta_w, \Delta')\).
    Assume \(\nec_n\chi \in \sub(\Gamma_w, \Delta_w)\), as the sequent \(\Gamma_w \Rightarrow \Delta_w\) is saturated we have that \(\nec_n \chi \in \Gamma_w \cup \Delta_w\).
    Assume \(\nec_n \chi \in \Gamma_w\), we define \(\beta\) as
    \[
      \left(
      w,
      \AxiomC{\(\pi_0\)}
      \noLine
      \UnaryInfC{\(\Gamma_w, \Gamma' \Rightarrow \Delta_w, \Delta', \nec_n \chi\)}
      \AxiomC{\(\pi_1\)}
      \noLine
      \UnaryInfC{\(\nec_n \chi, \Gamma_w, \Gamma' \Rightarrow \Delta_w, \Delta'\)}
      \RightLabel{\(\cut\)}
      \BinaryInfC{\(\Gamma_w, \Gamma' \Rightarrow \Delta_w, \Delta'\)}
      \DisplayProof
      \right)
      \;\;\overset{\beta}{\longmapsto}\;\;
      \AxiomC{\(\beta(w,\ctr(\pi_1))\)}
      \noLine
      \UnaryInfC{\(\kappa^*, \Gamma' \Rightarrow \Delta'\)}
      \DisplayProof
    \]
    If \(\nec_n \chi \in \Delta_w\) then the definition is similar but with \(\pi_0\) instead of \(\pi_1\).

    Now assume that \(\nec_n \chi \in \sub(\Gamma',\Delta')\).
    Then \(\voc(\nec_n \chi) \subseteq V\) so we can define \(\beta\) as
    \begin{multline*}
      \left(
      w,
      \AxiomC{\(\pi_0\)}
      \noLine
      \UnaryInfC{\(\Gamma_w, \Gamma' \Rightarrow \Delta_w, \Delta', \nec_n \chi\)}
      \AxiomC{\(\pi_1\)}
      \noLine
      \UnaryInfC{\(\nec_n \chi, \Gamma_w, \Gamma' \Rightarrow \Delta_w, \Delta'\)}
      \RightLabel{\(\cut\)}
      \BinaryInfC{\(\Gamma_w, \Gamma' \Rightarrow \Delta_w, \Delta'\)}
      \DisplayProof
      \right)
      \;\;\overset{\beta}{\longmapsto}\\ \\
      \AxiomC{\(\beta(w, \pi_0)\)}
      \noLine
      \UnaryInfC{\(\kappa^*, \Gamma' \Rightarrow \Delta', \nec_n \chi\)}
      \AxiomC{\(\beta(w, \pi_1)\)}
      \noLine
      \UnaryInfC{\(\kappa^*,  \nec_n \chi, \Gamma' \Rightarrow \Delta'\)}
      \RightLabel{\(\cut\)}
      \BinaryInfC{\(\kappa^*,  \Gamma' \Rightarrow \Delta'\)}
      \DisplayProof
    \end{multline*}
    \item Last rule of \(\pi\) is \((\modal[n]{\KTP})\).
    If the principal formula \(\nec_n \phi\) is in \(\nec_n \Theta_n\) then \(n < l\).
    We define \(\beta\) as
    \begin{multline*}
      \left(w,
      \AxiomC{\(\pi_0\)}
      \noLine
      \UnaryInfC{\(\set{\necd_i \Sigma'_i}_{i \leq n}, \set{\necd_i \Phi_i}_{i \leq n} \Rightarrow  \phi, \set{\nec_i \Theta'_i}_{i < n}, \set{\nec_i \Psi_i}_{i < n}\)}
      \RightLabel{\(\modal[n]{\KTP}\)}
      \UnaryInfC{\(\set{\nec_i \Sigma_i}_{i < l}, \Gamma'_w, \Gamma' \Rightarrow  \set{\nec_i \Theta_i}_{i < l}, \Delta'_w, \Delta'\)}
      \DisplayProof
      \right)\;\;
      \overset{\beta}{\longmapsto}\\ \\
      \AxiomC{\(\beta(w_{n,\phi}, \wk(\pi_0))\)}
      \noLine
      \UnaryInfC{\(\kappa^*_{n,\phi}, \set{\necd_i \Phi_i}_{i \leq n} \Rightarrow \set{\nec_i \Psi_i}_{i < n}\)}
      \RightLabel{\(\negR\)}
      \UnaryInfC{\( \set{\necd_i \Phi_i}_{i \leq n} \Rightarrow \neg\kappa^*_{n,\phi},\set{\nec_i \Psi_i}_{i < n}\)}
      \RightLabel{\(\modal[n]{\KTP}\)}
      \UnaryInfC{\( \Gamma' \Rightarrow \nec_n \neg\kappa^*_{n,\phi}, \Delta'\)}
      \RightLabel{\(\negL\)}
      \UnaryInfC{\( \pos_n \kappa^*_{n,\phi},\Gamma' \Rightarrow  \Delta'\)}
      \doubleLine
      \RightLabel{\(\wk + \wedgeL\)}
      \UnaryInfC{\(\kappa^*, \Gamma' \Rightarrow  \Delta'\)}
      \DisplayProof
    \end{multline*}
    where \(\Sigma'_i \subseteq \Sigma_i\), \(\nec_i \Phi_i \subseteq \Gamma'\) for \(i \leq n\) and \(\Theta'_i \subseteq \Theta_i\), \(\nec_i \Psi_i \subseteq \Delta'\) for \(i < n\).
    We applied \(\wk\) to \(\pi_0\) to obtain \(\necd_i \Sigma_i\)  for \(i \leq n\) and \(\nec_i \Theta_i\) for \(i < n\).

    If the principal formula \(\nec_n \phi'\) is in \(\Delta'\), then we define \(\beta\) as
    \begin{multline*}
      \left(w,
      \AxiomC{\(\pi_0\)}
      \noLine
      \UnaryInfC{\(\set{\necd_i \Sigma'_i}_{i < \min(n + 1,l)}, \set{\necd_i \Phi_i}_{i \leq n} \Rightarrow  \phi', \set{\nec_i \Theta'_i}_{i < \min(n,l)}, \set{\nec_i \Psi_i}_{i < n}\)}
      \RightLabel{\(\modal[n]{\KTP}\)}
      \UnaryInfC{\(\set{\nec_i \Sigma_i}_{i < l}, \Gamma'_w, \Gamma' \Rightarrow  \set{\nec_i \Theta_i}_{i < l}, \Delta'_w, \Delta'\)}
      \DisplayProof
      \right)\;\;
      \overset{\beta}{\longmapsto}\\ \\
      \AxiomC{\(\beta(w_{\min(n,l)}, \wk(\pi_0))\)}
      \noLine
      \UnaryInfC{\(\kappa^*_{\min(n,l)}, \set{\necd_i \Phi_i}_{i \leq n} \Rightarrow \phi', \set{\nec_i \Psi_i}_{i < n}\)}
      \RightLabel{\(\wk\)}
      \UnaryInfC{\(\necd_{\min(n,l)} \kappa^*_{\min(n,l)}, \set{\necd_i \Phi_i}_{i \leq n} \Rightarrow \phi', \set{\nec_i \Psi_i}_{i < n}\)}
      \RightLabel{\(\modal[n]{\KTP}\)}
      \UnaryInfC{\(\nec_{\min(n,l)} \kappa^*_{\min(n,l)}, \Gamma' \Rightarrow \Delta'\)}
      \doubleLine\RightLabel{\(\wk + \wedgeL\)}
      \UnaryInfC{\(\kappa^*, \Gamma' \Rightarrow \Delta'\)}
      \DisplayProof
    \end{multline*}
  where \(\Sigma'_i \subseteq \Sigma_i\) for \(i < \min(n+1,l)\), \(\nec_i \Phi_i \subseteq \Gamma'\) for \(i \leq n\),\(\Theta'_i \subseteq \Theta_i\) for \(i < \min(n,l)\) and \(\nec_i \Psi_i \subseteq \Delta'\) for \(i < n\).
  We applied \(\wk\) to \(\pi_0\) to obtain \(\necd_i \Sigma_i\) for \(i < \min(n+1,l)\) and \(\nec_i \Theta_i\) for \(i < \min(n,l)\).
  Note that we needed to pick \(\min(n,l)\) as \(n\) could be larger than \(l\), in any case, as \(\min(n,l) \leq n\) we have that the instance of \((\modal[n]{\KTP})\) is correct.
  \end{itemize}

  We argue that \(\beta(w,\pi)\) is always a proof.
  Given a node \(w\) assign it the measure \(\omega^2 + \omega\ell(w) + \lhg(\pi)\) if \(\Gamma_w \Rightarrow \Delta_w\) is not a saturated set sequent and \(\omega\ell(w) + \lhg(\pi)\) otherwise, where \(\ell(w)\) is the length of \(w\) as a sequence of natural numbers (so for any \(w \in \rep(T)\) we have that \(\ell(w^\circ) < \ell(w)\)).
  This measure always decreases in the conclusion of \(\beta\) to its corecursive calls, except when the rule of \(w\) is \((\modal[+]{\KTP})\), but in this case there is an application of \((\modal[n]{\KTP})\) for some \(n\) in the path from the conclusion to each of the corecursive calls.
  This implies that any infinite branch of \(\beta(w, \pi)\) has infinitely many applications of \((\modal[n]{\KTP})\) (possibly with different values of \(n\)), as otherwise the measure would decrease infinitely often on corecursive calls.
\end{proof}

Finally, we are ready to prove uniform interpolation for \(\GLP\).

\begin{theorem}
  \(\GLP\) has uniform interpolation.
\end{theorem}
\begin{proof}
  Let \(T\) be an interpolation template for \(\phi \Rightarrow\) and \(\iota\) be the interpolant given by \(T\), so we have that \(\voc(\iota) \subseteq V\).
  Since \(\g{\GLP} + \cut \vdash \phi \Rightarrow \iota\) we obtain that \(\GLP \vdash \phi \to \iota\).
  Given a \(\psi\) such that \(\voc(\psi) \subseteq V\) and \(\GLP \vdash \phi \to \psi\) we obtain that \(\n{\GLP} + \icut \vdash \phi \Rightarrow \psi\) with a boolean proof.
  Then we know that there is a proof \(\g{\GLP} + \cut \vdash \iota \Rightarrow \psi\) so \(\GLP \vdash \iota \to \psi\), as desired.
\end{proof}

\section*{Acknowledgements}
The first author would like to thank Lev Beklemishev and Anupam Das for their
interest in this work. We are grateful to Beklemishev for pointing out the
parallel between Japaridze's ideas and the arithmetical completeness proof
presented in this article. Without his familiarity with Japaridze's work, and
his knowledge of Russian, we would not have recognized this connection. We
also thank Das for explaining to us the method for establishing
\texttt{PSPACE} complexity via proof search.

The authors are supported by the Swiss National Science Foundation project
200021\_214820.

\section*{Declaration on AI usage}
The authors have not used AI tools to develop the ideas present in this paper.
Once a draft sufficiently close to the final version had been written, they asked Opus 5.6 to list all the typos.
Then the corrections were written by the authors at their own discretion.


\bibliography{bib}
\bibliographystyle{plain}


\appendix
\section{Definition of auxiliary functions for wellfounded system}\label{sec:definition-of-auxilary-functions}
We notice the following facts:
\begin{enumerate}
  \item If \(\pi\) is locally cut-free and its last rule is not \((\modal[n]{\GLP})\) then its immediate subproofs are locally cut-free.
    The same holds if \(\pi\) is boolean and its last rule is not \((\cut)\) or \((\modal[n]{\GLP})\).
  \item If \(\pi\) is boolean/irreducible so are its subproofs.
  \item Applying \((\cut)\) or \((\modal[n]{\GLP})\) to boolean proofs preserves the booleanity.
  \item Applying \((\botR), (\toL)\) or \((\toR)\) to boolean locally cut-free proofs preserves booleanity.
\end{enumerate}
These facts will be useful to establish the following lemmas.

\begin{lemma*}
  For \(l \leq \omega\) we have that  \((\wk)\) is admissible in \(\g{\GLP_l}\; (+ \;\cut)\) preserving height, local cut-freeness, booleanity, and irreducibility.
\end{lemma*}
\begin{proof}
  Let \(\pi \vdash \Gamma \Rightarrow \Delta\) in \(\g{\GLP_l} (+ \; \cut)\), let us show that \(\g{\GLP_l}(+\; \cut) \vdash \Xi, \Gamma \Rightarrow \Delta, \Lambda\).
  We proceed by induction on the height of \(\pi\) and cases on its last rule \(R\).

  If \(R \in \set{(\ax), (\botL)}\) and \(\pi\) is of shape
  \[
    \AxiomC{\(\)}
    \RightLabel{\(R\)}
    \UnaryInfC{\(\Gamma \Rightarrow \Delta\)}
    \DisplayProof
  \]
  then the desired proof is
  \[
    \AxiomC{\(\)}
    \RightLabel{\(R\)}
    \UnaryInfC{\(\Xi,\Gamma \Rightarrow \Delta, \Lambda\)}
    \DisplayProof
  \]
  since \(\Xi,\Gamma \Rightarrow \Delta,\Lambda\) will still be axiomatic.
  The height is clearly preserved and in this case the desired proof is always locally cut-free, boolean and irreducible.

  If \(R \in \set{(\botR), (\toL), (\toR), (\cut)}\) and \(\pi\) is of shape
  \[
    \AxiomC{\(\cdots\)}
    \AxiomC{\(\pi_j\)}
    \noLine
    \UnaryInfC{\(\Gamma_j \Rightarrow \Delta_j\)}
    \AxiomC{\(\cdots\)}
    \RightLabel{\(R\)}
    \TrinaryInfC{\(\Gamma \Rightarrow \Delta\)}
    \DisplayProof
  \]
  then the desired proof is
  \[
    \AxiomC{\(\cdots\)}
    \AxiomC{\(\wk(\pi_j)\)}
    \noLine
    \UnaryInfC{\(\Xi, \Gamma_j \Rightarrow \Delta_j, \Lambda\)}
    \AxiomC{\(\cdots\)}
    \RightLabel{\(R\)}
    \TrinaryInfC{\(\Xi,\Gamma \Rightarrow \Delta, \Lambda\)}
    \DisplayProof
  \]
  and to establish the preservation properties it suffices to apply the induction hypothesis.
  There are two cases that need special care.
  \begin{enumerate}
    \item Assume \(R \in \set{(\botR), (\toL), (\toR)}\) and \(\pi\) is boolean.
    We will have that each of the \(\wk(\pi_j)\) is boolean, but if we want to apply \(R\) in the desired proof we need that \(\wk(\pi_j)\) is locally cut-free.
    This is the case since \(\pi\) is boolean and its last rule is not \((\cut)\) or \((\modal[n]{\GLP})\), so each of the immediate subproofs is locally cut-free and \(\wk\) preserves local cut-freeness in \(\pi_j\) by the induction hypothesis.
    \item Assume \(R = (\cut)\) where \(\chi\) is its cut formula and \(\pi\) is irreducible.
      In this case \(\chi \in \sub(\Gamma, \Delta) \subseteq \sub(\Xi, \Gamma, \Delta, \Lambda)\) and \(\chi\) is a \(\nec\)-formula.
      So when we apply \(R = (\cut)\) in the desired proof the cut is irreducible, and the cuts in \(\wk(\pi_j)\) are irreducible since \(\wk\) preserves irreducibility in \(\pi_j\) by the induction hypothesis.
  \end{enumerate}

  Finally, assume \(R = (\modal[n]{\GLP})\) and let \(\pi\) be of shape
  \[
    \AxiomC{\(\pi_0\)}
    \noLine
    \UnaryInfC{\(\set{\necd_i \Sigma_i}_{i \leq n}, \nec_n \phi\Rightarrow \phi, \set{\nec_i \Theta_i}_{i < n}\)}
    \RightLabel{\(\modal[n]{\GLP}\)}
    \UnaryInfC{\(\set{\nec_i \Sigma_i}_{i \leq n}, \Gamma' \Rightarrow \nec_n \phi, \set{\nec_i \Theta_i}_{i < n}, \Delta'\)}
    \DisplayProof
  \]
  Then the desired proof is
  \[
    \AxiomC{\(\pi_0\)}
    \noLine
    \UnaryInfC{\(\set{\necd_i \Sigma_i}_{i \leq n}, \nec_n \phi\Rightarrow \phi, \set{\nec_i \Theta_i}_{i < n}\)}
    \RightLabel{\(\modal[n]{\GLP}\)}
    \UnaryInfC{\(\Xi, \set{\nec_i \Sigma_i}_{i \leq n}, \Gamma' \Rightarrow \nec_n \phi, \set{\nec_i \Theta_i}_{i < n}, \Delta', \Lambda\)}
    \DisplayProof
  \]
  Clearly height is preserved, additionally it is clearly locally cut-free.
  If \(\pi_0\) is irreducible/boolean, it is easy to see that so is the desired proof, as it is obtained from \(\pi_0\) by applying \((\modal[n]{\GLP})\).
\end{proof}

\begin{lemma*}
  For \(l \leq \omega\) we have that  \((\botR)\) is invertible in \(\g{\GLP_l}\; (+ \;\cut)\) preserving height, local cut-freeness, booleanity and irreducibility.
\end{lemma*}
\begin{proof}
  Assume \(\pi \vdash \Gamma \Rightarrow \Delta, \bot\), we proceed by induction on the height of \(\pi\) and cases on its last rule \(R\).

  If \(R \in \set{(\ax), (\botL), (\modal[n]{\GLP})}\) then \(\bot\) is a weakening formula.
  The desired proof is obtained from taking \(\pi\) and deleting \(\bot\) at the right side from the conclusion.
  It is clear that height, local cut-freeness, booleanity and irreducibility are preserved.

  If \(R \in \set{(\botR)}\) then \(\pi\) is of shape
  \[
    \AxiomC{\(\pi_0\)}
    \noLine
    \UnaryInfC{\(\Gamma \Rightarrow \Delta\)}
    \RightLabel{\(\botR\)}
    \UnaryInfC{\(\Gamma \Rightarrow \Delta, \bot\)}
    \DisplayProof
  \]
  So \(\pi_0\) is the desired proof, it is clear that height, local cut-freeness (since \(R \neq (\modal[n]{\GLP})\)), booleanity and irreducibility are preserved.

  If \(R \in \set{(\toL), (\toR), (\cut)}\) then \(\pi\) is of shape
  \[
    \AxiomC{\(\cdots\)}
    \AxiomC{\(\pi_{j}\)}
    \noLine
    \UnaryInfC{\(\Gamma_{j} \Rightarrow \Delta_{j}, \bot\)}
    \AxiomC{\(\cdots\)}
    \RightLabel{\(R\)}
    \TrinaryInfC{\(\Gamma \Rightarrow \Delta, \bot\)}
    \DisplayProof
  \]
  then the desired proof is
  \[
    \AxiomC{\(\cdots\)}
    \AxiomC{\(\inv{\botR}(\pi_{j})\)}
    \noLine
    \UnaryInfC{\(\Gamma_{j} \Rightarrow \Delta_{j}\)}
    \AxiomC{\(\cdots\)}
    \RightLabel{\(R\)}
    \TrinaryInfC{\(\Gamma \Rightarrow \Delta\)}
    \DisplayProof
  \]
  and to establish the preservation properties it suffices to apply the induction hypothesis.
  There are two cases that need special care.
  \begin{enumerate}
    \item Assume \(R \in \set{(\toL), (\toR)}\) and \(\pi\) is boolean.
      This case is treated similarly to the analogous case in the admissibility of weakening, i.e., exploiting that the immediate subproofs of \(\pi\) need to be not only boolean, but locally cut-free.
    \item Assume \(R = (\cut)\) where \(\chi\) is its cut formula and \(\pi\) is irreducible.
      In this case \(\chi \in \sub(\Gamma, \Delta,\bot)\) and since \(\chi\) is a \(\nec\)-formula we obtain \(\chi \in \sub(\Gamma,\Delta)\).
      So when we apply \(R = (\cut)\) in the desired proof the cut is irreducible, and the cuts in \(\inv{\botR}(\pi_j)\) are irreducible since \(\inv{\botR}\) preserves irreducibility in \(\pi_j\) by the induction hypothesis.\qedhere
  \end{enumerate}
\end{proof}

\begin{lemma*}
  For \(l \leq \omega\) we have that  \((\toR)\) is invertible in \(\g{\GLP_l}\; + \;\cut\) preserving height, local cut-freeness, booleanity, and irreducibility.
\end{lemma*}
\begin{proof}
  Assume \(\pi \vdash \Gamma \Rightarrow \Delta, \phi \to \psi\) in \(\g{\GLP_l}(+\; \cut)\), we proceed by induction on the height of \(\pi\) and cases on its last rule \(R\).

  If \(R \in \set{(\ax), (\botL), (\modal[n]{\GLP})}\) then \(\phi \to \psi\) is  a weakening formula.
  Then the desired proof is obtained by going to the conclusion of \(\pi\) deleting \(\phi \to \psi\) and adding a \(\phi\) to the left side and a \(\psi\) to the right side.
  The preservation of height, local cut-freeness, booleanity and irreducibility is clear.

  If \(R\) is \((\toR)\) and \(\phi \to \psi\) is principal then \(\pi\) is of shape
  \[
    \AxiomC{\(\pi_0\)}
    \noLine
    \UnaryInfC{\(\phi, \Gamma \Rightarrow \psi, \Delta\)}
    \RightLabel{\(\toR\)}
    \UnaryInfC{\(\Gamma \Rightarrow \phi \to \psi, \Delta\)}
    \DisplayProof
  \]
  and the desired proof is \(\pi_0\).
  Clearly height, local cut-freeness (as \(R \neq (\modal[n]{\GLP})\)), irreducibility, and booleanity are preserved.

  If \(R\) is \((\botR)\), \((\toL)\), \((\cut)\) or \((\toR)\) where \(\phi \to \psi\) is not principal then \(\pi\) is of shape
  \[
    \AxiomC{\(\cdots\)}
    \AxiomC{\(\pi_{j}\)}
    \noLine
    \UnaryInfC{\(\Gamma_{j} \Rightarrow \Delta_{j}, \phi \to \psi\)}
    \AxiomC{\(\cdots\)}
    \RightLabel{\(R\)}
    \TrinaryInfC{\(\Gamma \Rightarrow \Delta, \phi \to \psi\)}
    \DisplayProof
  \]
  then the desired proof is
  \[
    \AxiomC{\(\cdots\)}
    \AxiomC{\(\inv{\toR}(\pi_{j})\)}
    \noLine
    \UnaryInfC{\(\phi, \Gamma_{j} \Rightarrow \psi, \Delta_{j}\)}
    \AxiomC{\(\cdots\)}
    \RightLabel{\(R\)}
    \TrinaryInfC{\(\phi, \Gamma \Rightarrow \psi, \Delta\)}
    \DisplayProof
  \]
  and to establish the preservation properties it suffices to apply the induction hypothesis.
  There are two cases that need special care.
  \begin{enumerate}
    \item Assume \(R\) is one of \((\botR)\), \((\toL)\) or \((\toR)\) where \(\phi \to \psi\) is not principal and \(\pi\) is boolean.
      This case is treated similarly to the analogous case in the admissibility of weakening, i.e., exploiting that the immediate subproofs of \(\pi\) need to be not only boolean, but locally cut-free.
    \item Assume \(R = (\cut)\) where \(\chi\) is its cut formula and \(\pi\) is irreducible.
      In this case \(\chi \in \sub(\Gamma, \Delta,\phi \to \psi)\) and since \(\chi\) is a \(\nec\)-formula we obtain \(\chi \in \sub(\Gamma,\Delta, \phi, \psi)\).
      So when we apply \(R = (\cut)\) in the desired proof the cut is irreducible, and the cuts in \(\inv{\toR}(\pi_j)\) are irreducible since \(\inv{\toR}\) preserves irreducibility in \(\pi_j\) by the induction hypothesis.\qedhere
  \end{enumerate}
\end{proof}

\begin{lemma*}
  For \(l \leq \omega\) we have that  \((\toL)\) is invertible in \(\g{\GLP_l}\; (+ \;\cut)\) preserving height, local cut-freeness, and booleanity.
  Additionally, it preserves irreducibility in the class of locally cut-free proofs.
\end{lemma*}
\begin{proof}
  Let \(\pi \vdash \phi \to \psi, \Gamma \Rightarrow \Delta\).
  We proceed by induction on the height of \(\pi\) and cases on the last rule \(R\) of \(\pi\).

  Case \(R \in \set{(\ax), (\botL), (\modal[n]{\GLP})}\).
  In these cases \(\phi \to \psi\) belongs to the weakening part, so we can go to the conclusion of \(\pi\) delete the \(\phi \to \psi\) and add \(\psi\) to the left side or \(\phi\) to the right side.
  It is straightforward that height, local cut-freeness, booleanity and irreducibility (even outside the class of locally cut-free proofs) are preserved.

  Case \(R = (\toL)\) and \(\phi \to \psi\) is principal.
  We have that \(\pi\) is of shape
  \[
    \AxiomC{\(\pi_0\)}
    \noLine
    \UnaryInfC{\(\psi, \Gamma \Rightarrow \Delta\)}
    \AxiomC{\(\pi_1\)}
    \noLine
    \UnaryInfC{\(\Gamma \Rightarrow \phi, \Delta\)}
    \RightLabel{\(\toL\)}
    \BinaryInfC{\(\phi \to \psi,\Gamma \Rightarrow  \Delta\)}
    \DisplayProof
  \]
  then the desired proofs are \(\pi_0\) and \(\pi_1\).
  It is straightforward that height, local cut-freeness (as \(R \neq (\modal[n]{\GLP})\)), booleanity and irreducibility (even outside the class of locally cut-free proofs) are preserved.
  
    Case \(R\) is \((\botR)\), \((\toR)\) or \((\toL)\) with \(\phi \to \psi\) not principal.
  We have that \(\pi\) is of shape
  \[
    \AxiomC{\(\ldots\)}
    \AxiomC{\(\pi_j\)}
    \noLine
    \UnaryInfC{\(\phi \to \psi, \Gamma_j \Rightarrow \Delta_j\)}
    \AxiomC{\(\ldots\)}
    \RightLabel{\(R\)}
    \TrinaryInfC{\(\phi \to \psi,\Gamma \Rightarrow  \Delta\)}
    \DisplayProof
  \]
  Then the desired proofs are
  \[
    \AxiomC{\(\ldots\)}
    \AxiomC{\(\inv{\toL}(\pi_j)\)}
    \noLine
    \UnaryInfC{\(\psi, \Gamma_j \Rightarrow \Delta_j\)}
    \AxiomC{\(\ldots\)}
    \RightLabel{\(R\)}
    \TrinaryInfC{\(\psi, \Gamma \Rightarrow  \Delta\)}
    \DisplayProof
  \]
  and
  \[
    \AxiomC{\(\ldots\)}
    \AxiomC{\(\inv{\toL}(\pi_j)\)}
    \noLine
    \UnaryInfC{\(\Gamma_j \Rightarrow \phi, \Delta_j\)}
    \AxiomC{\(\ldots\)}
    \RightLabel{\(R\)}
    \TrinaryInfC{\(\Gamma \Rightarrow \phi, \Delta\)}
    \DisplayProof
  \]
  and to establish the preservation properties it suffices to apply the induction hypothesis.
  We need to treat booleanity with care, similarly to the analogous case in the admissibility of weakening, i.e., exploiting that the immediate subproofs of \(\pi\) need to be not only boolean, but locally cut-free.

  Case \(R = (\cut)\).
  We have that \(\pi\) is of shape
  \[
    \AxiomC{\(\pi_0\)}
    \noLine
    \UnaryInfC{\(\phi \to \psi, \Gamma \Rightarrow \Delta, \chi\)}
    \AxiomC{\(\pi_1\)}
    \noLine
    \UnaryInfC{\(\chi, \phi \to \psi, \Gamma \Rightarrow \Delta\)}
    \RightLabel{\(\cut\)}
    \BinaryInfC{\(\phi \to \psi, \Gamma \Rightarrow \Delta\)}
    \DisplayProof
  \]
  where \(\chi\) is a \(\nec\)-formula such that \(\chi \in \sub(\phi \to \psi, \Gamma, \Delta)\).
  Then the desired proofs are
  \[
    \AxiomC{\(\inv{\toL}(\pi_0)\)}
    \noLine
    \UnaryInfC{\(\psi, \Gamma \Rightarrow \Delta, \chi\)}
    \AxiomC{\(\inv{\toL}(\pi_1)\)}
    \noLine
    \UnaryInfC{\(\chi, \psi, \Gamma \Rightarrow \Delta\)}
    \RightLabel{\(\cut\)}
    \BinaryInfC{\(\psi, \Gamma \Rightarrow \Delta\)}
    \DisplayProof
  \]
  and
  \[
    \AxiomC{\(\inv{\toL}(\pi_0)\)}
    \noLine
    \UnaryInfC{\(\Gamma \Rightarrow \phi, \Delta, \chi\)}
    \AxiomC{\(\inv{\toL}(\pi_1)\)}
    \noLine
    \UnaryInfC{\(\chi, \Gamma \Rightarrow \phi, \Delta\)}
    \RightLabel{\(\cut\)}
    \BinaryInfC{\(\Gamma \Rightarrow \phi,\Delta\)}
    \DisplayProof
  \]
  and to establish the preservation of height and booleanity it suffices to apply the induction hypothesis.
  The proof of preservation of local cut-freeness and of irreducibility in the class of locally cut-free proofs is trivial as \(\pi\) is not locally cut-free.
\end{proof}

\begin{lemma*}
  For \(l \leq \omega\) we have that  \((\ctr)\) is admissible in \(\g{\GLP_l}\; (+ \;\cut)\) preserving height, local cut-freeness, and booleanity.
  Additionally, it preserves irreducibility in the class of boolean proofs.
\end{lemma*}
\begin{proof}
  Let \(\phi\) be the repeated formula and \(\pi\) the proof of the premise of contraction.
  We proceed by induction on the measure \(\omega |\phi| + \lhg(\pi)\) and cases on the last rule \(R\) of \(\pi\).

  Case \(R\) is \((\ax)\) or \((\botL)\).
  In this case the sequent after the application of \((\ctr)\) is an axiomatic sequent so it is provable just applying \((\ax)\) or \((\botL)\).
  Thus the proof has height \(0\) and it is locally cut-free, boolean and irreducible.

  Case \(R\) is one of \((\botR)\), \((\toL)\), \((\cut)\) or \((\toR)\) and the repeated formula is not principal.
  Assume the repeated formula is in the left, in case it is in the right the proof is analogous.
  Then \(\pi\) is of shape
  \[
    \AxiomC{\(\ldots\)}
    \AxiomC{\(\pi_j\)}
    \noLine
    \UnaryInfC{\(\phi, \phi, \Gamma_j \Rightarrow \Delta_j\)}
    \AxiomC{\(\ldots\)}
    \RightLabel{\(R\)}
    \TrinaryInfC{\(\phi, \phi, \Gamma \Rightarrow \Delta\)}
    \DisplayProof
  \]
  where each of the \(\pi_j\)'s has strictly smaller height.
  Then the desired proof is
  \[
    \AxiomC{\(\ldots\)}
    \AxiomC{\(\ctr(\pi_j)\)}
    \noLine
    \UnaryInfC{\(\phi, \Gamma_j \Rightarrow \Delta_j\)}
    \AxiomC{\(\ldots\)}
    \RightLabel{\(R\)}
    \TrinaryInfC{\(\phi, \Gamma \Rightarrow \Delta\)}
    \DisplayProof
  \]
  The preservation properties follow from the induction hypothesis, notice that for booleanity we use that if \(R\) is one of \((\botR)\), \((\toL)\) or \((\toR)\) the proof is locally-cut free and boolean and each of the \(\ctr(\pi_j)\) also are. 

  Case \(R\) is \((\botR)\) and the repeated formula is principal.
  Then \(\pi\) is of shape
  \[
    \AxiomC{\(\pi_0\)}
    \noLine
    \UnaryInfC{\(\Gamma \Rightarrow \bot, \Delta\)}
    \RightLabel{\(\botR\)}
    \UnaryInfC{\(\Gamma \Rightarrow \bot, \bot, \Delta\)}
    \DisplayProof
  \]
  The desired proof is \(\pi_0\), the preservation properties are fulfilled straightforwardly.

  Case \(R\) is \((\toL)\) and the repeated formula is principal.
  Then \(\pi\) is of shape
  \[
    \AxiomC{\(\pi_0\)}
    \noLine
    \UnaryInfC{\(\phi_1, \phi_0 \to \phi_1, \Gamma \Rightarrow \Delta\)}
    \AxiomC{\(\pi_1\)}
    \noLine
    \UnaryInfC{\(\phi_0 \to \phi_1, \Gamma \Rightarrow \phi_0, \Delta\)}
    \RightLabel{\(\toL\)}
    \BinaryInfC{\(\phi_0 \to \phi_1, \phi_0 \to \phi_1, \Gamma \Rightarrow \Delta\)}
    \DisplayProof
  \]
  where \(\phi = \phi_0 \to \phi_1\).
  The desired proof is
  \[
    \AxiomC{\(\ctr(\inv{\toL}(\pi_0))\)}
    \noLine
    \UnaryInfC{\(\phi_1, \Gamma \Rightarrow \Delta\)}
    \AxiomC{\(\ctr(\inv{\toL}(\pi_1))\)}
    \noLine
    \UnaryInfC{\(\Gamma \Rightarrow \phi_0, \Delta\)}
    \RightLabel{\(\toL\)}
    \BinaryInfC{\(\phi_0 \to \phi_1, \Gamma \Rightarrow \Delta\)}
    \DisplayProof
  \]
  The preservation properties are clear, for the irreducibility we need to use that \(\pi\) is boolean and \(R = (\toL)\) so we have that \(\pi_0,\pi_1\) are locally cut free and then applying \(\inv{\toL}\) preserves irreducibility.

  Case \(R\) is \((\toR)\) and the repeated formula is principal.
  Then \(\pi\) is of shape
  \[
    \AxiomC{\(\pi_0\)}
    \noLine
    \UnaryInfC{\(\phi_0, \Gamma \Rightarrow \phi_1, \phi_0 \to \phi_1, \Delta\)}
    \RightLabel{\(\toR\)}
    \UnaryInfC{\( \Gamma \Rightarrow \phi_0 \to \phi_1, \phi_0 \to \phi_1, \Delta\)}
    \DisplayProof
  \]
  where \(\phi = \phi_0 \to \phi_1\).
  The desired proof is
  \[
    \AxiomC{\(\ctr(\ctr(\inv{\toR}(\pi_0)))\)}
    \noLine
    \UnaryInfC{\(\phi_0, \Gamma \Rightarrow \phi_1, \Delta\)}
    \RightLabel{\(\toR\)}
    \UnaryInfC{\(\Gamma \Rightarrow \phi_0 \to \phi_1, \Delta\)}
    \DisplayProof
  \]

  Case \(R\) is \((\modal[m]{\GLP})\) and \(\phi\) is in the left.
  If at least one of the repeated formulas belongs to the weakening part then it suffices to delete that repetition.
  Otherwise \(\phi = \nec_n \phi_0\) for some \(n \leq m\) and \(\pi\) is of shape
  \[
    \AxiomC{\(\pi_0\)}
    \noLine
    \UnaryInfC{\(\necd_n \phi_0, \necd_n \phi_0, \set{\necd_i \Sigma_i}_{i \leq m}, \nec_m \psi \Rightarrow \psi, \set{\nec_i \Theta_i}_{i < m}\)}
    \RightLabel{\(\modal[m]{\GLP}\)}
    \UnaryInfC{\(\nec_n \phi_0, \nec_n \phi_0, \set{\nec_i \Sigma_i}_{i \leq m}, \Gamma \Rightarrow \nec_m \psi, \set{\nec_i \Theta_i}_{i < m}, \Delta\)}
    \DisplayProof
  \]
  Then the desired proof is
  \[
    \AxiomC{\(\ctr(\ctr(\pi_0))\)}
    \noLine
    \UnaryInfC{\(\necd_n \phi_0, \set{\necd_i \Sigma_i}_{i \leq m}, \nec_m \psi \Rightarrow \psi, \set{\nec_i \Theta_i}_{i < m}\)}
    \RightLabel{\(\modal[m]{\GLP}\)}
    \UnaryInfC{\(\nec_n \phi_0, \set{\nec_i \Sigma_i}_{i \leq m}, \Gamma \Rightarrow \nec_m \psi, \set{\nec_i \Theta_i}_{i < m}, \Delta\)}
    \DisplayProof
  \]
  where first we contract \(\nec_n \phi_0\) since the height is smaller and then we contract \(\phi_0\) since the complexity of the contracted formula is smaller.
  The preservation properties are straightforward.

  Case \(R\) is \((\modal[m]{\GLP})\) and \(\phi\) is in the right.
  If at least one of the repeated formulas belongs to the weakening part then it suffices to delete that repetition.
  Otherwise \(\phi = \nec_n \phi_0\) for some \(n < m\) and \(\pi\) is of shape
  \[
    \AxiomC{\(\pi_0\)}
    \noLine
    \UnaryInfC{\( \set{\necd_i \Sigma_i}_{i \leq m}, \nec_m \psi \Rightarrow \psi, \nec_n \phi_0,\nec_n \phi_0,\set{\nec_i \Theta_i}_{i < m}\)}
    \RightLabel{\(\modal[m]{\GLP}\)}
    \UnaryInfC{\(\set{\nec_i \Sigma_i}_{i \leq m}, \Gamma \Rightarrow \nec_m \psi, \nec_n \phi_0,\nec_n \phi_0,\set{\nec_i \Theta_i}_{i < m}, \Delta\)}
    \DisplayProof
  \]
  Then the desired proof is
  \[
    \AxiomC{\(\ctr(\pi_0)\)}
    \noLine
    \UnaryInfC{\(\set{\necd_i \Sigma_i}_{i \leq m}, \nec_m \psi \Rightarrow \psi, \nec_n \phi_0, \set{\nec_i \Theta_i}_{i < m}\)}
    \RightLabel{\(\modal[m]{\GLP}\)}
    \UnaryInfC{\(\set{\nec_i \Sigma_i}_{i \leq m}, \Gamma \Rightarrow \nec_m \psi, \nec_n \phi_0, \set{\nec_i \Theta_i}_{i < m}, \Delta\)}
    \DisplayProof
  \]
  The preservation properties are straightforward.
\end{proof}

\section{Definition of auxiliary functions for non-wellfounded system}\label{sec:definition-of-auxilary-functions-nwf}

\begin{lemma*}
  \((\wk)\) is admissible in \(\n{\GLP} + \cut\) preserving local height, irreducibility, local cut-freeness and booleanity.
\end{lemma*}
\begin{proof}
  The proof is analogous to the proof of the equivalent statement for \(\g{\GLP}\) in Appendix~\ref{sec:definition-of-auxilary-functions} but with an induction on the local height.
\end{proof}

\begin{lemma*}
  \((\botR)\) and \((\toR)\) are invertible in \(\n{\GLP} + \cut\) preserving local height, irreducibility, local cut-freeness and booleanity.
\end{lemma*}
\begin{proof}
  The proof is analogous to the proof of the equivalent statement for \(\g{\GLP}\) in Appendix~\ref{sec:definition-of-auxilary-functions} but with an induction on the local height.
\end{proof}

\begin{lemma*}
  \((\toL)\) is invertible in \(\n{\GLP} + \cut\) preserving local height, local cut-freeness and booleanity.
  Additionally, it preserves irreducibility in the class of locally cut free proofs.
\end{lemma*}
\begin{proof}
  The proof is analogous to the proof of the equivalent statement for \(\g{\GLP}\) in Appendix~\ref{sec:definition-of-auxilary-functions} but with an induction on the local height.
\end{proof}

\begin{lemma*}
  \((\ctr)\) is admissible in \(\n{\GLP} + \cut\) preserving local height, local cut-freeness and booleanity.
  Additionally, it preserves irreducibility in the class of boolean proofs.
\end{lemma*}
\begin{proof}
  Let \(\phi\) be the repeated formula and \(\pi\) the proof of the premise of contraction.
  We proceed by induction on the measure \(\omega |\phi| + \lhg(\pi)\) and cases on the last rule \(R\) of \(\pi\).
  Most cases are similar to the analogous statement for \(\g{\GLP}\) and can be found in Appendix~\ref{sec:definition-of-auxilary-functions}.
  We just treat the case where \(\phi = \nec_n \phi_0\) and \(R = (\modal[m]{\KTP})\).

  Case where \(\phi = \nec_n \phi_0\), \(R = (\modal[m]{\KTP})\) and \(\phi\) is repeated at the left.
  We have that \(\pi\) is of shape
  \[
    \AxiomC{\(\pi_0\)}
    \noLine
    \UnaryInfC{\(\necd_n \phi_0, \necd_n \phi_0, \set{\necd_i \Sigma_i}_{i \leq m} \Rightarrow \psi, \set{\nec_i \Theta_i}_{i < m}\)}
    \RightLabel{\(\modal[m]{\KTP}\)}
    \UnaryInfC{\(\nec_n \phi_0, \nec_n \phi_0, \set{\nec_i \Sigma_i}_{i \leq m}, \Gamma \Rightarrow \nec_m \psi, \set{\nec_i \Theta_i}_{i < m}, \Delta\)}
    \DisplayProof
  \]
  Then the desired proof is
  \[
    \AxiomC{}
    \RightLabel{\(\Ax\)}
    \UnaryInfC{\(\necd_n \phi_0, \set{\necd_i \Sigma_i}_{i \leq m} \Rightarrow \psi, \set{\nec_i \Theta_i}_{i < m}, \nec_n \phi_0\)}
    \AxiomC{\(\ctr(\pi_0)\)}
    \noLine
    \UnaryInfC{\(\nec_n \phi_0, \necd_n \phi_0, \set{\necd_i \Sigma_i}_{i \leq m} \Rightarrow \psi, \set{\nec_i \Theta_i}_{i < m}\)}
    \RightLabel{\(\cut\)}
    \BinaryInfC{\(\necd_n \phi_0, \set{\necd_i \Sigma_i}_{i \leq m} \Rightarrow \psi, \set{\nec_i \Theta_i}_{i < m}\)}
    \RightLabel{\(\modal[m]{\KTP}\)}
    \UnaryInfC{\(\nec_n \phi_0, \set{\nec_i \Sigma_i}_{i \leq m}, \Gamma \Rightarrow \nec_m \psi, \set{\nec_i \Theta_i}_{i < m}, \Delta\)}
    \DisplayProof
  \]
  The preservation of local height, local cut-freeness and booleanity is straightforward.
  Irreducibility is preserved since the displayed cut is a \(\nec\)-formula present at the conclusion.

  Case where \(\phi = \nec_n \phi_0\), \(R = (\modal[m]{\KTP})\) and \(\phi\) is repeated at the right.
  If one of the repeated formulas belongs to the weakening part we can safely delete it and the preservation properties are clearly fulfilled.
  If \(\phi\) is principal then one of the repetitions belongs to the weakening part, so this case is covered.
  Otherwise \(\pi\) is of shape
  \[
    \AxiomC{\(\pi_0\)}
    \noLine
    \UnaryInfC{\(\set{\necd_i \Sigma_i}_{i \leq m} \Rightarrow \psi, \set{\nec_i \Theta_i}_{i < m}, \nec_n \phi_0, \nec_n \phi_0\)}
    \RightLabel{\(\modal[m]{\KTP}\)}
    \UnaryInfC{\(\set{\nec_i \Sigma_i}_{i \leq m}, \Gamma \Rightarrow \nec_m \psi, \set{\nec_i \Theta_i}_{i < m}, \nec_n \phi_0, \nec_n \phi_0, \Delta\)}
    \DisplayProof
  \]
  Then the desired proof is
  \[
    \AxiomC{\(\pi_0\)}
    \noLine
    \UnaryInfC{\(\set{\necd_i \Sigma_i}_{i \leq m} \Rightarrow \psi, \set{\nec_i \Theta_i}_{i < m}, \nec_n \phi_0, \nec_n \phi_0\)}
    \AxiomC{}
    \RightLabel{\(\Ax\)}
    \UnaryInfC{\(\nec_n \phi_0, \set{\necd_i \Sigma_i}_{i \leq m} \Rightarrow \psi, \set{\nec_i \Theta_i}_{i < m}, \nec_n \phi_0\)}
    \RightLabel{\(\cut\)}
    \BinaryInfC{\(\set{\necd_i \Sigma_i}_{i \leq m} \Rightarrow \psi, \set{\nec_i \Theta_i}_{i < m}, \nec_n \phi_0\)}
    \RightLabel{\(\modal[m]{\KTP}\)}
    \UnaryInfC{\(\set{\nec_i \Sigma_i}_{i \leq m}, \Gamma \Rightarrow \nec_m \psi, \set{\nec_i \Theta_i}_{i < m}, \nec_n \phi_0, \Delta\)}
    \DisplayProof
  \]
  The preservation of local height, local cut-freeness and booleanity is straightforward.
  Irreducibility is preserved since the displayed cut is a \(\nec\)-formula present at the conclusion.
\end{proof}

\begin{lemma*}
  \((\wk)\) is eliminable in \(\n{\GLP} + \cut\) preserving the set of cut formulas.
\end{lemma*}
\begin{proof}
  It is easy to show the local admissibility of \((\wk)\) preserving the set of cut formulas.
  As preserving the cut formulas is a local property (i.e., the cut formulas of a proof belong to a set \(\Lambda\) if and only if the cut formulas of all its fragments belong to \(\Lambda\)) this preservation still holds after the elimination. 
\end{proof}

\begin{lemma*}
  \((\ctr)\) is derivable in \(\n{\GLP} + \cut\).
  Additionally, the only cut formula in the derivation is the contracted formula.
\end{lemma*}
\begin{proof}
  We have the following derivation
  \[
    \AxiomC{}
    \RightLabel{\(\Ax\)}
    \UnaryInfC{\(\phi, \Gamma \Rightarrow \Delta, \phi\)}
    \AxiomC{\(\phi,\phi, \Gamma \Rightarrow \Delta\)}
    \RightLabel{\(\cut\)}
    \BinaryInfC{\(\phi, \Gamma \Rightarrow \Delta\)}
    \DisplayProof
  \]
  where the proof produced by \((\Ax)\) is cut-free.
  If the repeated formula is at the right side the derivation is analogous.
\end{proof}

\end{document}